\documentclass[12pt,reqno]{amsart}
\usepackage {amssymb}
\usepackage {amsmath}
\usepackage {bbm}
\usepackage{amsthm}
\usepackage{mathtools}
\usepackage{graphicx}
\usepackage {amscd}
\usepackage[colorlinks, citecolor=blue, pagebackref]{hyperref}
\usepackage[alphabetic]{amsrefs}
\usepackage{enumerate}
\usepackage{tikz}
\usepackage{tikz-cd}
\usepackage{verbatim,color,geometry}
\usepackage[all]{xy}
\usepackage{enumitem}
\usepackage{chngcntr}
\counterwithout{equation}{section}
\newtheorem{prop}{Proposition}[section]
\newtheorem{thm}[prop]{Theorem}
\newtheorem{cor}[prop]{Corollary}

\newtheorem{lem}[prop]{Lemma}

\theoremstyle{definition}

\newtheorem{defn}[prop]{Definition}

\newtheorem{rem}[prop]{\it Remark}

\newtheorem{lem-defn}[prop]{Lemma-Definition}
\newtheorem{defn-lem}[prop]{Definition-Lemma}

\newtheorem{setup}[prop]{Setup}

\newtheorem*{claim*}{Claim}

\newcommand{\bP}{\mathbb{P}}

\newcommand{\bR}{\mathbb{R}}

\newcommand{\bQ}{\mathbb{Q}}

\newcommand{\bN}{\mathbb{N}}

\newcommand{\tX}{\widetilde{X}}
\newcommand{\tY}{\widetilde{Y}}

\newcommand{\cO}{\mathcal{O}}

\newcommand{\cF}{\mathcal{F}}
\newcommand{\cG}{\mathcal{G}}

\newcommand{\cE}{\mathcal{E}}

\newcommand{\cC}{\mathcal{C}}

\newcommand{\Supp}{\mathrm{Supp}}

\newcommand{\Proj}{\mathrm{Proj}}

\newcommand{\mult}{\mathrm{mult}}
\newcommand{\lct}{\mathrm{lct}}

\newcommand{\Pic}{\mathrm{Pic}}
\newcommand{\vol}{\mathrm{vol}}

\newcommand{\Aut}{\mathrm{Aut}}

\newcommand{\HN}{\mathrm{HN}}

\newcommand{\gr}{\mathrm{gr}}

\numberwithin{equation}{section}

\begin{document}

\title[Polystability of the tangent sheaf]{Polystability of the tangent sheaf of K-semistable Fano varieties}

\date{}

\author{Chenyang Xu}
\author{Ziquan Zhuang}


\address{Department of Mathematics, Princeton University, Princeton, NJ 08544, USA}
\email     {chenyang@princeton.edu}

\address{Department of Mathematics, Stanford, California 94305, USA}
\email{zhuangzq@stanford.edu}

\address{Department of Mathematics, Johns Hopkins University, Baltimore, MD 21218, USA}
\email{zzhuang@jhu.edu}

\begin{abstract}
We give an algebro-geometric proof of the fact that the tangent sheaf of any K-semistable Fano variety is slope polystable. Along the way, we also prove an optimal version of generalized Le Potier-Simpson theorem.

\end{abstract}

\maketitle

\setcounter{tocdepth}{1}

\section{Introduction}

It is well known that if a Fano manifold $X$ admits an (almost) K\"ahler-Einstein metric, then its tangent bundle admits an (almost) Hermitian-Einstein metric. Through the Yau-Tian-Donaldson and Kobayashi-Hitchin correspondence, this implies that a K-semistable (resp. K-polystable) Fano manifold has a slope semistable (resp. polystable) tangent bundle with respect to the polarization given by $-K_X$. With some additional work on the analytic side, the same statement generalizes to singular Fano varieties (see \cite[Theorem 6]{DGP-tangent}). A longstanding question in K-stability is to give an algebro-geometric proof of the slope semi/polystability of the tangent sheaf of a K-semi/polystable Fano variety (see e.g. \cite[Problem 65]{Yau-open}, \cite[Section 2.3]{Yau-history} or \cite[Section 2.2]{XZ-open}). In this paper, we give a complete answer to this question. Along the way, we also discover a few results that are interesting on their own. In fact, the most surprising discovery is that slope \emph{polystability} always holds even only assuming \emph{K-semistability} of the Fano variety. As far as we know, this does not follow directly from the standard differential geometric results.

\begin{thm} \label{t:K-ss imply slope ss}
Let $X$ be a K-semistable Fano variety. Then its tangent sheaf $T_X$ is slope polystable with respect to $-K_X$. 
\end{thm}

Another interesting result we obtain in the course of the proof is an optimal generalization of the classical Le Potier-Simpson theorem \cite[Section 3.3]{HL-sheaf-book} and Langer's theorem \cite[Theorem 3.3]{Langer-section-bound}. For any torsion free sheaf $E$, we denote by $\mu_{\max}(E)$ (resp. $\mu_{\min}(E)$) its maximal (resp. minimal) slope (with respect to some given polarization). For any $\lambda\in\mathbb{R}$ and $n\in \mathbb{N}$, set
\[
\binom{\lambda}{n}:=\frac{\lambda(\lambda-1)\cdots(\lambda-n+1)}{n!}.
\]

\begin{thm}[see Corollary \ref{cor:optimal LP-S}] \label{t:optimal h^0 bound}
Let $X$ be a normal projective variety of dimension $n$ over a field of an arbitrary characteristic, let $L$ be a very ample line bundle on $X$, and let $E\neq 0$ be a torsion free coherent sheaf of rank $r$ on $X$. Then
\[
h^0(X,E)\le \begin{cases}
r L^n \binom{\frac{\mu_{\max}(E)}{L^n}+n}{n}, & \text{if } \mu_{\max}(E) \ge 0, \\
0, & \text{if } \mu_{\max}(E) < 0.
\end{cases}
\]
Moreover, if $\mu_{\max}(E) \ge 0$, then equality holds if and only if $X=\bP^n$, $L=\mathcal{O}_{\mathbb{P}^n}(1)$, and $E=\mathcal{O}_{\mathbb{P}^n}(k)^{\oplus r}$ for some integer $k$.
\end{thm}

The starting point of the proof of Theorem \ref{t:K-ss imply slope ss} consists of two (by now) standard facts. First, given an $n$-dimensional klt Fano variety $X$, if $T_X$ is unstable (resp. strictly semistable), then the maximal destabilizing subsheaf $F\subseteq T_X$ (resp. any subsheaf from the Jordan-H\"older filtration) defines an algebraically integrable foliation on $X$ (see \cite[Corollary 31]{KST-foliation} or \cite{BM-foliation}). In other words, there exists a rational map $f\colon X\dashrightarrow Y$ with connected general fibers such that $F=\ker (\mathrm{d}f\colon T_X\to f^*T_Y)$ on a (non-empty) open subset $U$ of $X$. 

On the other hand, K-semistability of a Fano variety can be characterized via filtrations of the anti-canonical section ring. More precisely, a Fano variety $X$ is K-semistable if and only if $\mu(\cF)\ge S(\cF)$ for any filtration $\cF$ of the section ring $R=R(X,-rK_X)$, where $r$ is some fixed integer such that $rK_X$ is Cartier and $\mu(\cF)$ (resp. $S(\cF)$) is the log canonical slope (resp. $S$-invariant) of the filtration $\cF$ (see Section \ref{ss-Kstability} or \cite{Xu-book} for more background on K-stability). 

Therefore, a natural approach to relate K-stability with slope stability is to use the algebraically integrable foliation $F$ to construct some interesting filtrations of section rings, and compare invariants (e.g. degree and slope) of the foliations with invariants (e.g. log canonical slope and $S$-invariant) of the induced filtrations. To achieve this, we define, for any Fano variety $X$ and any rational map $f\colon X\dashrightarrow Y$, a natural filtration $\cF_{\rm HN}^{\bullet}$ of the section ring $R=R(X,-rK_X)$ that we call the \emph{Harder-Narasimhan filtration} (see Section \ref{HN-filtration}). The definition is quite straightforward: fix the integer $r$ such that $rK_X$ is Cartier, and let $\pi\colon X'\to X$ be a log resolution that resolves the indeterminacy of $f$, with induced morphism $g\colon X'\to Y$.
\begin{equation} \label{e:diagram}
\begin{tikzcd}
X' \arrow[r, "\pi"] \arrow[rd, "g"'] & X \arrow[d, "f", dashed] \\
 & Y
\end{tikzcd}    
\end{equation}
The movable curve class $\alpha = g_*\pi^*(-K_X)^{n-1}$ induces a Harder-Narasimhan (HN) filtration $\cF_{\rm HN}^{\bullet}$ on any torsion free sheaf on $Y$ and in particular on 
\[
\cE:=g_*\pi^* (\oplus_{m\in\bN} \cO_X(-mrK_X)).
\]
Passing to global sections, we get an induced filtration $\cF_{\rm HN}^{\bullet}$ on $H^0(Y,\cE)\cong R$. The main technical result that implies Theorem \ref{t:K-ss imply slope ss} is the following:



\begin{thm}\label{thm-HN filtration}
In the above setting, where $X$ is an $n$-dimensional Fano variety, $F\subseteq T_X$ is an algebraically integrable foliation, inducing a rational map $f\colon X\dasharrow Y$ to a positive  $d$-dimensional normal variety $Y$. Then we have the following two inequalities: 
\begin{enumerate}
\item $S(\cF_{{\rm HN}})\ge \frac{dr}{n}(-K_X)^n$, and 
\item if $\mu_{\min}(F)\ge 0$, then $\mu (\cF_{{\rm HN}}) \le r(K_{F}-K_X) \cdot (-K_X)^{n-1}$.
\end{enumerate}
Moreover, we can characterize the equality case:
\begin{enumerate}\setcounter{enumi}{2}
\item  If $S(\cF_{{\rm HN}})=\frac{dr}{n}(-K_X)^n$, then after replacing $Y$ by a birational model, there is a finite morphism $\varphi\colon X\to Y\times Z$ with ample $\mathbb Q$-Cartier $\bQ$-divisors $L_1$ (resp. $L_2$) on $Y$ (resp. $Z$) such that 
\[
-K_X\sim_\bQ \varphi^*p_Y^*L_1+\varphi^*p_Z^*L_2.
\]
\item If $S(\cF_{{\rm HN}})= \frac{dr}{n}(-K_X)^n$ and $\mu (\cF_{{\rm HN}}) = r(K_{F}-K_X) \cdot (-K_X)^{n-1} $, then there is a quasi-\'etale Galois cover $\psi\colon X'\to X$ and a product decomposition $X'=Y'\times Z'$ such that $\psi^{[*]}F=p_{Z'}^*T_{Z'}$. In particular, $F$ is a direct summand of $T_X$.
\end{enumerate}
\end{thm}

One can see that Theorem \ref{t:K-ss imply slope ss} immediately follows from Theorem \ref{thm-HN filtration}. In fact, if $X$ is a K-semistable Fano variety of dimension $n$ and $F\subseteq T_X$ is an algebraically integrable foliation of rank $n-d$ with $\mu_{\min}(F)\ge 0$ (which is automatically satisfied when $F$ is the maximal destabilizing subsheaf of $T_X$, or when $F$ is a subsheaf from the Jordan-H\"older filtration), and $\cF_\HN$ is the Harder-Narasimhan (HN) filtration of the section ring $R(X,-rK_X)$ introduced above, then by Theorem \ref{thm-HN filtration} we have
\begin{equation}\label{eq-S and slope}
\frac{dr}{n}(-K_X)^n\le S(\cF_{{\rm HN}}) \le \mu (\cF_{{\rm HN}}) \le r(K_F-K_X) \cdot (-K_X)^{n-1}  \, ,
\end{equation}
where the second inequality follows from the characterization of K-semistability. Equivalently, we get
\[
\mu(F) = \frac{(-K_F)\cdot (-K_X)^{n-1}}{n-d} \le \frac{(-K_X)^n}{n} = \mu(T_X),
\]
which is exactly the slope semistability of $T_X$. If $\mu(F)=\mu(T_X)$, then from Theorem \ref{thm-HN filtration}(4) we also know that $F$ is a direct summand of $T_X$. So we complete the proof of Theorem \ref{t:K-ss imply slope ss}. 

\medskip

In the below, we give a more detailed discussion of our approach of proving the two inequalities in Theorem \ref{thm-HN filtration}. They are of quite different nature, and each of them  holds in more general (but different) settings. In fact, at many steps of the proof, one of the challenges is to come up with the correct general statement. Along the way, we have established some results that merit their own interests. Then we will analyze the equality case.

\subsection*{Harder-Narasimhan filtration}

To begin with, we observe that the Harder-Narasimhan filtration can be defined in a greater generality without too much effort. 
Let $f\colon X\dasharrow Y$ be a rational map of normal projective varieties with connected fibers and let $L$ be a big line bundle on $X$. Choose a proper birational map $\pi\colon X'\to X$ that resolves the indeterminacy of $f$ and let $g=f\circ \pi\colon X'\to Y$ be the induced morphism. 

For each $m\in\bN$, the torsion free sheaf 
\begin{equation} \label{e:E_mIntro}
E_m = g_*\pi^*\cO_{X}(mL)    
\end{equation}
does not depend on the choice of $\pi$. For any movable curve class $\alpha$ on $Y$, we can define the $\alpha$-stability of torsion free sheaves on $Y$ and get a Harder-Narasimhan filtration on each $E_m$ by 
\[
 \cF^{\lambda}_{{\rm HN},\alpha}  E_m:=\max\{E\subseteq E_m \mid  \mu_{\min}(E)\ge \lambda \}\, .
\]
Passing to global sections yields a filtration, which by abuse of terminology we still call the \emph{Harder-Narasimhan (HN) filtration}, of the section ring
\[
R=\bigoplus_m R_m:=\bigoplus_m H^0(X,\mathcal{O}(mL))
\]
by
\[
\cF^{\lambda}_{{\rm HN},\alpha}R_m:= H^0(Y,  \cF^{\lambda}_{{\rm HN},\alpha} E_m)\subseteq  H^0(Y, E_m)=R_m \,.
\] 
We omit $\alpha$ from the subscript whenever it is clear from the context.



\medskip


\subsection*{Lower bound of $S$-invariant}

Theorem \ref{thm-HN filtration}(1) is a special case of a lower bound on the $S$-invariant $S(\cF_{{\rm HN}})$ of the HN filtrations in the above more general setting. To motivate the statement, we note that by \cite{LX-curve-vol} (see Theorem \ref{thm:(n-1)-th root of curve class}), every big and movable curve class $\alpha$ on a smooth projective variety of dimension $d$ has a ``$(d-1)$-th root'', i.e. it can be expressed as $\alpha = \langle M^{d-1} \rangle$ for some big movable $\bR$-Cartier $\bR$-divisor $M$, where $\langle \cdot  \,, \dots, \cdot \rangle$ denotes the positive intersection of divisors (see \cite{BFJ-vol-differentiable} or Definition \ref{def:pos intersect}). The more general lower bound of the $S$-invariant reads as follows. 


\begin{thm}[=Theorem \ref{thm:S estimate}]\label{t-S}
In the above setting, let $n=\dim X$, $d=\dim Y$, and assume that $\alpha = \langle M^{d-1} \rangle$ for some big movable $\bR$-Cartier $\bR$-divisor $M$ on $Y$. Then
\begin{equation} \label{e:S lower bound}
S(\cF_{\HN}) \ge \frac{d}{n} \frac{\vol_X(L) \cdot \vol_Y(M)}{\langle \pi^*L^{n-1}\rangle \cdot g^*M}\,.
\end{equation}
\end{thm}

When $X$ is Fano, $L=-rK_X$ and $\alpha = g_*\pi^*(-K_X)^{n-1}$, the right hand side of \eqref{e:S lower bound} simplifies to $\frac{dr}{n}(-K_X)^n$ by the projection formula, proving Theorem \ref{thm-HN filtration}(1).

\smallskip

There are two key ingredients to the proof of Theorem \ref{t-S}. The first is a generalization of the Le Potier-Simpson theorem which quantizes \eqref{e:S lower bound}. To motivate the statement, assume for simplicity that $X'=X$, the divisor $M$ is very ample, and all the sheaves $E_m$ in \eqref{e:E_mIntro} are slope semistable. In this case, we have
\[
S(\cF_\HN) = \lim_{m\to\infty} \frac{\mu_{\max}(E_m)}{m} \quad \mathrm{and} \quad \vol_X(L) = \lim_{m\to \infty} \frac{H^0(X,mL)}{m^n/n!}\,.
\]
By \cite{BFJ-vol-differentiable}, the denominator $\langle L^{n-1}\rangle\cdot g^*M$ in \eqref{e:S lower bound} is the restricted volume of $L$ on the divisor $g^*M$, which, through $H^0(X,mL)=H^0(Y,E_m)$, can be identified with the limit
\[
\lim_{m\to\infty} \frac{\dim W_m}{m^{n-1}/(n-1)!}\,,
\]
where $W_m:=\mathrm{Im}(H^0(Y,E_m)\to H^0(M,E_m|_M))$. Therefore, a natural candidate for the quantized version of \eqref{e:S lower bound} should take the form
\begin{equation} \label{e:quantized}
\frac{\mu_{\max}(E_m)}{d\cdot (M^d)}\cdot \dim W_m \ge h^0(E_m)    
\end{equation}
up to some lower order terms, so that taking the $m\to\infty$ limit yields \eqref{e:S lower bound} at least in this special case. Of course, $E_m$ may not be semistable in general, but as long as $M$ is very ample we can still filter $R_m$ by $\cF^{\lambda}_{{\rm HN}} R_m$ and apply \eqref{e:quantized} to its graded pieces ${\rm gr}^{\lambda}_{{\rm HN}}R_m\subseteq  H^0(Y,{\rm gr}_{\rm HN}^{\lambda}E_m)$. The $m\to\infty$ limit (plus an easy application of the Cauchy inequality) then implies \eqref{e:S lower bound} at least when $M$ is ample. So the question is to prove \eqref{e:quantized} up to some lower order terms.

Indeed, if we replace $\mu_{\max}(E)$ by $\mu_{\max}(E|_C)$ in \eqref{e:quantized} for some general complete intersection curve $C$, then it resembles some of the results that appeared in the proof of the Le Potier-Simpson theorem (see e.g. \cite[Section 3.3]{HL-sheaf-book}). However, the known results in this direction do not seem to be strong enough for our application, partly because $\mu_{\max}(E|_C)$ can be much larger than $\mu_{\max}(E)$ as the sheaf $E$ varies (here we are taking $E=E_m$ for various $m\in\bN$). Therefore we need to generalize the Le Potier-Simpson theorem. The following is a simplified version of the most general statement we can establish in this direction:

\begin{thm}[see Theorem \ref{thm:Le Potier-Simpson linear series}] \label{t:LP-S}
Let $Y\subseteq \bP^N$ be a normal projective variety of dimension $d$, let $E$ be a torsion free sheaf on $Y$, and let $V$ be a subspace of $H^0(Y,E)$. Let $Y_i\subseteq Y$ ($i=0,1,\dots,d$) be a complete intersection of $i$ general hyperplanes, and $V_i$  the image of $V$ under the restriction map $H^0(Y,E)\to H^0(Y_i,E|_{Y_i})$. Then for all $j=1,\dots,d$ we have
\begin{equation} \label{e:LP-S}
\dim V_{d-j} \le \dim V_{d-j+1}\cdot \left(1+\frac{\mu_{\max}(E)}{j\cdot \deg Y} \right).
\end{equation}
\end{thm}

When $j=d$, this gives the desired quantized version of \eqref{e:S lower bound} in the style of \eqref{e:quantized}. Theorem \ref{t:optimal h^0 bound} is also an immediate consequence of Theorem \ref{t:LP-S}. The $j=d-1$ case of Theorem \ref{t:LP-S} is also needed when proving the equality cases in Theorem \ref{thm-HN filtration}. We shall return to this topic below. 

The proof of Theorem \ref{t:LP-S} takes up a large part of Section \ref{s:LP-S}. Roughly speaking, after reducing to the case $Y=\bP^d$ by standard argument, the key idea is to consider the Fourier-Mukai transform $\check{E}$ of $E$ on various Grassmannians and relate the three terms in \eqref{e:LP-S} to the degree, rank and (maximal) slope of $\check{E}$ respectively, which we then analyze in great details.

\smallskip

In general, $M$ is only big but not ample. Naturally, we would like to reduce to the ample case by considering Fujita approximations of $M$ by ample divisors $H_i$ on higher models $\varphi_i\colon Y_i\to Y$.  However, this introduces a substantial new difficulty, since as the Fujita approximations $H_i$ vary, so do the birational models $Y_i$, and it is not clear to us how to directly compare the HN filtrations $\cF^{\lambda}_{\HN,\alpha} R_m$ and $\cF^{\lambda}_{\HN,\alpha_i} R_m$ (where $\alpha_i= H_i^{n-1}$) of the section ring with respect to different curve classes on varying birational models. 

The second key ingredient in the proof of Theorem \ref{t-S} is a modified version of the Harder-Narasimhan filtration and is designed to get around this issue. More precisely, given a torsion free sheaf $E$ and a movable curve class $\alpha$ on a smooth projective variety $Y$, we introduce the \emph{globally generated HN filtration} $\cF_{\mathrm{gHN}}^\bullet$ (with respect to $\alpha$) on $H^0(Y,E)$ by taking $\cF_{\mathrm{gHN}}^\lambda H^0(Y,E)$ to be the largest subspace $V\subseteq H^0(Y,E)$ such that the image of the evaluation map $V\otimes \cO_Y\to E$ has minimal slope at least $\lambda$, see Lemma-Definition \ref{lem-def:slope filt}. Applying this definition to $E_m$ as before gives a filtration $\cF^{\bullet}_{\mathrm{gHN}}$ of the section ring $R$. The point is that, if $E$ is a \emph{globally generated} torsion free sheaf (or just that $c_1(E)$ is movable), then
\[
\mu_{\alpha_i}(E) = \frac{c_1(E)\cdot H_i^{d-1}}{\mathrm{rank}(E)}\le \frac{c_1(E)\cdot \langle M^{d-1}\rangle}{\mathrm{rank}(E)} = \mu_{\alpha}(E)
\]
as $M-H_i$ is pseudo-effective, see Lemma \ref{lem:pos intersection ineq}. This further translates to the containment relation $\cF^{\lambda}_{\mathrm{gHN},\alpha_i} R_m\subseteq \cF^{\lambda}_{\mathrm{gHN},\alpha} R_m$; there is also an obvious containment $\cF^{\lambda}_{\mathrm{gHN},\alpha} R_m\subseteq \cF^{\lambda}_{\mathrm{HN},\alpha} R_m$. So while we are unable to directly compare $\cF_{\HN,\alpha}$ with $\cF_{\HN,\alpha_i}$, we can use the globally generated HN filtration as an intermediary to see that
\[
S(\cF_{\HN,\alpha})\ge S(\cF_{{\rm gHN}, \alpha})\ge S(\cF_{{\rm gHN}, \alpha_i}).
\]
Therefore, if one can prove a stronger inequality 
\begin{equation} \label{e:S gHN}
S(\cF_{\mathrm{gHN},\alpha}) \ge \frac{d}{n} \frac{\vol_X(L) \cdot \vol_Y(M)}{\langle \pi^*L^{n-1}\rangle \cdot g^*M}    
\end{equation}
when $M$ is ample, then by taking Fujita approximations we also get \eqref{e:S lower bound} in the general case when $M$ is big.

The remaining subtlety, in order to mimic the argument outlined before in the case when $M$ is ample, is to realize each graded piece $\gr_{\mathrm{gHN}}^\lambda H^0(Y,E)$ of the globally generated HN filtration as a subspace of $H^0(Y,E_\lambda)$ for some subquotient $E_\lambda$ of $E$ with $\mu_{\max}(E_{\lambda})\le \lambda$, so that Theorem \ref{t:LP-S} applies. The na\"ive choice is to consider the subsheaf $\cF_{\mathrm{gHN}}^\lambda E \subseteq E$ given by the image of the evaluation map 
\[
\cF_{\mathrm{gHN}}^\lambda H^0(Y,E)  \otimes \mathcal{O}_Y\to E,
\]
and take $E_\lambda$ as the graded quotient
\[
\gr_{\mathrm{gHN}}^\lambda E:=\cF_{\mathrm{gHN}}^\lambda E/\cF_{\mathrm{gHN}}^{>\lambda}E \, .
\]
However, this does not work because the definition of the globally generated HN filtration only controls the minimal slope of $\gr_{\mathrm{gHN}}^\lambda E$ rather than its maximal slope; there is also an issue that $\gr_{\mathrm{gHN}}^\lambda E$ need not be torsion free. Nonetheless, we prove in Lemma \ref{lem:refined gHN filtration} that there is a refinement 
\[
\cF_{\mathrm{gHN}}^{\lambda}E=E_{\lambda,0}\supseteq E_{\lambda,1}\supseteq \dots\supseteq \cF_{\mathrm{gHN}}^{>\lambda} E
\]
of the filtration $\cF_{\mathrm{gHN}}^\bullet E$ whose graded pieces either has maximal slope at most $\lambda$ (as wanted), or none of its global sections lift to $H^0(Y,E)$ (which can then be ignored). Once this is done, we can apply Theorem \ref{t:LP-S} as before to prove \eqref{e:S gHN} when $M$ is ample, hence for general $M$ by Fujita approximation as explained above.

\subsection*{Upper bound of log canonical slope}

Now we turn to the second inequality in Theorem \ref{thm-HN filtration}. For simplicity, assume that $X$ is $\bQ$-factorial (this is just to ensure that some of the intersection numbers below make sense; in general we can pass to a $\bQ$-factorial modification by \cite{BCHM}). Theorem \ref{thm-HN filtration}(2) is a special case of the following more general statement. 

\begin{thm}[=Theorem \ref{thm:lc slope}]\label{t-slope}
Let $X$ be a $\bQ$-factorial klt weak Fano variety in \eqref{e:diagram}, let $L=-rK_X$ for some positive integer $r$, and let $\alpha=g_*\pi^*\beta$ for some movable curve class $\beta$ on $X$.
Let $F\subseteq T_X$ be the foliation induced by the rational map $f$. Assume that $\mu_{\min,\beta}(F)\ge 0$. Then the log canonical slope of the HN filtration $\cF_{\rm HN,\alpha}$ on the section ring $R=R(X,L)$ satisfies
\[
\mu(\cF_{\mathrm{HN},\alpha})\le r(K_F-K_X)\cdot \beta.
\]
\end{thm}

To get Theorem \ref{thm-HN filtration}(2), it suffices to take $\beta = (-K_X)^{n-1}$ in Theorem \ref{t-slope}. 

The proof of Theorem \ref{t-slope} relies on several old and new results concerning weak positivity of sheaves, which take up most of Section \ref{s-weakpositivity}. For simplicity, assume that $r=1$. We first explain the proof when $f$ is an equidimensional morphism with reduced fibers over a big open set of $Y$; in particular, $K_F=K_{X/Y}$. For any $m\in \bN$ and $t\in\bR$, the subsheaf 
\[
\cF_\HN^{mt} E_m \subseteq E_m = f_*\cO_X(-mK_X)
\]
can be viewed as giving a family (over $Y$) of sub linear systems of $|-mK_{X_y}|$ ($y\in Y$). The idea is to consider the corresponding (relative) universal divisor (see Lemma \ref{lem:push rel -K anti-pseff} for another illustration of the same argument)
\[
D\subseteq \tX:=X\times_Y \bP_Y((\cF_\HN^{mt} E_m)^*),
\]
which satisfies 
\begin{equation} \label{e:universal div}
p^*(mK_X)+D\sim q^* \cO_{\tY}(1),    
\end{equation}
where $\tY:=\bP_Y((\cF_\HN^{mt} E_m)^*)$ and $p\colon \tX\to X$, $q\colon \tX\to \tY$ are the two projections. The log canonical slope $\mu(\cF_\HN)$ is asymptotically the largest number $t$ such that $(X,\frac{1}{m}\Delta)$ is log canonical for a general member $\Delta$ of the linear system $|\cF_\HN^{mt} H^0(-mK_X)|$. This in turn implies that $(\tX,\frac{1}{m}D)$ is log canonical over the generic point of $\tY$. General theories on the weak positivity of log canonical divisors (see Lemma \ref{lem:foliated pair pseff}) then imply that 
\[
mK_{\tX/\tY}+D\sim p^*(mK_{X/Y})+D\sim p^*(mK_F)+D
\]
is pseudo-effective. Substituting \eqref{e:universal div} into this gives the pseudo-effectivity of
\[
p^*(mK_F-mK_X) + q^*\cO_{\tY}(1),
\]
which can be further pushed down to $Y$ to obtain the pseudo-effectivity of
\[
f_*\cO_X(mK_F-mK_X) \otimes (\cF_\HN^{mt} E_m)^* \cong \cO_Y(-mK_Y)\otimes (\cF_\HN^{mt} E_m)^*.
\]
A direct calculation then gives 
\[
m \cdot \mu(\cF_\HN) = mt = \mu_{\min,\alpha}(\cF_\HN^{mt} E_m) \le -mK_Y\cdot \alpha = m(K_F-K_X)\cdot \beta
\] 
and hence Theorem \ref{t-slope} in this special case.

So far we have not even used the assumption that $\mu_{\min,\beta}(F)\ge 0$. However, the situation becomes more complicated when $f$ is only a rational map. In this case we can still form the universal divisor $D\subseteq \tX=X'\times_Y \tY$ (notation as above and in \eqref{e:diagram}), but the natural log canonical pair we get on $\tX$ is from a crepant pullback of $(X,\frac{1}{m}\Delta)$, which differs from $(\tX,\frac{1}{m}D)$ by some exceptional divisors of $\pi$. The weak positivity package then allows us to compare the log canonical slope with the slope of 
\[
M_m:=g_*\cO_{X'}(\pi^*(mK_F-mK_X)+\Delta_m)
\]
for some $\pi$-exceptional divisor $\Delta_m$. To prove Theorem \ref{t-slope}, we still need to compare the slope of $M_m$ with $m(K_F-K_X)\cdot \beta$, which is the slope of $\cO_{X'}(\pi^*(mK_F-mK_X)+\Delta_m)$, the sheaf on $X'$ whose pushforward is $M_m$. More generally, we face the question of comparing slopes of torsion free sheaves under pushforward, and this is where the assumption of the positivity of the foliation  is needed (otherwise there is no hope of having such a comparison). A simplified version of the general result we obtain in this direction is the following.

\begin{thm}[see Theorem \ref{thm:compare pushforward slope}]
Let $f\colon X\to Y$ be an equidimensional morphism of smooth projective varieties with connected fibers. Let $E$ be a torsion free coherent sheaf on $X$, let $\beta$ be a movable curve class on $X$, and let $\alpha=f_*\beta$. Assume that the foliation $F\subseteq T_X$ induced by $f$ satisfies $\mu_{\min,\beta}(F)\ge 0$. Then we have
\[
\mu_{\max,\alpha}(f_*E) \le \mu_{\max,\beta}(E).
\] 
\end{thm}

The idea of the proof is to use Viehweg's product trick. For simplicity, assume that $f$ is smooth and $E$ and $f_*E$ are both locally free, as is the maximal destabilizing subsheaf $E'\subseteq f_*E$. Consider the product $X^{(m)}=X\times_Y\times\cdots\times_YX$, where $m=\mathrm{rank}(E')$, with projections $p_i\colon X^{(m)}\to X$ and $h\colon X^{(m)}\to Y $. From the natural morphism $\wedge^m E'\to \wedge^m (f_*E)\to (f_*E)^{\otimes m} $, we obtain a nonzero morphism
\begin{equation} \label{e:product trick}
h^*(\wedge^m E') \to \bigotimes^m_{i=1}p_i^*E    
\end{equation}
by adjunction. Restricting to the diagonal $X\subseteq X^{(m)}$ yields a morphism $f^*(\wedge^m E')\to E^{\otimes m}$. If this were nonzero, then since $f^*(\wedge^m E')$ is a line bundle of slope $m\cdot \mu_\beta(f^*E') = m\cdot \mu_{\alpha}(E')$, we immediately get $\mu_{\max,\alpha}(f_*E) \le \mu_{\max,\beta}(E)$. In most cases, \eqref{e:product trick} vanishes along the diagonal $X\subseteq X^{(m)}$, but if $\ell$ is chosen so that the above map vanishes at the $\ell$-th thickening of the diagonal, but not the $(\ell+1)$-th, then there is a nonzero morphism 
\[
f^*(\wedge^m E') \to E^{\otimes m} \otimes I^{\ell}/I^{\ell +1} \, ,
\]
where $I$ is the ideal of the diagonal. Notice that 
\[
I^{\ell}/I^{\ell +1}={\rm Sym }^{\ell }(I/I^2) \quad \mathrm{and} \quad  I/I^2=(\Omega^1_{X/Y})^{\oplus (m-1)}\,.
\]
Thus we conclude that
\[
m\cdot \mu_{\alpha}(E')\le  m\cdot \mu_{\max,\beta}(E)+ \ell \cdot \mu_{\max,\beta}(\Omega^1_{X/Y}) \, .
\]
In particular, if $\mu_{\max}(\Omega^1_{X/Y})=-\mu_{\min}(F)\le 0$, we have $\mu_{\alpha}(E')\le  \mu_{\max}(E)$ as before.

\medskip

\subsection*{Equality case} 
Finally we explain how to obtain the characterization of the equality case in Theorem \ref{thm-HN filtration}(3)(4). More generally, we can characterize the equality in Theorem \ref{t-S} when $X$ is of Fano type and $L$ is big and nef. This is perhaps the most technical part of the paper. For simplicity, we assume that the HN filtration of the section ring coincides with the globally generated HN filtration, so that we don't need to worry about the subtle difference between them. Recall that the $S$-invariant of a filtration of the section ring can be encoded by the limit measure of the filtration (see Definition \ref{defn:limit measure}). More precisely, if $\nu$ is the limit measure of the HN filtration $\cF_{\mathrm{HN}}$, then $S(\cF_{\mathrm{HN}}) = \int_{x\in \bR} x\mathrm{d}\nu$. Theorem \ref{t:LP-S}, together with the arguments sketched before for the proof of Theorem \ref{t-S}, bounds the right hand side of \eqref{e:S lower bound} by $\left(\int_{x\in \mathbb{R}} \frac{\mathrm{d}\nu}{x}\right)^{-1}$. Therefore, the first key information we get from the equality in \eqref{e:S lower bound} is that
\[
 \int_{x\in \mathbb{R}} x{\mathrm{d}\nu}\int_{x\in \mathbb{R}} \frac{\mathrm{d}\nu}{x}=1 \,,
\]
which immediately implies that the limit measure $\nu$ is a Dirac measure concentrated at one point. Roughly, this means that asymptotically we can treat all $E_m=g_*\pi^*\cO_{X}(mL)$ as semistable sheaves in the case of an equality in Theorem \ref{t-S}.

Since Theorem \ref{t:LP-S} is heavily used in the proof of the $S$-invariant lower bound, the next step is the analyze the case when the equality in Theorem \ref{t:LP-S} (or \eqref{e:quantized}) is almost achieved. We study this in detail in Section \ref{ss:almost equality}. The final answer (see Proposition \ref{prop:hyperplane restriction almost equality}) is that if the ratio of the two sides of \eqref{e:LP-S} is very close to $1$ (when $j=d$), then $E$ is ``very close'' to a direct sum of $\cO_Y(k)$, for some integer $k$ close to $\frac{\mu_{\max}(E)}{\deg Y}$, in the sense that the multiplication map
\[
H^0(E(-k))\otimes H^0(\cO_Y(k))\to H^0(E)
\]
is almost surjective. In the situation of an equality in Theorem \ref{t-S}, this translates to the following condition: let $\tau$ be pseudo-effective threshold of $L$ with respect to $g^*M$, i.e. the largest number such that $\pi^*L-\tau\cdot g^*M$ is pseudo-effective, then \emph{asymptotically} the multiplication map
\[
H^0(X',m(\pi^*L-\tau g^*M)) \otimes H^0(Y,mM) \to H^0(X,mL)
\]
is surjective. Since $L$ is big and nef, this forces $M$ and $\pi^*L-\tau g^*M$ to be nef. In particular, both $g^*M$ and $-g^*M$ are nef over $X$, thus $g^*M$ descends to $X$. The ample models of $g^*M$ and $\pi^*L-\tau g^*M$ then provide the two fibrations $X\to Y$, $X\to Z$ and from here we obtain the structure result in Theorem \ref{thm-HN filtration}(3). 

In particular, when the $S$-invariant equality is achieved, the foliation $F\subseteq T_X$ is induced by a morphism. For the proof Theorem \ref{thm-HN filtration}(4), we combine this with the canonical bundle formula and the addition equality on the log canonical slope to show that $f\colon X\to Y$ is isotrivial. The product decomposition in Theorem \ref{thm-HN filtration}(4) then follows from this by somewhat standard arguments.


\subsection*{Organization of the paper} In Section \ref{s-prelim}, we give some necessary background results, including K-stability theory (Section \ref{ss-Kstability}), positive intersections (Section \ref{ss-positiveintersection}), and stability theory of torsion free sheaves (Section \ref{ss-stability}). In Section \ref{s:LP-S}, we prove a version of the Le Potier-Simpson theorem. In Section \ref{s:gHN}, we define the globally generated Harder-Narasimhan filtrations, and show several results in Section \ref{s:LP-S} for Harder-Narasimhan filtrations also hold in this refined version. In Section \ref{s-weakpositivity}, we prove weak positivity of the pushforward of the canonical class of an (algebraically integrable) foliation. We also prove a general result comparing slopes between a sheaf and its pushforward. 
In Section \ref{s-proof}, we put together our previous tools to study the Harder-Narasimhan filtration on the section rings, and prove Theorem \ref{thm-HN filtration}.

\subsection*{Note on the work} We started to work on the main result of this paper in 2025 Spring, based on a  conversation that the first named author had with Xiaowei Wang. Immediately,  we realized one should investigate the Harder-Narasimhan filtration, and the inequalities in Theorem \ref{thm-HN filtration} should hold. However, it took us quite a long period to find the proofs of both inequalities (1) and (2). It also came as a surprise in late October 2026, toward the end of the project that we realized the equality (3) and (4) have strong geometric consequences. 

By January 2026, it became clear  that one of the key challenges (to us) is to find a proof of a strengthening of the Le Potier-Simpson Theorem as formulated in Theorem \ref{t:LP-S}. In October 2026 at the  Simons Annual Conference, the second named author asked Adrian Langer about a special case of Theorem \ref{t:LP-S}. Two weeks after, Langer gave an affirmative answer to our question, assisted by an AI model. We looked at the proof, and generalized it into Theorem \ref{t:LP-S} with a somewhat different and (in our opinion) more conceptual argument.

We would like to present our deep gratitude to Adrian Langer and Xiaowei Wang, for the very helpful communications.

While we were preparing our preprint, we receive the preprint \cite{Papazachariou}, which claimed results in a similar direction. 

\subsection*{AI disclosure}

As mentioned above, we learned about a proof of a special case of Theorem \ref{t:LP-S} (when $V=H^0(Y,E)$ and $j=d$) from Adrian Langer, who kindly shared his AI-assisted note with us \cite{Langer}. An AI model is used to help clarify some details in this original proof. In a forthcoming update, we will include a simplified version of the argument AI suggested, which is based on jet bundle considerations and is interesting on its own (however, it is somewhat specific to the case $j=d$ and does not seem to generalize to the more general setting of Theorem \ref{t:LP-S}). The use of incidence variety before Lemma \ref{lem:FM slope}, and the exact sequence \eqref{eq:exact seq for E check with R^1} nonetheless come from this original argument suggested by the AI. The use of universal divisors in the proof of Theorem \ref{t-slope} is in turn inspired by the use of the incidence variety. The current proof of Theorem \ref{t:LP-S} stems from our observation that an inverse limit of relative jet bundles that appeared in the AI-generated proof can be replaced by the Fourier-Mukai transform.

\subsection*{Acknowledgement} We would like to thank Adrian Langer, Theodoros Papazachariou and Xiaowei Wang. CX is partially supported by NSF Grant DMS-2201349 and a Simons Investigator grant.
ZZ is partially supported by the NSF Grant DMS-2234736, a Sloan research fellowship and a Packard fellowship.
Both authors are also partially supported by the Simons Collaboration Grant on Moduli of Varieties.

\subsection*{Notation and Conventions}

Throughout we work over an algebraically closed field $\mathbbm{k}$. We assume in Sections \ref{ss-positiveintersection}, \ref{ss-stability}, \ref{s:LP-S} and \ref{s:gHN} that $\mathrm{char}(\mathbbm{k})$  is arbitrary unless we specifically mention; and $\mathrm{char}(\mathbbm{k})=0$ in other sections. 

\section{Preliminaries}\label{s-prelim}

\subsection{K-stability}\label{ss-Kstability}
In this subsection we recall the definition of K-stability and some related invariants of filtrations.  See  \cite[Section 3]{Xu-book} for more background on filtration theory of K-stability.

\begin{defn}[Filtration] \label{defn:filtration}
Let $R=\oplus_{m\in\bN} R_m$ be a graded algebra. By a \emph{linearly bounded multiplicative filtration} (or simply \emph{filtration} for short) $\cF$ of $R$, we mean the data of a family of vector subspaces $\cF^\lambda R_m \subseteq R_m$ for $m \in \bN$ and $\lambda \in \bR$ satisfying:
\begin{enumerate}
\item $\cF^\lambda R_m  \subseteq \cF^{\lambda'} R_m$ when $\lambda \geq \lambda'$;
\item $\cF^\lambda R_m = \cap_{\lambda ' < \lambda} \cF^{\lambda'} R_m$ for  all $\lambda$;
\item There exists $e_-,e_+\in \bR$ such that $\cF^{mx}R_m=0$ for all $x\ge e_+$ and $\cF^{mx}R_m=R_m$ for all $x\le e_-$;
\item $\cF^\lambda R_m \cdot \cF^{\lambda'} R_{m'} \subseteq \cF^{\lambda +\lambda'} R_{m+m'}$.
\end{enumerate}
Given such a filtration $\mathcal{F}$, we set $\cF^{>\lambda} R_m := \bigcup_{\lambda' > \lambda} \cF^{\lambda'} R_m$ and define 
\[
\gr^\lambda_\cF R_m = \cF^\lambda R_m / \cF^{>\lambda} R_m.
\]
\end{defn}

The main case of interest for us is when $R$ is the section ring of a big divisor $L$ on a normal projective variety $X$, i.e. $R=R(X,L):=\oplus_{m\in\bN} H^0(X,mL)$.

\begin{defn}[Limit measure] \label{defn:limit measure}
Let $L$ be a big line bundle on a normal projective variety $X$ of dimension $n$, and let $\mathcal{F}$ be a (linearly bounded multiplicative) filtration on $R=R(X,L)$. For $x\in \mathbb{R}$, we set (see \cite[Section 5.1]{BHJ-filtration})  or \cite[Section 3.1.2]{Xu-book})
\[
\vol(\mathcal{F}R^{(x)})=\lim_{m\to \infty} \frac{\dim \mathcal{F}^{mx}R_m}{m^n/n!}.
\]
For each integer $m$ such that $R_m\neq 0$, define a probability measure on $\mathbb{R}$ by the formula
\[
\nu_m := -\frac{1}{\dim R_m} \frac{\mathrm{d}}{\mathrm{d} x} \dim \mathcal{F}^{mx} R_m = \frac{1}{\dim R_m} \sum_{x\in \mathbb{R}} (\dim \gr^{mx}_{\mathcal{F}} R_m)\cdot \delta_{x}.
\]
Note that the above expression is a finite sum since $\dim R_m<\infty$ and thus there are only finitely many values of $\lambda$ for which $\gr^\lambda_\cF R_m\neq 0$. The limit measure of the filtration $\mathcal{F}$ is defined as
\[
\nu:=-\frac{1}{\vol(L)}\frac{\mathrm{d}}{\mathrm{d} x}\vol(\mathcal{F}R^{(x)})
\]
and we denote by $[\lambda_{\min}(\cF),$ $\lambda_{\max}(\cF)]$ its support. By \cite[Theorem 5.3 and formula before Remark 5.2]{BHJ-filtration}, we have
\begin{equation} \label{eq:limit measure max}
\lambda_{\max}(\mathcal{F})=\sup\{x\in \mathbb{R}\,|\, \mathcal{F}^{mx} R_m\neq 0 \mbox{ for some } m>0\}=\inf\{x\in \mathbb{R}\,|\, \vol(\mathcal{F}R^{(x)})=0\}.
\end{equation}
whereas by \cite[Corollary 5.4]{BHJ-filtration},
\begin{equation} \label{eq:limit measure min}
\lambda_{\min}(\mathcal{F})=\inf\{x\in \mathbb{R}\,|\, \vol(\mathcal{F}R^{(x)}) < \vol(L)\}.    
\end{equation}
By \cite[Theorem 1.11]{BC-Okounkov-body}, the discrete measure $\nu_m$ weakly converges to $\nu$ as $m\to \infty$.
\end{defn} 

\begin{defn}[$S$-invariant] \label{defn:S invariant}
Let $L$ be a big line bundle on a normal projective variety $X$, and let $\cF$ be a (linearly bounded multiplicative) filtration of $R=R(X,L)$. Let $\nu$ be the limit measure of $\cF$. The \emph{$S$-invariant} of $\cF$ is defined as
\begin{equation} \label{eq:S inv defn}
S(\cF) := \int_{\mathbb{R}} x \, \mathrm{d}\nu = e_- +  \frac{1}{\vol(L)}\int_{e_-}^\infty \vol(\mathcal{F}R^{(x)}),    
\end{equation}
where $e_-\le \lambda_{\min}(\mathcal{F})$. Alternatively, we have (see \cite[Lemma 2.9]{BJ-delta})
\[
S(\cF) := \lim_{m \to \infty} S_m(\cF),
\]
where for each $m\in\bN$ such that $R_m \neq 0$, we set
\[
S_m(\cF):= \int_{\mathbb{R}} x \, \mathrm{d}\nu_m = \frac{1}{m\dim R_m}\sum_{\lambda\in\bR} \lambda \dim\gr^\lambda_\cF R_m.
\]
See \cite[Section 3.2]{Xu-book} for more details.
\end{defn}

We will use the following results to compare $S$-invariants of different filtrations.

\begin{lem} \label{lem:compare S}
Let $L$ be a big line bundle on a normal projective variety $X$, and let $\mathcal{F},\mathcal{G}$ be (linearly bounded multiplicative) filtrations of $R=R(X,L)$. Suppose that for all positive integers $m$ and all $\lambda\in\mathbb{R}$, we have $\mathcal{F}^\lambda R_m \subseteq \mathcal{G}^\lambda R_m$. Then $\lambda_{\max}(\mathcal{F})\le \lambda_{\max}(\mathcal{G})$, $\lambda_{\min}(\mathcal{F})\le \lambda_{\min}(\mathcal{G})$, and $S(\mathcal{F})\le S(\mathcal{G})$.
\end{lem}

\begin{proof}
The inequality on $\lambda_{\max}$ follows directly from \eqref{eq:limit measure max}. By assumption we have $\vol(\mathcal{F}R^{(x)})\le \vol(\mathcal{G}R^{(x)})$ for all $x\in \mathbb{R}$, with equality when $x\ll 0$ or $x\gg 0$ (since both filtrations are linearly bounded), this gives the inequality on $\lambda_{\min}$, and the inequality on $S$ follows from \eqref{eq:S inv defn}.
\end{proof}

\begin{lem} \label{lem:limit of limit measure}
Let $L$ be a big line bundle on a normal projective variety $X$. Let $\mathcal{F}_i$ ($i=1,2,\dots$) and $\mathcal{G}$ be (linearly bounded multiplicative) filtrations of $R=R(X,L)$. Suppose that:
\begin{enumerate}
    \item There exists some $e_-,e_+\in \mathbb{R}$ such that $\mathcal{F}_i^{mx}R_m=0$ for all $x\ge e_+$ and $\mathcal{F}_i^{mx}R_m=R_m$ for all $x\le e_-$, for all $i$ and all $m$;
    \item For all $i,m$ and all $\lambda\in\mathbb{R}$, we have $\mathcal{F}_i^\lambda R_m \subseteq \mathcal{F}_{i+1}^\lambda R_m \subseteq \mathcal{G}^\lambda R_m$.
\end{enumerate}
Then:
\begin{enumerate}
    \item The limit measures $\nu_i$ of $\mathcal{F}_i$ weakly converge to a probability measure $\nu$ on $\mathbb{R}$.
    \item If $[\lambda_-,\lambda_+]$ is the support of $\nu$, then $\lambda_+ = \lim_{i\to \infty} \lambda_{\max}(\mathcal{F}_i)$.
    \item $S(\mathcal{G})\ge \lim_{i\to\infty} S(\mathcal{F}_i)$, with equality if and only if $\nu$ equals the limit measure of $\mathcal{G}$.
\end{enumerate}
\end{lem}

\begin{proof}
Let $f_i(x)=\vol(\mathcal{F}_i R^{(x)})\ge 0$ ($i=1,2,\dots$) and $g(x)=\vol(\mathcal{G} R^{(x)})$ which are non-increasing function of $x$. From the assumptions we have $f_i(x)=\vol(L)$ when $x\le e_-$ and $f_i(x)=0$ when $x\ge e_+$ for all $i$, and $f_i(x)\le f_{i+1}(x)\le g(x)$ for all $x\in \mathbb{R}$. Then the limit $f=\lim_{i\to \infty} f_i$ exists, is non-increasing, $f\le g$, and 
\[
\lim_{i\to \infty}\int_{e_-}^{e_+} f_i h\mathrm{d}x = \int_{e_-}^{e_+} f h\mathrm{d}x
\]
for any smooth function $h$ by the dominated convergence theorem. Thus $\nu_i=-\frac{1}{\vol(L)}\frac{\mathrm{d}f_i}{\mathrm{d} x}$ weakly converges to $\nu=-\frac{1}{\vol(L)}\frac{\mathrm{d}f}{\mathrm{d} x}$. This gives (1). By \eqref{eq:limit measure max} we get 
\begin{align*}
\lambda_+ = \inf\{x\in\mathbb{R}\,|\, f(x)=0\} & = \inf\{x\in\mathbb{R}\,|\, f_i(x)=0 \text{ for all } i\} \\ 
&  = \sup_i \lambda_{\max}(\mathcal{F}_i) = \lim_{i\to \infty} \lambda_{\max}(\mathcal{F}_i)    
\end{align*}
This gives (2).

Choose some $c\ll 0$. Then $S(\mathcal{G}) = c+ \int_c^\infty g \mathrm{d}x$. We also have $\lim_{i\to\infty} S(\mathcal{F}_i)  = \int_\mathbb{R} x\mathrm{d}\nu = c+\int_c^\infty f \mathrm{d}x$ where the second equality comes from integration by parts. As $f\le g$ are both non-increasing functions, part (3) follows.
\end{proof}

\begin{defn}[Base ideals] \label{defn:base ideal}
Let $L$ be a line bundle on a normal projective variety $X$, and let $\cF$ be a filtration of $R=R(X,L)$. For $m\ge 0$ and $\lambda\in\bR$, set 
\[
I_{m,\lambda} = I_{m,\lambda}(\cF) := {\rm Im} \left(  \cF^\lambda R_m \otimes \cO_{X}(-mL) \to \cO_X\right)
\]
where the map is induced by the natural evaluation $H^0(X,mL)\otimes \cO_X\to \cO_X(mL)$. For any $t\in \bR$, set 
\[
I^{(t)}_m = I^{(t)}_m(\cF) := I_{m, tm}(\cF).
\]
Then $I^{(t)}_\bullet$ is a graded sequence of ideals on $X$.
\end{defn}

\begin{defn} \label{defn:lc slope}
Let $X$ be a klt weak Fano variety, i.e. a normal projective variety $X$ such that $-K_X$ is $\mathbb{Q}$-Cartier and big and nef. Let $r$ be a positive integer such that $L=-rK_X$ is Cartier, and let $\mathcal{F}$ be a filtration of $R=R(X,L)$. We define the \emph{log canonical slope} of $\mathcal{F}$ as
\[
\mu(\cF) = \mu_X(\cF) := \sup \left\{t\in\bR\,\left|\,\lct(I^{(t)}_\bullet)\ge \frac{1}{r}\right.\right\} 
\]
where $I^{(t)}_\bullet=I^{(t)}_\bullet(\cF)$ is as in Definition \ref{defn:base ideal}. 
\end{defn}

By definition, if $\pi\colon X'\to X$ is a crepant birational morphism (i.e. $K_{X'} = \pi^* K_X$) and we identify $R(X',-rK_{X'})$ with $R(X,-rK_X)$, then $\mu_X(\cF)=\mu_{X'}(\cF)$. In particular, we can compute the log canonical slope on any $\bQ$-factorial modification of $X$ (which exists by \cite{BCHM}).

\begin{lem} \label{lem:lc slope and klt complement}
Let $X$ be a klt weak Fano variety, let $r$ be a positive integer such that $rK_X$ is Cartier, and let $\cF$ be a filtration of $R(X,-rK_X)$. Then for any $t<\mu(\mathcal{F})$, we have $\lct(I^{(t)}_\bullet) > \frac{1}{r}$. In particular, if $m\gg 0$ then there exists some $s\in \cF^{mt}H^0(-mrK_X)$ such that $(X,D)$ is klt, where $D=\frac{1}{mr}\{s=0\}\sim_{\mathbb{Q}} -K_X$.
\end{lem}

\begin{proof}
See \cite[Proposition 3.44]{Xu-book}.
\end{proof}

The following characterization of K-semistability in terms of filtrations is proved in \cite[Corollary 4.4]{XZ-project} (also see \cite[Theorem 3.64]{Xu-book}). We will take it as our definition of K-semistability in this paper.

\begin{thm}
Let $X$ be a klt Fano variety and let $r$ be a positive integer such that $rK_X$ is Cartier. Then $X$ is K-semistable if and only if
\[
\mu(\cF)\ge S(\cF)
\]
for all linearly bounded multiplicative filtrations $\cF$ of $R(X,-rK_X)$.
\end{thm}

\subsection{Positive intersection product, b-divisor and movable curve class}\label{ss-positiveintersection}

Throughout this section, let $X$ be a normal projective variety of dimension $n$. Denote by $\mathrm{Div}(X)$ the free abelian group of Weil divisors on $X$ and let $\mathrm{Div}(X)_\mathbb{R} = \mathrm{Div}(X)\otimes_\mathbb{Z} \mathbb{R}$. We also consider the real vector spaces $N_k(X)_{\bR}$ ($k=0,1,\dots,n$) of numerical equivalence classes of $k$-cycles, as well as the space $N^1(X)_{\bR}$ of numerical Cartier divisor classes ({\it cf.} \cite[Chapter 19]{Ful-intersection-book}).

\begin{defn}
The pseudo-effective cone $\overline{\mathrm{Eff}}(X)\subseteq N^1(X)_\bR$ is the closure of the convex cone generated by classes of effective Cartier divisors in $X$. The big cone $\mathrm{Big}(X)\subseteq N^1(X)_\bR$ is the set of big $\bR$-Cartier $\bR$-divisors; it is also the interior of the pseudo-effective cone.
\end{defn}

\begin{defn}
The movable cone $\overline{\mathrm{Mov}}(X)\subseteq N^1(X)_\bR$ is the closure of the convex cone generated by classes of
Cartier divisors $D$ such that the base locus of the linear system $|D|$ has codimension at least $2$. We say a divisor is movable if its numerical class lies $\overline{\mathrm{Mov}}(X)$.
\end{defn}


\begin{lem} \label{lem:vol drop if subtract pseff}
Let $L,D\in N^1(X)_\mathbb{R}$. Assume that $L$ is big and movable, and $D$ is pseudo-effective. Then $\vol(L-D)=\vol(L)$ if and only if $D=0$.
\end{lem}

\begin{proof}
This follows from \cite[Remark 2.4(ii)]{FKL-volume} (although {\it loc. cit.} assumes that $X$ is smooth, the same result holds by considering an alteration of $X$ as in the proof of \cite[Proposition 2.1]{FKL-volume}).
\end{proof}

We next recall the notion of b-divisors (in the sense of Shokurov). Some of the statements will become cleaner in this language.

\begin{defn}
A \emph{b-divisor} $\mathbf{D}$ over $X$ is an element of $\varprojlim \mathrm{Div}(Y)_\mathbb{R}$, where the limit runs over all normal projective birational models $Y\to X$ of $X$ and the maps between $\mathrm{Div}(\cdot)_\mathbb{R}$ are the pushforward maps. The image of $\mathbf{D}$ in $\mathrm{Div}(Y)_\mathbb{R}$, denoted by $D_Y$, is called the trace of $\mathbf{D}$. A b-divisor $\mathbf{D}$ is said to be \emph{$\mathbb{Q}$-Cartier} (resp. \emph{$\mathbb{R}$-Cartier}) if there exists a birational model $X'\to X$ and a $\mathbb{Q}$-Cartier (resp. $\mathbb{R}$-Cartier) divisor $D'$ on $X'$ such that for any birational morphism $\pi\colon Y\to X'$, we have $D_Y=\pi^*D'$. In this case we set 
\[
H^0(X,\mathbf{D})=H^0(X',D')
\] whenever $D'$ is Cartier. In particular, any $\mathbb{R}$-Cartier $\mathbb{R}$-divisor on $X$ can be viewed as a b-divisor over $X$. The notions of pseudo-effective, big and nef divisors etc., as well as pullback of $\mathbb{R}$-Cartier $\mathbb{R}$-divisors, extend to $\mathbb{R}$-Cartier b-divisors in the obvious way.
\end{defn}

\begin{defn}
For any pseudo-effective $\mathbb{R}$-Cartier $\mathbb{R}$-divisor $D$, we denote by 
\[
D=P_\sigma(D)+N_\sigma(D)
\]
the Nakayama-Zariski decomposition \cite[III.1.12 Definition]{Nak-Zar-decomp}, where $P_\sigma(D)$ is the movable part and $N_\sigma(D)\ge 0$ is the negative part. For any pseudo-effective $\mathbb{R}$-Cartier b-divisor $\mathbf{D}$, we also get a Nakayama-Zariski decomposition $\mathbf{D}=P_\sigma(\mathbf{D})+N_\sigma(\mathbf{D})$ where $P_\sigma(\mathbf{D})$ (resp. $N_\sigma(\mathbf{D})$) is the b-divisor whose trace on any birational model $Y\to X$ is the movable (resp. negative) part of the trace $D_Y$ of $\mathbf{D}$ on $Y$. 
\end{defn}

\begin{lem} \label{lem:negative part non-nef div}
Let $D$ be a pseudo-effective $\mathbb{R}$-Cartier $\mathbb{R}$-divisor on $X$. If $D$ is not nef, then there exists some projective birational morphism $\pi\colon Y\to X$ such that $N_\sigma(\pi^*D)\neq 0$.
\end{lem}

\begin{proof}
Passing to an alteration if necessary, we may assume by \cite[Lemma 4.12]{FKL-volume} that $X$ smooth. Let $H$ be an ample divisor on $X$. Since $D$ is not nef, there exists some $\varepsilon>0$ such that $D+\varepsilon H$ is not nef. By \cite[Example 1.18 and Proposition 2.8]{ELMNP-non-nef-locus}, we see that there exists some birational morphism $\pi\colon Y\to X$ such that $N_\sigma(\pi^*(D+\varepsilon H))\neq 0$. Since $H$ is ample, we have $N_\sigma(\pi^*D)\ge N_\sigma(\pi^*(D+\varepsilon H))$. This gives $N_\sigma(\pi^*D)\neq 0$.
\end{proof}

\begin{defn}
Let $D$ be a big $\mathbb{R}$-Cartier $\mathbb{R}$-divisor on $X$. A Fujita approximation $(\pi\colon X_i\to X,H_i)$ of $D$ is the data of a sequence of birational morphisms $\pi\colon X_i\to X$ with $X_i$ smooth, together with ample $\mathbb{Q}$-Cartier $\mathbb{Q}$-divisors $H_i$ on $X_i$ ($i=1,2,\dots$) such that $\pi^*D-H_i$ is pseudo-effective and $\lim_{i\to\infty} \vol(H_i)\to \vol(D)$. For simplicity, sometimes we also refer to the corresponding sequence $\mathbf{H}_i$ of $\mathbb{Q}$-Cartier b-divisors as the Fujita approximation.
\end{defn}

\begin{lem} \label{lem:limit of Fujita approx in big cone}
Let $D$ be a big $\mathbb{R}$-Cartier $\mathbb{R}$-divisor on $X$ and $\mathbf{H}_i$ ($i=1,2,\dots$) a Fujita approximation of $D$. Let $P_i$ be the trace of $\mathbf{H}_i$ on $X$. Then $\lim_{i\to\infty} P_i = P_\sigma(D)$ in $N_{n-1}(X)_\mathbb{R}$.
\end{lem}

\begin{proof}
This is well-known but we are unable to find a suitable reference. Let $P=P_\sigma(D)$. Passing to an alteration if necessary, we may assume by \cite[Lemma 4.12]{FKL-volume} that $X$ is smooth. Since $\mathbf{H}_i$ is a Fujita approximation, we have $\lim_{i\to \infty} \vol(P_i) = \vol(D) = \vol(P)$. Since $P_i$ is movable, by \cite[Lemma 4.10(ii)]{FKL-volume} we also know that $P-P_i$ is pseudo-effective for all $i$. If $P'$ is the limit of some subsequence of $(P_i)_{i\ge 1}$, then $P-P'$ is also pseudo-effective and $\vol(P') = \vol(P)$. By Lemma \ref{lem:vol drop if subtract pseff}, this gives $P=P'$ in $N^1(X)_\mathbb{R}$.
\end{proof}

\begin{lem} \label{lem:exc coef in Fujita approx}
Let $D$ be a big and movable $\mathbb{R}$-Cartier $\mathbb{R}$-divisor on $X$. Assume that $X$ is $\bQ$-factorial and $D$ is not nef. Then there exist some prime divisor $\Gamma$ that is exceptional over $X$ and some $\varepsilon>0$, such that for any Fujita approximation $\mathbf{H}_i$ ($i=1,2,\dots$) of $D$, if $P_i$ is the trace of $\mathbf{H}_i$ on $X$, then $\mult_\Gamma (P_i - \mathbf{H}_i) > \varepsilon$ for all $i\gg 0$.
\end{lem}

In explicit terms, this means that $\mult_\Gamma (\pi_i^*\pi_{i*}H_i - H_i)>\varepsilon$ if $\pi_i\colon X_i\to X$ is the birational model in the Fujita approximation, chosen so that the center of $\Gamma$ is a divisor on $X_i$.

\begin{proof}
Since $D$ is not nef, by Lemma \ref{lem:negative part non-nef div} we know that $N_\sigma(D)\neq 0$ as a b-divisor. It is effective by definition and exceptional over $X$ as $D$ is movable. Thus we can find some prime divisor $\Gamma$ that is exceptional over $X$ and some $\varepsilon>0$, such that $\mult_\Gamma N_\sigma(D) > \varepsilon$. By Lemma \ref{lem:limit of Fujita approx in big cone}, we have $\lim_{i\to\infty} P_i = D$, thus by \cite[III.1.7 Lemma (1)]{Nak-Zar-decomp} (see also \cite[Theorem 6.1]{Mus-non-nef-locus} in positive characteristic), we get $\lim_{i\to\infty} \mult_\Gamma N_\sigma(P_i) = \mult_\Gamma N_\sigma(D) >\varepsilon$. Since $P_i-\mathbf{H}_i\ge N_\sigma(P_i)$ by the definition of the Nakayama-Zariski decomposition, the result follows.
\end{proof}

\begin{lem} \label{lem:compare negative part}
Let $g\colon X\to Y$ be a surjective equidimensional morphism of projective varieties where $Y$ is smooth. Let $L$ be a big $\mathbb{R}$-Cartier $\mathbb{R}$-divisor on $X$, and let $\mathbf{D}\ge 0$ be a nef $\mathbb{R}$-Cartier b-divisor over $Y$. Assume that $L-g^*\mathbf{D}$ is pseudo-effective. 
Then as b-divisors over $X$ we have
\[
N_\sigma(L-g^*\mathbf{D}) \ge g^*(D_Y-\mathbf{D}),
\]
where $D_Y$ is the trace of $\mathbf{D}$ on $Y$.
\end{lem}

\begin{proof}
Let $\mathbf{B}=D_Y-\mathbf{D}$. Then $\mathbf{B}$ is exceptional over $Y$. Since $\mathbf{D}$ is nef, we have $\mathbf{B}\ge 0$ by the negativity lemma \cite[Lemma 3.39]{KollarMori}. Since $f$ is equidimensional, we have that $g^*\mathbf{B}$ is exceptional over $X$. The result then follows from \cite[III.5.14 Lemma]{Nak-Zar-decomp} (see also \cite{Fuj-Nakayama}) as
\[
L-g^*\mathbf{D} = L-g^*(\mathbf{D}+\mathbf{B})+g^*\mathbf{B} = L-f^*D_Y +g^*\mathbf{B}
\]
is a sum of the pullback of a divisor on $X$ and an effective exceptional divisor over $X$. 
Alternatively, the above equality implies $N_\sigma(L-g^*\mathbf{D}) - g^*\mathbf{B}\sim_{\mathbb{R},X} -P_\sigma(L-g^*\mathbf{D})$, thus this $\mathbb{R}$-divisor satisfies the assumptions of \cite[Lemma 3.4]{Fuj-Nakayama}, hence is effective by {\it loc. cit.}.
\end{proof}

Next we collect a few definitions and facts about curve classes.

\begin{defn}
A class $\alpha\in N_k(X)_\bR$ is called pseudo-effective if it is contained in the closure of the convex cone generated by effective $k$-cycles in $X$. A class $\alpha\in N_k(X)_\bR$ is called movable if it is contained in the closure of the cone generated by members of irreducible families of $k$-cycles which dominate $X$.
\end{defn}

\begin{rem}
By \cite{BDPP} (see also \cite[Theorem 1.4]{Das-nef-curve}), a curve class $\alpha\in N_1(X)_\bR$ is movable if and only if $\alpha\cdot D\ge 0$ for any effective Cartier divisor $D$ on $X$. We will interchangeably use both definitions for movable curve classes.
\end{rem}

\begin{defn} \label{defn:curve class pullback}
Let $f\colon X\to Y$ be a generically finite morphism of normal projective varieties where $Y$ is $\bQ$-factorial. We define the pullback $f^*\colon N_1(Y)_\bR\to N_1(X)_\bR$ of curve classes as the dual of the pushforward of divisors $f_*\colon N^1(X)_\bR \to N^1(Y)_\bR$ through the intersection perfect pairing $N_1(\cdot)_\bR \times N^1(\cdot)_\bR \to \bR$, i.e.
\[
(f^*\alpha\cdot D) = (\alpha\cdot f_*D)
\]
for all $\alpha\in N_1(Y)_\bR$ and $D\in N^1(X)_\bR$ ({\it cf.} \cite[Section 2.1.2]{GKP-movable-semistable}). Since the pushforward of any effective divisor is effective, it follows immediately from the definition (and \cite{BDPP}) that the pullback of any movable curve class is again movable.
\end{defn}

\begin{lem} \label{lem:curve class diagram}
Consider a commutative diagram
\[
\begin{tikzcd}
X'\ar[r,"g"] \ar[d,"f'"'] & X \ar[d,"f"] \\
Y'\ar[r,"h"] & Y
\end{tikzcd}
\]
of surjective morphisms of normal projective varieties. Assume that 
\begin{enumerate}
    \item $f$ is equidimensional with connected fibers, 
    \item $h$ is generically finite, 
    \item $X$ and $Y$ are $\bQ$-factorial, and
    \item the induced map $X'\to X\times_Y Y'$ is birational onto the main component of $X\times_Y Y'$.
\end{enumerate}
Then for any curve class $\alpha\in N_1(X)_\bR$, we have $h^*f_*\alpha = f'_*g^*\alpha$.
\end{lem}

\begin{proof}
By assumption, $g$ is also generically finite. By duality and the way pullback of curve classes is defined, it suffices to prove that
\[
f^*h_*D = g_*f'^*D
\]
for any Cartier divisor class $D\in N^1(Y')_\bR$. For this we may assume that $X'$ is the the main component $X_0$ of $X\times_Y Y'$ (we no longer need $X'$ to be normal for the rest of the proof). To see this, note that $f^*h_*D$ is clearly independent of $X'$, while for the induced birational morphism $\pi\colon X'\to X_0$ we have $\pi_*\pi^*=\mathrm{id}$ on Cartier divisor classes by \cite[Example 1.2.3]{Ful-intersection-book} and the projection formula. In particular, we may replace $X'$ by $X_0$ and compute $g_*f'^*D$ on $X_0$.


In this case $f'$ is equidimensional, hence pullback of a Weil divisor is well-defined, and the question reduces to checking $f^*h_* D = g_*f'^* D$ for any Weil divisor $D$ on $Y'$. This is a local question, and we may assume that $D$ is irreducible. If $D$ is $h$-exceptional, then as $f$ is equidimensional we know that $f'^*D$ is also $g$-exceptional, hence $f^*h_* D = 0 = g_*f'^* D$. If $D$ is not $h$-exceptional, then $f$ is flat over the generic point of $h(D)$, and we may identify $X'$ with $X\times_Y Y'$ over the generic point of $D$. The equality $f^*h_* D = g_*f'^* D$ then follows from the same calculation as in the proof of \cite[Proposition 1.7]{Ful-intersection-book}.
\end{proof}

\begin{defn} \label{def:big movable curve}
A movable curve class $\alpha\in N_1(X)_\bR$ is called big if  $\alpha^\perp \cap \overline{\mathrm{Mov}}(X)=\{0\}$, where
\[
\alpha^\perp := \{D\in N^1(X)_\bR \,|\,\alpha\cdot D=0\}.
\]
\end{defn}

For example, if $n=\dim X$ and $\alpha = H_1\cdot \dots\cdot H_{n-1}$ for some ample divisor class $H_1,\dots,H_{n-1}\in N^1(X)_\bR$, then $\alpha$ is big.

\begin{rem}
Note that our definition of big movable curve class differs from some of the other definitions in the literature. For example, \cite[Definition 2.3]{GKP-movable-semistable} called a curve class big if it is in the interior of the movable cone. The latter condition is more restrictive than ours and is in fact equivalent to $\alpha^\perp \cap \overline{\mathrm{Eff}}(X) = \{0\}$. In our context, Definition \ref{def:big movable curve} seems more natural as it is better behaved under birational operations (whereas the version in \cite{GKP-movable-semistable} is not).
\end{rem}

\begin{lem} \label{lem:big mov pullback}
Let $f\colon X\to Y$ be a generically finite morphism of normal projective varieties, where $Y$ is $\bQ$-factorial, and let $\alpha\in N_1(Y)_\bR$ be a big movable curve class. Then $f^*\alpha \in N_1(X)_\bR$ is also a big movable class.
\end{lem}


\begin{proof}
Let $D\in (f^*\alpha)^\perp \cap \overline{\mathrm{Mov}}(X)$. By definition we get $\alpha\cdot f_*D  = f^*\alpha\cdot D = 0$, hence $f_*D=0$ as $\alpha$ is big. In particular, $(f_*D\cdot H^{n-1})=0$ for any ample divisor $H$ on $Y$, where $n=\dim Y$. By the projection formula we get $(D\cdot f^*H^{n-1})=0$. Since $f$ is generically finite, we know that $f^*H$ is big and there exists some ample divisor $A$ on $X$ such that $f^*H-A$ is pseudo-effective. The following Lemma \ref{lem:intersection ineq} then gives
\[
0 = (D\cdot f^*H^{n-1}) \ge (D\cdot A^{n-1})\ge 0.
\]
Thus $(D\cdot A^{n-1})=0$ and hence $D=0$ as $A$ is ample.
\end{proof}

\begin{lem} \label{lem:intersection ineq}
Let $D\in \overline{\mathrm{Mov}}(X)$, and let $P_i,P'_i \in N^1(X)_\bR$ ($i=2,\dots,n$) be nef classes such that $P_i-P'_i$ is pseudo-effective for all $i$. Then
\[
(D\cdot P_2\cdot\ldots\cdot P_n) \ge (D\cdot P'_2\cdot\ldots\cdot P'_n).
\]
\end{lem}

\begin{proof}
We have
\[
(D\cdot P_2\cdot\ldots\cdot P_n) - (D\cdot P'_2\cdot\ldots\cdot P'_n) = \sum_{i=2}^n \big(D\cdot P_2\cdot\ldots\cdot (P_i - P'_i)\cdot P'_{i+1}\cdot\ldots\cdot P'_n \big).
\]
Since $P_i-P'_i$ is pseudo-effective for all $i$, the result follows as for any movable divisor $D$, any pseudo-effective divisor $D'$, and any nef divisors $L_2,\dots,L_n$ we have $(D\cdot D'\cdot L_2\cdot\ldots\cdot L_n)\ge 0$.
\end{proof}

\begin{lem} \label{lem:big mov pushforward}
Let $f\colon X\to Y$ be a surjective morphism of normal projective varieties and let $\alpha\in N_1(X)_\bR$ be a big movable curve class. Then $f_*\alpha \in N_1(Y)_\bR$ is also a big movable class. 
\end{lem}

\begin{proof}
Let $D\in (f_*\alpha)^\perp \cap \overline{\mathrm{Mov}}(Y)$. By projection formula we get $\alpha\cdot f^*D  = f_*\alpha\cdot D = 0$, hence $f^*D=0$ as $\alpha$ is big. Since $f$ is surjective, $N_1(X)$ surjects onto $N_1(Y)$, thus $N^1(Y)_\bR$ injects into $N^1(X)_\bR$ and in particular $D=0$.
\end{proof}

We next recall the definition of the positive intersection product. For any $\alpha,\beta\in N_k(X)_\bR$, we write $\alpha\ge \beta$ if $\alpha-\beta$ is pseudo-effective. This defines a partial ordering on $N_k(X)_\bR$. 

\begin{defn}[{\cites{BFJ-vol-differentiable,Cut-Teissier}}] \label{def:pos intersect}
Let $0\le k< n$ be an integer and let $D_1,\dots,D_{n-k}\in N^1(X)_\bR$ be big classes. The positive intersection product $\langle D_1\cdot D_2\cdot \ldots\cdot D_{n-k} \rangle$ is defined as the least upper bound of the set of classes
\[
\pi_*(P_1\cdot \ldots \cdot P_{n-k}) \in N_k(X)_\bR
\]
where $\pi\colon \tX\to X$ is a proper birational morphism and $P_1,\dots,P_{n-k}$ are nef $\bR$-Cartier $\bR$-divisors on $\tX$ such that $\pi^*D_i-P_i$ is pseudo-effective for $i=1,\dots,n-k$.
\end{defn}

We will only use the positive intersection product in the case when $k=0,1$. Note that by definition, $\langle D_1\cdot D_2\cdot \ldots\cdot D_{n-1} \rangle$ is movable for any big classes $D_1,\dots,D_{n-1}\in N^1(X)_\bR$.


\begin{rem} \label{rem:dominate given model}
By construction (see e.g. \cite[Proposition 2.3 and Lemma 2.6]{BFJ-vol-differentiable}), in the definition of the positive intersection product it suffices to consider tuples $(\pi\colon \tX\to X,P_1,\dots,P_{n-1})$ that dominates a given one, i.e., if $\psi\colon X'\to X$ is proper birational and $P'_1,\dots,P'_{n-1}$ are nef $\bR$-Cartier $\bR$-divisors on $X'$ such that $\psi^*D_i - P'_i$ is pseudo-effective, then in Definition \ref{def:pos intersect} it is enough to consider birational morphisms $\tX\to X$ that factors through $\varphi\colon \tX\to X'$ and nef $\bR$-Cartier $\bR$-divisors $P_i$ such that $P_i-\varphi^* P'_i$ is also pseudo-effective.
\end{rem}

\begin{lem} \label{lem:pos intersection ineq}
Let $D_1,D_2\in N^1(X)_\bR$ be big classes such that $D_1-D_2$ is pseudo-effective. Then we have
\[
\langle D_1^{n-1}\rangle \cdot D \ge \langle D_2^{n-1}\rangle \cdot D
\]
for any movable divisor class $D\in N^1(X)_\bR$.
\end{lem}

\begin{proof}
By definition and the projection formula, it suffices to show that
\[
\langle D_1^{n-1}\rangle \cdot D \ge \pi_*(P'_1\cdot \ldots \cdot P'_{n-1}) \cdot D = (P'_1\cdot \ldots \cdot P'_{n-1}\cdot \pi^*D)  
\]
for any proper birational morphism $\pi\colon \tX\to X$ and any nef class $P'_1,\dots,P'_{n-1}\in N^1(\tX)_\bR$ such that $\pi^*D_2-P'_i$ is pseudo-effective for all $i$. Since $D_1-D_2$ is pseudo-effective, we see that $\pi^*D_1 - P'_i = \pi^*(D_1-D_2)+\pi^*D_2-P'_i$ is also pseudo-effective. Thus by Remark \ref{rem:dominate given model}, we can further reduce to showing that 
\[
\pi_*(P_1\cdot \ldots \cdot P_{n-1}) \cdot D = (P_1\cdot \ldots \cdot P_{n-1}\cdot \pi^*D) \ge (P'_1\cdot \ldots \cdot P'_{n-1}\cdot \pi^*D)
\]
for any $\pi\colon \tX\to X$ as above and any nef class $P_1,\dots,P_{n-1}\in N^1(\tX)_\bR$ such that $\pi^*D_1-P_i$ and $P_i-P'_i$ are both pseudo-effective for all $i$. This follows from Lemma \ref{lem:intersection ineq} as $D$ is movable.
\end{proof}

The following result will be important for the formulation of some subsequent statements. Roughly speaking, it allows one to take the ``$(n-1)$-th root'' of a big movable curve class.

\begin{thm} \label{thm:(n-1)-th root of curve class}
For any big movable curve class $\alpha\in N_1(X)_\bR$ on a smooth projective variety $X$, there exists a big and movable $\bR$-divisor class $D\in N^1(X)_\bR$ such that $\alpha = \langle D^{n-1} \rangle$. 
\end{thm}

\begin{proof}
This follows from \cite[Theorem 1.10]{LX-curve-vol}.
\end{proof}

\subsection{Stability of torsion free sheaves}\label{ss-stability}

In this section we recall some basic facts about stability of torsion free sheaves. Throughout this section, let $X$ be a normal projective variety of dimension $n$, and let $\alpha\in N_{n-1}(X)^*_\bR$ be a linear function such that 
\begin{equation} \label{eq:alpha in dual of pseff cone}
    (D\cdot \alpha):=\alpha([D])\ge 0
\end{equation}
for any effective Weil divisor $D$ on $X$. This is to give a unified treatment ({\it cf.} \cite{JLR-slope-stability} for a more extensive discussion) of the following two cases of main interest:
\begin{enumerate}
    \item $X$ is $\bQ$-factorial and $\alpha\in N_1(X)_\bR$ is a movable curve class, or
    \item $\alpha=H_1\cdot\dots\cdot H_{n-1}$ for some nef $\mathbb{R}$-Cartier divisors $H_i\in N^1(X)_\bR$.
\end{enumerate}
For any torsion free coherent sheaf $E\neq 0$ on $X$, we define the slope of $E$ with respect to $\alpha$ as
\[
\mu(E) = \mu_\alpha (E) := \frac{(\det(E)\cdot \alpha)}{\mathrm{rank}(E)}.
\]
We say that $E$ is semistable (or $\alpha$-semistable) if for any nonzero proper subsheaf $F\subseteq E$ we have $\mu(F)\le \mu(E)$. Note that $E$ is semistable if and only if its reflexive hull $E^{**}$ is semistable, as numerical divisor classes and slopes are unaffected when modifying a sheaf along a subset of codimension at least $2$. 
We say that $E$ is strongly semistable (or strongly $\alpha$-semistable) if $\mathrm{char}(\mathbbm{k})=0$ and $E$ is semistable, or $\mathrm{char}(\mathbbm{k})>0$ and all the Frobenius pullbacks of $E$ are semistable. 

The maximal and minimal slopes of $E$ are defined as
\begin{align*}
\mu_{\max}(E) = \mu_{\max,\alpha}(E) & := \max\{\mu(F) \,|\, F \subseteq E, F \neq 0\}, \\\quad \mu_{\min}(E) = \mu_{\min,\alpha}(E) & := \min\{\mu(F) \,|\, E \twoheadrightarrow F, F \neq 0\}.
\end{align*}
Note that $\mu_{\min}(E) = -\mu_{\max}(E^*)$. By the same proofs in \cite[Sections 2.3 and 2.5]{GKP-movable-semistable} (which only use the condition \eqref{eq:alpha in dual of pseff cone}, {\it cf.} \cite[Proposition 4.7]{JLR-slope-stability}), every torsion free sheaf $E$ has a (unique) maximal destabilizing subsheaf, i.e. a maximal subsheaf $E'\subseteq E$ such that $\mu(E')=\mu_{\max}(E)$. Moreover, as in \cite[Section 2.6]{GKP-movable-semistable}, $E$ admits a Harder-Narasimhan filtration. 


\begin{defn}
For any torsion-free sheaf $E$ on $X$, its Harder-Narasimhan (HN) filtration $\cF_{\HN,\alpha}^\lambda$ with respect to $\alpha$ is defined by
\[
\cF_{\HN,\alpha}^\lambda E:= \mbox {union of all subsheaves $E'\subseteq E$ with }\mu_{\min,\alpha}(E')\ge \lambda.
\]
In other words, $\cF_{\HN,\alpha}^\lambda E$ is the (unique) subsheaf $E_i$ in the Harder-Narasimhan filtration
\[
0=E_0\subseteq E_1\subseteq \cdots E_{i-1}\subseteq E_{i}\subseteq E_{i+1}\subseteq \cdots =E
\]
of $E$, such that the (semistable) graded piece $E_i/E_{i-1}$ has slope at least $\lambda$ while the slope of $E_{i+1}/E_i$ is strictly less than $\lambda$. 
\end{defn}

For ease of notation, when the curve class $\alpha$ is clear from the context we will often drop it from the subscript.

\begin{lem} \label{l:HN multiplicative}Assume $\mathrm{char}(\mathbbm{k})=0$. 
For any morphism $E_1\otimes E_2 \to E$ of torsion free sheaves on a normal projective variety and any $\lambda_1,\lambda_2\in \bR$, the image of $\cF_\HN^{\lambda_1}E_1\otimes \cF_\HN^{\lambda_2}E_2$ in $E$ is contained in $\cF_{\HN}^{\lambda_1+\lambda_2} E$.
\end{lem}

\begin{proof}
This follows from \cite[Theorem 4.2]{GKP-movable-semistable}\footnote{Note that the proof of this result in \cite{GKP-movable-semistable} uses \cite[Proposition 6.1]{CP-stability} whose proof is analytic. An algebraic proof of {\it loc. cit.} is given in \cite[Proposition 5.2]{CP-stability} but it appears to contain a gap: it claims that if $\pi\colon \tX\to X$ is a birational morphism, $\alpha=\pi_*h$ for some complete intersection class $h$ on $\tX$, and $E$ is an $\alpha$-stable vector bundle on $X$, then $\pi^*E$ is $h$-stable. This is not true in general, since $h$ is not the pullback of some curve class on $X$, hence the maximal destabilizing subsheaf of $\pi^*E$ (with respect to $h$) need not descend to $X$. An explicit counterexample is when $\pi$ is the blowup of $\bP^2$ at a point, $h=(m+1)\pi^*l-me$ for some $m\gg 0$ (here $l$ is the class of a line in $\bP^2$ and $e$ is the exceptional curve), and $E=T_{\bP^2}$. Nonetheless, one can show that reflexive tensor product of semistable sheaves are semistable by following the same algebraic argument in \cite{RR-instab-flag}. Although semistability is only defined with respect to ample line bundles in {\it loc. cit. }, the proof given there does not rely on restriction theorems and hence works for general movable curve classes.} and the fact that for any surjective homomorphism $E \twoheadrightarrow E'$, we have $\mu_{\min}(E')\ge \mu_{\min}(E)$.
\end{proof}


The HN filtration of a torsion free sheaf $E$ on $X$ induces a filtration on the space $H^0(X,E)$ of global sections by
\[
\cF_{\HN}^\lambda H^0(X,E):=H^0(X,\cF_{\HN}^\lambda E).
\]
We will come back this in Section \ref{s-proof}.



\begin{lem} \label{lem:generically finite pullback semistable}
Let $\pi\colon X'\to X$ be a generically finite morphism of normal projective varieties. Then for any strongly $\alpha$-semistable torsion free sheaf $E$ on $X$, the pullback $\pi^{[*]}E$ is also strongly $\pi^*\alpha$-semistable.
\end{lem}

Here the pullback $\pi^*\alpha$ is defined as the dual of the pushforward map $\pi_*\colon N_{n-1}(X')_{\mathbb{R}}\to N_{n-1}(X)_{\mathbb{R}}$. When $X$ is $\mathbb{Q}$-factorial, this agrees with Definition \ref{defn:curve class pullback}. In the case $\alpha=H_1\cdot\dots\cdot H_{n-1}$ for some nef $\mathbb{R}$-Cartier divisors $H_i$, we have $\pi^*\alpha=\pi^*H_1\cdot\dots\cdot \pi^*H_{n-1}$.


\begin{proof}
See \cite[Theorem 5.1, 5.2 and Lemma 5.4]{JLR-slope-stability}.
\end{proof}

\begin{lem} \label{lem:detect semistability on open set}
Let $\pi\colon X'\to X$ be a birational morphism of normal projective varieties of degree $d$, and let $E$ (resp. $E'$) be a torsion free sheaf on $X$ (resp. $X'$) such that $\pi^*E$ and $E'$ are isomorphic over the locus where $\pi$ is an isomorphism. Then
\begin{enumerate}
    \item $\mu_\alpha(E)=\mu_{\pi^*\alpha}(E')$, $\mu_{\max,\alpha}(E) = \mu_{\max,\pi^*\alpha}(E')$, $\mu_{\min,\alpha}(E) = \mu_{\min,\pi^*\alpha}(E')$, and
    \item $E$ is $\alpha$-semistable if and only if $E'$ is $\pi^*\alpha$-semistable.
\end{enumerate}
\end{lem}

\begin{proof}
See \cite[Proposition 4.18]{JLR-slope-stability}.
\end{proof}

\begin{cor} \label{cor:max/min slope gen finite pullback}
Assume that $\mathrm{char}(\mathbbm{k})=0$. Let $\pi\colon X'\to X$ be a generically finite morphism of normal projective varieties. Then for any torsion free sheaf $E$ (resp. $E'$) on $X$ (resp. $E'$) such that $E'$ and $\pi^*E$ are isomorphic over a big open set of the locus where $\pi$ is finite, we have $\mu_{\max,\pi^*\alpha}(E') = \deg(\pi)\cdot \mu_{\max,\alpha}(E)$ and $\mu_{\min,\pi^*\alpha}(E') = \deg(\pi)\cdot \mu_{\min,\alpha}(E)$.
\end{cor}

\begin{proof}
Since $\mu_{\min}(E) = -\mu_{\max}(E^*)$, it suffices to prove the statement on maximal slope. By Stein factorization and Lemma \ref{lem:detect semistability on open set}, we reduce to the case that $\pi$ is finite and $E'=\pi^{[*]}E$. Passing to the Galois closure, we may further assume that $\pi$ is Galois. The uniqueness of the maximal destabilizing subsheaf implies that it is Galois invariant, thus if $E'\subseteq E$ is the maximal destabilizing subsheaf, then $\pi^{[*]}E'$ is the maximal destabilizing subsheaf of $\pi^{[*]}E$. Since $\pi$ is finite, for any Weil divisor $D$ on $X$, we have $\pi_*\pi^*D = \deg(\pi)\cdot D$, and hence $\mu_{\pi^*\alpha}(\pi^{[*]}E') = \deg(\pi)\cdot \mu_\alpha(E')$. The result then follows.
\end{proof}

\begin{lem} \label{lem:slope of f_*}
Let $E$ be a torsion free sheaf on a normal projective variety $X$ of dimension $n$ and let $X\to \bP^n$ be a generically finite morphism of degree $d$. Then
\[
\mu_{\max}(f_*E)\le \frac{\mu_{\max}(E)}{d},
\]
where slopes are computed with respect to the hyperplane class on $\bP^n$ (and its pullback to $X$).
\end{lem}

\begin{proof}
Let $E'\subseteq f_*E$ be the maximal destabilizing subsheaf. Then $E'$ is semistable and $\mu(E')=\mu_{\max}(f_*E)$. By adjunction, we get a nonzero map $f^{[*]}E'\to E$, thus $\mu_{\min}(f^{[*]}E')\le \mu_{\max}(E)$. By \cite[Theorem 2.1 and Remark 2.2]{MR-hom-bundle}, we know that $E'$ is strongly semistable, hence $f^*E'$ is semistable by Lemma \ref{lem:generically finite pullback semistable} and thus $\mu_{\min}(f^{[*]}E') = \mu(f^{[*]}E')=d\cdot \mu(E')$, the lemma then follows by combining the (in)equalities above.
\end{proof}

\begin{lem} \label{lem:h^0 when max slope <= 0}
Let $E$ be a torsion free sheaf of rank $r$ on $X$. Assume that $\mu_{\max}(E)\le 0$. Then the evaluation map $\varphi\colon H^0(X,E)\otimes \mathcal{O}_X \to E$ is injective. In particular, 
\begin{enumerate}
    \item there exists an open dense subset $U\subset X$ such that for all $x\in U$, the restriction map $H^0(X,E)\to E_x:=E\otimes k(x)$ is injective, 
    \item $h^0(X,E)\le r$, with equality if and only if there exists an exact sequence
    \[
    0\to \mathcal{O}_{X}^{\oplus r}\to E\to Q\to 0
    \]
    for some torsion sheaf $Q$ such that $c_1(Q)\cdot \alpha = 0$.
\end{enumerate}
\end{lem}

\begin{proof}
Let $V=H^0(X,E)$, let $E'=\mathrm{im}(\varphi)$ and let $F=\ker(\varphi)$. Since $\mu_{\max}(E)\le 0$, we have $\mu(E')\le \mu(E)=0$. On the other hand $\mu(E')\ge 0$ since it is globally generated, hence $\mu(E')=0$ and it follows that $\mu(F)=0$. As $F$ is a reflexive subsheaf of the (trivial) polystable vector bundle $V\otimes \mathcal{O}_X$ of degree $0$, we see that $F=W\otimes \mathcal{O}_X$ for some subspace $W\subseteq V$. But then $W$ is contained in the kernel of $H^0(\varphi)=\mathrm{id}\colon V\to H^0(X,E)$, which gives $W=0$ and thus $F=0$.

In particular, $E'\cong H^0(X,E)\otimes \mathcal{O}_X$ and we have a natural injection $H^0(X,E)\to E'_x$ at every closed point $x\in X$. If $U$ is the open subset where $E/E'$ is locally free, then $E'_x\to E_x$ is also injective which gives (1). It also follows that $\dim V\le \mathrm{rank}(E')\le \mathrm{rank}(E)=r$. If equality holds, then $\varphi$ is an injective map of torsion free sheaves of the same rank, hence it is generically an isomorphism and $Q:=\mathrm{coker}(\varphi)$ is a torsion sheaf. Since $E$ has degree $\le 0$, we get $c_1(Q)\cdot \alpha = 0$. Conversely, if there exists an exact sequence $0\to \mathcal{O}_{X}^{\oplus r}\to E\to Q\to 0$ then $h^0(X,E)\ge r$.
\end{proof}

\begin{lem} \label{lem:equidim pushforward reflexive}
Let $f\colon X\to Y$ be an equidimensional projective surjective morphism of normal varieties, and let $E$ be a reflexive sheaf on $X$. Then $f_*E$ is a reflexive sheaf on $Y$.
\end{lem}

\begin{proof}
Clearly $G:=f_*E$ is torsion free. By shrinking $Y$ we may assume that $Y$ is affine, and it suffices to show that for any big open subset $U\subseteq Y$, the restriction map $H^0(Y,E)\to H^0(U,E|_U)$ is an isomorphism. But this map is identical to the restriction map 
\[
H^0(X,E)\to H^0(V,E|_V)
\]
where $V:=f^{-1}(U)$. As $f$ is equidimensional by assumption, we know that $V$ is a big open subset of $X$, thus the result follows as $E$ is reflexive.
\end{proof}

\section{A generalization of Le Potier-Simpson theorem} \label{s:LP-S}
Throughout this section we assume that the base field is of any characteristic. We prove an optimal version of generalized Le Potier-Simpson theorem, and study the case when equality is almost attained in the generalized Le Potier-Simpson theorem.

\subsection{Generalized Le Potier-Simpson theorem} \label{ss:LP-S}
In this subsection, we prove a generalization of the Le Potier-Simpson theorem ({\it cf.} \cite[Section 3.3]{HL-sheaf-book}). Before we state the precise results let us fix some notation. 

\begin{setup} \label{setup:LP-S}
Let $X$ be a normal projective variety of dimension $n$, let $E$ be a torsion free coherent sheaf of rank $r$ on $X$, and let $V$ be a subspace of $H^0(X,E)$. Let $f\colon X\to \mathbb{P}^N$ be a non-degenerate, generically finite morphism, and let $L=\mathcal{O}_X(1)=f^*\mathcal{O}_{\mathbb{P}^N}(1)$. Let $d=L^n$, and let $\mu=\frac{\mu_{\max}(E)}{d}$ be the normalized maximal slope of $E$, where slopes of torsion free sheaves on $X$ are computed with respect to $\alpha=L^{n-1}$. 

Let $H_1,H_2,\dots, H_n$ be general hyperplanes in $\mathbb{P}^N$ and let $D_j=f^*H_j$. For $j=1,\dots,n$, let $\Lambda_j = H_1\cap\dots\cap H_j \subseteq \mathbb{P}^N$, and let $X_j = D_1\cap \dots\cap D_j$ (i.e. scheme-theoretic intersection of hyperplane sections). We also set $X_0=X$. 
For any subscheme $Y\subseteq X$, we denote by $V_Y$ the image of $V$ under the restriction map $H^0(X,E)\to H^0(Y,E|_Y)$, and let
\[
V_j:=V_{X_j}\subseteq H^0(X_j,E|_{X_j}) 
\]
\end{setup}

Our generalization of the Le Potier-Simpson theorem comes from the following result.

\begin{thm} \label{thm:Le Potier-Simpson linear series}
Setup as in \ref{setup:LP-S}. Then for all $j=1,\dots,n$ we have
\begin{equation} \label{e:LP-S linear series}
\dim V_{n-j} \le \dim V_{n-j+1}\cdot \left(1+\frac{\mu}{j} \right).
\end{equation}
In particular, $h^0(X,E(-1))\le \frac{\mu}{\mu+n}\cdot h^0(X,E)$. 
\end{thm}

The following (immediate) corollary gives an optimal generalization of the Le Potier-Simpson theorem (in the form of \cite[Corollary 3.3.3]{HL-sheaf-book}) and Langer's theorem \cite[Theorem 3.3]{Langer-section-bound}. Recall that for any $\lambda\in\mathbb{R}$ and $n\in \mathbb{N}$, we set
\[
\binom{\lambda}{n}:=\frac{\lambda(\lambda-1)\cdots(\lambda-n+1)}{n!}.
\]

\begin{cor} \label{cor:optimal LP-S}
Let $X$ be a normal projective variety of dimension $n$, let $L$ be a basepoint-free big line bundle on $X$, and let $E\neq 0$ be a torsion free coherent sheaf of rank $r$ on $X$. Then
\begin{equation} \label{eq:optimal LP-S}
h^0(X,E)\le \begin{cases}
r L^n \binom{\frac{\mu_{\max}(E)}{L^n}+n}{n}, & \text{if } \mu_{\max}(E) \ge 0, \\
0, & \text{if } \mu_{\max}(E) < 0.
\end{cases}
\end{equation}
Moreover, if $\mu_{\max}(E) \ge 0$, then equality holds if and only if $L=f^*\mathcal{O}_{\mathbb{P}^n}(1)$ for some birational morphism $f\colon X\to\mathbb{P}^n$, and there exists an exact sequence
\[
0\to f^*\mathcal{O}_{\mathbb{P}^n}(k)^{\oplus r}\to E\to Q\to 0
\]
for some integer $k\in\mathbb{N}$ and some torsion sheaf $Q$ supported on the exceptional locus of $f$.
\end{cor}

In particular, if in addition we assume that $L$ is ample, then equality holds if and only if $X\cong \mathbb{P}^n$, $L\cong \mathcal{O}_{\mathbb{P}^n}(1)$, and $E\cong \mathcal{O}_{\mathbb{P}^n}(k)^{\oplus r}$ for some integer $k\in\mathbb{N}$.

\begin{rem}
When $\mu_{\max}(E)\ge 0$, it was classically known as in \cite[Section 3]{HL-sheaf-book} that when $\mathrm{char}(\mathbbm{k})=0$, we have 
\[
h^0(X,E)\le \frac{r L^n}{n!}\left(\frac{\mu_{\max}(E)}{L^n}+n+\frac{r-1}{2}\right)^n  \, .
\]
Later \cite[Theorem 3.3]{Langer-section-bound} removes the assumption on $\mathrm{char}(\mathbbm{k})$ and improves the bound to
\[
h^0(X,E)\le r L^n\binom{\frac{\mu_{\max}(E)}{L^n}+n+f(r)}{n}  \,,
\]
where $f(r)=-1+\sum_{i=1}^r\frac{1}{i}\sim \log(r)$. 
Our result not only gives a better bound that is linear in the rank $r$, but also makes it possible to characterize the equality case. These points will be crucial for our later study of the equality case of Theorem \ref{thm-HN filtration}(3).
\end{rem}

We give two different proofs of \eqref{eq:optimal LP-S}, each being interesting on its own, but the equality case is easiest to see using Theorem \ref{thm:Le Potier-Simpson linear series}, so we present this proof first as a motivation for Theorem \ref{thm:Le Potier-Simpson linear series}. The real purpose of Theorem \ref{thm:Le Potier-Simpson linear series} will only come up later when we study the $S$-invariant of the HN-filtration on section rings.

\begin{proof}[Proof of Corollary \ref{cor:optimal LP-S} assuming Theorem \ref{thm:Le Potier-Simpson linear series}]
We may assume that $\mu=\frac{\mu_{\max}(E)}{L^n} \ge 0$ (otherwise $H^0(X,E)=0$ and there is nothing left to prove). Let $V=H^0(X,E)$, and let $f$ be the morphism induced by the complete linear system $|L|$. We use the notation of Setup \ref{setup:LP-S} and let $D=X_1$ which is a general member of $|L|$. In particular, $V_0=V$ and $X_n$ is a zero dimensional subscheme of length $d=L^n$ supported on the locus where $X$ is smooth and $E$ is locally free. It follows that $E|_{X_n}\cong \mathcal{O}_{X_n}^{\oplus r}$ and hence 
\[
\dim V_n \le h^0(X_n,E|_{X_n}) \le dr.
\]
Applying Theorem \ref{thm:Le Potier-Simpson linear series} inductively then gives
\[
h^0(X,E)=\dim V_0 \le \dim V_n \cdot \prod_{j=1}^n \left(1+\frac{\mu}{j}\right) \le dr \binom{\mu+n}{n}
\]
which is \eqref{eq:optimal LP-S}. When equality holds, all the inequalities above must be equalities. In particular, 
\[
\dim V_1 = dr\binom{\mu+n-1}{n-1}.
\]
We shall characterize the equality case by induction on $\lceil \mu \rceil$. If $\lceil \mu \rceil=0$, then $\mu=0$ (since we assume it is $\ge 0$), and $h^0(X,E)=dr$. By Lemma \ref{lem:h^0 when max slope <= 0}, we see that $d=L^n=1$ and there exists an exact sequence 
\[
0\to \mathcal{O}_X^r\to E \to Q\to 0
\]
for some torsion sheaf $Q$ such that $c_1(Q)\cdot L^{n-1}=0$. In particular, as $L$ is basepoint free, the induced morphism $f$ is birational onto $\mathbb{P}^n$. Moreover, since $E$ is torsion free and $\mathcal{O}_X$ is $S_2$, the long exact sequence of local cohomology shows that $\Supp(Q)$ is of pure codimension $1$, hence it is supported on the exceptional locus of $f$ (otherwise $c_1(Q)\cdot L^{n-1}>0$). Thus the theorem holds when $\mu=0$. If $\lceil \mu \rceil\ge 1$ (in other words, $\mu>0$), then 
\[
h^0(X,E\otimes L^{-1})) = \dim V_0 - \dim V_1 = dr \binom{\mu+n}{n} - dr \binom{\mu+n-1}{n-1} = dr \binom{\mu+n-1}{n}.
\]
Note that $\frac{\mu_{\max}(E\otimes L^{-1})}{L^n} = \mu - 1$. It follows that the equality in \eqref{eq:optimal LP-S} is also satisfied by $E\otimes L^{-1}$. The conclusion then follows immediately from the induction hypothesis. 
\end{proof}

The following second proof of \eqref{eq:optimal LP-S} is pointed out to us by Adrian Langer. It only uses the $j=n$ case of Theorem \ref{thm:Le Potier-Simpson linear series}.

\begin{proof}[Second proof of \eqref{eq:optimal LP-S} assuming Theorem \ref{thm:Le Potier-Simpson linear series}]
Let $\mu=\frac{\mu_{\max}(E)}{L^n}$ as before. By Theorem \ref{thm:Le Potier-Simpson linear series}, we have
\begin{equation} \label{eq:h^0(E) vs h^0(E(m))}
h^0(X,E)\le \frac{\mu+1}{\mu+1+n} h^0(X,E(1)) \le \dots \le \prod_{i=1}^m\frac{\mu+i}{\mu+i+n} h^0(X,E(m))
\end{equation}
for any $m\in \mathbb{N}$. Note that 
\[
\lim_{m\to\infty} \frac{m^n}{n!} \prod_{i=1}^m\frac{\mu+i}{\mu+i+n} = \binom{\mu+n}{n}.
\]
By Riemann-Roch, we also have $h^0(X,E(m)) = r(L^n)\frac{m^n}{n!} + O(m^{n-1})$ as $m\to\infty$. Thus \eqref{eq:optimal LP-S} follows by letting $m\to\infty$ in \eqref{eq:h^0(E) vs h^0(E(m))}. 
\end{proof}

We proceed to the proof of Theorem \ref{thm:Le Potier-Simpson linear series} when $X$ is $\mathbb{P}^n$. The general case of Theorem \ref{thm:Le Potier-Simpson linear series} will reduce to this by a standard argument.

\begin{thm} \label{thm:LP-S P^n}
Let $E$ be a torsion-free coherent sheaf on $\mathbb{P}^n$ and let $V\subseteq H^0(X,E)$ a subspace. Let $\Lambda_j$ be a general linear subspace of codimension $j$, and let $V_j\subseteq H^0(\Lambda_j,E|_{\Lambda_j})$ be the image of $V$. Then
\[
\dim V_{n-j} \le \dim V_{n-j+1} \cdot \left(1+\frac{\mu_{\max}(E)}{j}\right)
\]
for all $j=1,\dots,n$.
\end{thm}

The key ingredient in the proof of this theorem is a slope estimate for the Fourier-Mukai transform of $E$. To illustrate the idea, we first consider the special case when $j=n$, which is enough for proving \eqref{eq:optimal LP-S} as well as the semistability of the tangent sheaf of a K-semistable Fano variety (However, to get polystability of the tangent sheaf, we still need the full strength of Theorem \ref{thm:Le Potier-Simpson linear series}.). To this end, let $\check{\mathbb{P}}^n$ be the dual projective space parametrizing hyperplanes in $\mathbb{P}^n$, and let
\[
Z=\{(x,H)\,|\,x\in H\}\subseteq \mathbb{P}^n\times \check{\mathbb{P}}^n
\]
be the incidence variety (i.e. the universal hyperplane). Let $p\colon Z\to \mathbb{P}^n$ and $q\colon Z\to \check{\mathbb{P}}^n$ be the two projections.
\[
\begin{tikzcd}
& Z  \arrow[ld, "p"']  \arrow[rd, "q"] & \\
 \mathbb{P}^n & &\check{\mathbb{P}}^n
\end{tikzcd}
\]
\begin{lem} \label{lem:FM slope}
Notation as above. Assume that $\check{E}:=q_*p^*E\neq 0$. Then
\[
\mu_{\max}(\check{E})\le \frac{\mu_{\max}(E)}{n},
\]
where slopes are computed with respect to the corresponding hyperplane classes.
\end{lem}

\begin{proof}
The assertion is immediate when $n=1$, since both projections are
isomorphisms. We may therefore assume that $n\ge 2$. Under this assumption, $Z$ is a projective space bundle over both $\mathbb{P}^n$ and $\check{\mathbb{P}}^n$, hence $\Pic(Z)\cong \mathbb{Z}^2$ and is generated by the pullbacks of hyperplane classes on $\mathbb{P}^n$ and $\check{\mathbb{P}}^n$. 

Let $\mathcal{O}_{Z}(a,b) :=p^*\mathcal{O}_{\mathbb{P}^n}(a)\otimes q^*\mathcal{O}_{\check{\mathbb{P}}^n}(b)$. Note that the sheaf $\check{E}=q_*p^*E$ is torsion-free. Let $F\subseteq \check{E}$ be its maximal destabilizing subsheaf. Then $F$ is semistable and
\[
\mu(F)=\mu_{\max}(\check{E}).
\]
By adjunction, the inclusion $F\subseteq q_*p^*E$ induces a nonzero morphism
\[
q^*F\to p^*E.
\]
Let $G$ be its image and set $r=\mathrm{rank}(G)$. Then since $\Pic(Z)=\mathbb{Z}^2$, we have
\[
\det G
=\left(\wedge^r G\right)^{**}
=\mathcal{O}_Z(a,-b)
\]
for some integers $a,b\in \mathbb{Z}$. Restricting to a general fiber $D$ of $p$, we see that $G|_D$ is a subsheaf of $\cO_D^{\mathrm{rank}(E)}$, which gives $b\ge 0$ as we have $\det(G|_D)=\cO_D(-b)$. Similarly, restricting to a fiber of $q$ we get $a\ge 0$ using the surjective map $q^*F\to G$. Taking exterior powers gives nonzero morphisms
\begin{equation} \label{eq:factor thru det}
q^{*}\left(\wedge^{r} F\right)
\to \mathcal{O}_Z(a,-b)
\to p^*\left(\wedge^r E\right).    
\end{equation}

Let $Q=T_{\mathbb{P}^n}(-1)$ and $\check{Q}=T_{\check{\mathbb{P}}^n}(-1)$. Note that they are both semistable of slope $\frac{1}{n}$ \cite[Lemma 1.4.5]{HL-sheaf-book}. 
Moreover, we have
\[
p_*\mathcal{O}_Z(0,m)=\operatorname{Sym}^m Q,
\qquad
q_*\mathcal{O}_Z(m,0)=\operatorname{Sym}^m \check{Q}
\]
for every integer $m\geq 0$.

The morphism
$q^*(\wedge^r F)\to\mathcal{O}_Z(a,-b)$ in \eqref{eq:factor thru det} 
induces a nonzero morphism
\[
(\wedge^r F)_{\mathrm{tf}}
\to q_* \mathcal{O}_Z(a,-b) = 
\operatorname{Sym}^a \check{Q}\otimes\mathcal{O}_{\check{\mathbb{P}}^n}(-b),
\]
where $(-)_{\mathrm{tf}}$ denotes the torsion free part. The sheaves on both sides are semistable (for the exterior and symmetric powers, this follows from \cite[Corollary 3.2.10]{HL-sheaf-book} in characteristic zero, and \cite[Theorem 2.1 and Remark 2.2]{MR-hom-bundle}, \cite[Theorem 3.23]{RR-instab-flag} in positive characteristic). Therefore, we have
\begin{equation} \label{eq:1st slope ineq}
r\cdot \mu(F)=\mu((\wedge^r F)_{\mathrm{tf}}) \le \mu(\operatorname{Sym}^a \check{Q}\otimes\mathcal{O}_{\check{\mathbb{P}}^n}(-b))=\frac{a}{n}-b.
\end{equation}

On the other hand, having a  nonzero morphism
$\mathcal{O}_Z(a,-b)\to p^*(\wedge^r E)$ means that 
\[
H^0(Z,p^*(\wedge^r E)_\mathrm{tf}\otimes \cO_Z(-a,b))\neq 0.
\]
By the projection formula, this gives
\[
H^0\left(
\mathbb{P}^n,\,
(\wedge^r E)_\mathrm{tf}\otimes
\operatorname{Sym}^b Q\otimes\mathcal{O}_{\mathbb{P}^n}(-a) \right)\neq 0.
\]
Consequently,
\[
0\le \mu_{\max}\left(
(\wedge^r E)_\mathrm{tf}\otimes
\operatorname{Sym}^b Q\otimes\mathcal{O}_{\mathbb{P}^n}(-a)\right)
\le r\cdot \mu_{\max}(E)+\frac{b}{n}-a,
\]
or
\begin{equation} \label{eq:2nd slope ineq}
a-\frac{b}{n}\le r\cdot \mu_{\max}(E).
\end{equation}
Putting \eqref{eq:1st slope ineq} and \eqref{eq:2nd slope ineq} together and using $b\geq 0$, we obtain
\[
r\cdot \mu(F)
\leq \frac{a}{n}-b
\leq \frac{a}{n}-\frac{b}{n^2}
\leq r\cdot \frac{\mu_{\max}(E)}{n}.
\]
Since $\mu(F)=\mu_{\max}(\check{E})$, this completes the proof.
\end{proof}

\begin{proof}[Proof of Theorem \ref{thm:LP-S P^n} when $j\in \{1,n\}$]
We may assume that $V\neq 0$, otherwise there is nothing to prove. Replacing $E$ by the image of the evaluation map $V\otimes \mathcal{O}_{\mathbb{P}^n}\to E$, we may assume that $E$ is globally generated by $V$. In particular, $\dim V_n = r:=\mathrm{rank}(E)$. As $E|_{\Lambda_{n-1}}$ is a globally generated vector bundle on $\Lambda_{n-1}\cong \mathbb{P}^1$, we have 
\[
\dim V_{n-1} \le  h^0(\Lambda_{n-1},E|_{\Lambda_{n-1}}) = \chi(\Lambda_{n-1},E|_{\Lambda_{n-1}}) = \mathrm{rank}(E) + \deg(E) \le r (1 + \mu_{\max}(E)).
\]
This gives the $j=1$ case of Theorem \ref{thm:LP-S P^n}.

For the $j=n$ case, let $Z\subseteq \mathbb{P}^n\times \check{\mathbb{P}}^n$ be the incidence variety with projections $p\colon Z\to \mathbb{P}^n$, $q\colon Z\to \check{\mathbb{P}}^n$, and let $\check{E}=q_*p^*E$ be as in Lemma \ref{lem:FM slope}. By taking Fourier-Mukai transform of the evaluation map $V\otimes \mathcal{O}_{\mathbb{P}^n}\to E$, we get an induced map $V\otimes \mathcal{O}_{\check{\mathbb{P}}^n}\to \check{E}$. Let $E'\subseteq \check{E}$ be its image. Then $\mathrm{rank}(E')=\dim V_1$ by construction, and $\deg(E')\le \mathrm{rank}(E')\cdot \frac{\mu_{\max}(E)}{n}$ by Lemma \ref{lem:FM slope}. 

Let $\ell\subseteq \check{\mathbb{P}}^n$ be a general line. Then $E'|_\ell$ is a globally generated vector bundle on $\ell\cong \mathbb{P}^1$, and the same argument as in the $j=1$ case above gives 
\[
h^0(\ell,E'|_\ell) \le \mathrm{rank}(E') + \deg(E') \le \dim V_1 \cdot \left(1 + \frac{\mu_{\max}(E)}{n}\right).
\]
To finish the proof, it suffices to show that $\dim V \le h^0(\ell,E'|_\ell)$. Indeed, the morphism $q^{-1}(\ell)\to \mathbb{P}^n$ is the blowup of $\mathbb{P}^n$ along a general linear subspace of codimension $2$ and in particular it is birational. As $\ell$ is a general line, it is contained in the locally free locus of $R^i q_* p^*E$ for all $i$, hence by cohomology and base change, together with the projection formula, we get 
\[
H^0(\ell,\check{E}|_\ell) = H^0(q^{-1}(\ell),p^*E) = H^0(\mathbb{P}^n,E).
\]  
It follows that the natural map $V\to H^0(\ell,\check{E}|_\ell)$ is injective. Since this map factors through $H^0(\ell,E'|_\ell)$, we deduce that $V$ injects into $H^0(\ell,E'|_\ell)$. Thus $\dim V \le h^0(\ell,E'|_\ell)$ as desired.
\end{proof}

To tackle the general case of Theorem \ref{thm:Le Potier-Simpson linear series}, we need to generalize Lemma \ref{lem:FM slope} to the Fourier-Mukai transform of $E$ to other Grassmannians. We work with the following setup and notation. 

\begin{setup} \label{setup:Grassmannian FM}
Let $1\le l<m< n$ be positive integers, and let $Z=\mathrm{Fl}(l,m,n)$ be the (partial) flag variety parametrizing flags of linear subspaces of dimensions $l$ and $m$ in a fixed linear space of dimension $n$. Let $p\colon Z\to G_l:=\mathrm{Gr}(l,n)$ and $q\colon Z\to G_m:=\mathrm{Gr}(m,n)$ be the projections to the two corresponding Grassmannians. Let $\mathcal{U}_i\subseteq \mathcal{O}_{G_i}^{n}$ be the tautological subbundle, $\mathcal{Q}_i=\mathcal{O}_{G_i}^{n}/\mathcal{U}_i$ the quotient bundle, and let $\mathcal{O}_{G_i}(1)=\det(\mathcal{U}^*_i)$ be the Pl\"ucker line bundle, where $i\in\{l,m\}$. Let $\mathcal{O}_{Z}(a,b) :=p^*\mathcal{O}_{G_l}(a)\otimes q^*\mathcal{O}_{G_m}(b)$.
\end{setup}
\[
\begin{tikzcd}
& Z  \arrow[ld, "p"']  \arrow[rd, "q"] & \\
G_l & &G_m
\end{tikzcd}
\]
Before we generalize Lemma \ref{lem:FM slope} to this setting, we recall some facts about pushforward of line bundles on flag varieties. For any sequence of integers $\lambda = (\lambda_1,\dots,\lambda_e)$ with $\lambda_1\ge \dots\ge \lambda_e\ge 0$ (called a partition), we set $|\lambda|:=\sum_{i=1}^e \lambda_i$. The conjugate partition $\lambda'$ is defined by $\lambda'_j := \max\{i\,|\,\lambda_i \ge j\}$. The symbol $\mathbb{S}_{\lambda}$ denotes the corresponding Schur functor on vector bundles, see e.g. \cite[Section 2.1]{Weyman-syzygies} (note that the Schur functor is denoted by $L_{\lambda}$ there).

\begin{lem} \label{lem:pushforward from flag variety}
Notation as in Setup \ref{setup:Grassmannian FM}. Then for all $a,b\in \mathbb{N}$ we have 
\[
q_*p^*\mathcal{O}_{G_l}(a) = \mathbb{S}_{\alpha}(\mathcal{U}_m^*) \quad \text{and} \quad p_*q^*\mathcal{O}_{G_m}(b) = \mathbb{S}_{\beta}(\mathcal{Q}_l^*)\otimes \mathcal{O}_{G_l}(b),
\]
where $\alpha$ is the partition $(l,\dots,l)$ ($a$ times) and $\beta$ is the partition $(m-l,\dots,m-l)$ ($b$ times). In particular, $q_*p^*\mathcal{O}_{G_m}(b)$ and $p_*q^*\mathcal{O}_{G_l}(a)$ are both semistable vector bundles, and their slopes with respect to the Pl\"ucker embedding are given by
\[
\mu(q_*p^*\mathcal{O}_{G_l}(a)) = \frac{al}{m}\deg G_m \quad \text{and} \quad \mu(p_*q^*\mathcal{O}_{G_m}(b)) = \frac{b(n-m)}{n-l}\deg G_l.
\]
\end{lem}

\begin{proof}
We shall derive the first part from \cite[Corollary 4.1.12]{Weyman-syzygies}. In the notation of {\it loc. cit.}, we have 
\[
Z=\mathrm{Grass}_{G_m}(l,\mathcal{U}_m) = \mathrm{Grass}_{G_l}(m-l,\mathcal{Q}_l).
\]
Note that $\mathbb{S}_{\alpha}(\mathcal{U}_l) = (\det\mathcal{U}_l)^{\otimes a} = \mathcal{O}_{G_l}(-a)$ by the definition of Schur functors. By \cite[Proposition 2.1.18]{Weyman-syzygies}, we have $p^*\mathcal{O}_{G_l}(a) = \mathcal{V}(\alpha')$ in the notation of {\it loc. cit.}, where $\mathcal{V}(\alpha)$ is defined right before \cite[Corollary 4.1.9]{Weyman-syzygies}. Then by \cite[Corollary 4.1.12]{Weyman-syzygies}, we get
\[
q_*p^*\mathcal{O}_{G_l}(a) = \mathbb{S}_{\alpha}(\mathcal{U}_m^*).
\]
Similarly, the tautological subbundle of rank $m-l$ on $\mathrm{Grass}_{G_l}(m-l,\mathcal{Q}_l)$ is $\mathcal{E}:=q^*\mathcal{U}_m/p^*\mathcal{U}_l$, and we have $\mathbb{S}_{\beta}(\mathcal{E}) = (\det\mathcal{E})^{\otimes b} = p^*\mathcal{O}_{G_l}(b)\otimes q^*\mathcal{O}_{G_m}(-b)$. By \cite[Proposition 2.1.18 and Corollary 4.1.12]{Weyman-syzygies} we get 
\[
p_*\mathbb{S}_{\beta}(\mathcal{E})^* = \mathbb{S}_{\beta}(\mathcal{Q}_l^*)
\]
as before. By the projection formula, this gives
\[
\mathcal{O}_{G_l}(-b)\otimes p_*q^*\mathcal{O}_{G_m}(b) = \mathbb{S}_{\beta}(\mathcal{Q}_l^*),
\]
hence
\[
p_*q^*\mathcal{O}_{G_m}(b) = \mathbb{S}_{\beta}(\mathcal{Q}_l^*)\otimes \mathcal{O}_{G_l}(b).
\]
Since both $\mathcal{U}_m$ and $\mathcal{Q}_l$ are irreducible homogeneous vector bundles on the Grassmannians, they are semistable ({\it cf.} \cite[Lemmas 1.4.3 and 1.4.5]{HL-sheaf-book}). By \cite[Theorem 2.1 and Remark 2.2]{MR-hom-bundle}, they are also strongly semistable, thus so are their Schur functors by \cite[Theorems 3.18 and 3.23]{RR-instab-flag}. Finally, for any vector bundle $E$ we have $\mu(\mathbb{S}_{\lambda}(E)) = |\lambda|\cdot \mu(E)$, thus the slope formula in the lemma also follows.
\end{proof}

We now give the generalization of Lemma \ref{lem:FM slope} and prove the general case of Theorem \ref{thm:LP-S P^n}.

\begin{lem} \label{lem:FM slope Grassmannian}
Notation as in Setup \ref{setup:Grassmannian FM}. Then for any torsion free coherent sheaf $E$ on $G_l$ such that $\check{E}:=q_*p^*E\neq 0$, we have
\[
\frac{m\cdot \mu_{\max}(\check{E})}{\deg G_m} \le \frac{l\cdot \mu_{\max}(E)}{\deg G_l},
\]
where the slopes and degrees are computed with respect to the Pl\"ucker embedding.
\end{lem}

\begin{proof}
Now that we have Lemma \ref{lem:pushforward from flag variety}, the proof is essentially the same as that of Lemma \ref{lem:FM slope}. Note that $\mathrm{Pic}(Z)=\mathbb{Z}^2$. Let $F\subseteq \check{E}$ be the maximal destabilizing subsheaf. By adjunction we get a nonzero morphism $q^*F\to p^*E$. Let $G$ be its image and set $r=\mathrm{rank}(G)$. Then we have $\det G=\mathcal{O}_Z(a,-b)$ for some integers $a,b\in \mathbb{N}$, and there are nonzero morphisms
\[
q^{*}\left(\wedge^{r} F\right) \to \mathcal{O}_Z(a,-b) \to p^*\left(\wedge^r E\right)
\] 
as in the proof of Lemma \ref{lem:FM slope}. From $q^{*}\left(\wedge^{r} F\right) \to \mathcal{O}_Z(a,-b)$ we get a nonzero morphism $\wedge^{r} F \to q_*p^*\mathcal{O}_{G_l}(a) \otimes \mathcal{O}_{G_m}(-b)$, hence from Lemma \ref{lem:pushforward from flag variety} we get
\[
r\cdot \frac{\mu(F)}{\deg G_m} \le \frac{\mu(q_*p^*\mathcal{O}_{G_l}(a))}{\deg G_m} - b = \frac{al}{m} - b. 
\]
Similarly, from $\mathcal{O}_Z(a,-b) \to p^*\left(\wedge^r E\right)$ we get $H^0(G_l, p_*q^*\mathcal{O}_{G_m}(b) \otimes \mathcal{O}_{G_l}(-a) \otimes \wedge^r E)\neq 0$, hence from Lemma \ref{lem:pushforward from flag variety} we get 
\[
r\cdot \frac{\mu_{\max}(E)}{\deg G_l} \ge a - \frac{p_*q^*\mathcal{O}_{G_m}(b)}{\deg G_l} = a - \frac{b(n-m)}{n-l}.
\]
The lemma then follows by combining the two inequalities above and using $b\ge 0$.
\end{proof}

\begin{proof}[Proof of Theorem \ref{thm:LP-S P^n}]
Since the $j=1$ has been treated before, we may assume that $j\ge 2$. The proof is essentially the same as in the $j=n$ case, except that we replace Lemma \ref{lem:FM slope} by Lemma \ref{lem:FM slope Grassmannian}. Clearly we may assume that $V\neq 0$. Let $\mathrm{Gr}(j,n+1)$ be the Grassmannian parametrizing linear subspaces of dimension $j-1$ in $\mathbb{P}^n$, and let $Z=\mathrm{Fl}(1,j,n+1)$ which we identify with the incidence variety $\{(x,\Lambda)\,|\,x\in \Lambda\}\subseteq \mathbb{P}^n\times \mathrm{Gr}(j,n+1)$. Let $p\colon Z\to \mathbb{P}^n$ and $q\colon Z\to \mathrm{Gr}(j,n+1)$ be the two projections. 

Let $\check{E}=q_*p^*E$. By taking Fourier-Mukai transform of the evaluation map $V\otimes \mathcal{O}_{\mathbb{P}^n}\to E$, we get an induced map $V\otimes \mathcal{O}_{\mathrm{Gr}(j,n+1)}\to \check{E}$. Let $E'\subseteq \check{E}$ be its image. Then $\mathrm{rank}(E')=\dim V_{n-j+1}$ by construction. Let $a\in \mathbb{Z}$ be such that $\det E' = \mathcal{O}_{\mathrm{Gr}(j,n+1)}(a)$. Then 
\begin{equation}\label{eq-degreeGrass}
aj\le \mathrm{rank}(E') \cdot \mu_{\max}(E)
\end{equation}
by Lemma \ref{lem:FM slope Grassmannian}. Let $\ell\subseteq \mathrm{Gr}(j,n+1)$ be a general line, corresponding to a pencil of linear subspaces of dimension $j-1$ in some general linear subspace $\Lambda_{n-j}\subseteq \mathbb{P}^n$ of dimension $j$. Then as in the $j=n$ case, the map $q^{-1}(\ell)\to \Lambda_{n-j}$ is birational (in fact, the blowup along a linear subspace of codimension $2$), and we have an injective map 
\[
H^0(\Lambda_{n-j}, E|_{\Lambda_{n-j}}) \to H^0(\ell,\check{E}|_\ell).
\]
When restricted to $V_{n-j}$, this map factors through $H^0(\ell,E'|_\ell)$, hence we get an injection $V_{n-j}\to H^0(\ell,E'|_\ell)$. As $E'$ is globally generated and $\deg(E'|_\ell) = a$ (because $\ell$ is a line), we deduce from \eqref{eq-degreeGrass} that
\[
\dim V_{n-j} \le h^0(\ell,E'|_\ell) = \mathrm{rank}(E') + a \le \dim V_{n-j+1}\cdot \left(1 + \frac{\mu_{\max}(E)}{j}\right).
\]
This finishes the proof.
\end{proof}

We are now ready to prove Theorem \ref{thm:Le Potier-Simpson linear series}.

\begin{proof}[Proof of Theorem \ref{thm:Le Potier-Simpson linear series}]
Composing $f$ with a general linear projection $\mathbb{P}^N\dashrightarrow \mathbb{P}^n$, we may assume that $f$ is a generically finite morphism onto $\bP^n$. 
Note that by the following Lemma \ref{lem:base change general hyperplane} and induction on $j$, we know that the natural map $(f_*E)|_{\Lambda_j}\to f_*(E|_{X_j})$ is an isomorphism. 
We may thus identify $V\subseteq H^0(X,E)$ with its image in $H^0(\mathbb{P}^n,f_*E)$, and identify $V_j\subseteq H^0(X_j,E|_{X_j})=H^0(\Lambda_j,f_*(E|_{X_j}))$ with the image of $V$ in $H^0(\Lambda_j,f_*E|_{\Lambda_j})$. By Theorem \ref{thm:LP-S P^n}, we have
\[
\dim V_{n-j}\le \dim V_{n-j+1}\cdot \left(1+\frac{\mu_{\max}(f_*E)}{j}\right).
\]
By Lemma \ref{lem:slope of f_*}, we also have $\mu_{\max}(f_*E)\le \mu$, thus 
\[
\dim V_{n-j}\le \dim V_{n-j+1}\cdot \left(1+\frac{\mu}{j}\right).
\]
In particular, for $j=n$ and $V=H^0(X,E)$, we get 
\[
h^0(X,E(-1)) = \dim V - \dim V_1 \le \dim V - \frac{n}{\mu+n} \dim V =\frac{\mu}{\mu+n}\cdot h^0(X,E). \qedhere
\]
\end{proof}

The following lemma is used in the proof above.

\begin{lem} \label{lem:base change general hyperplane}
Let $f\colon X\to \mathbb{P}^N$ be a proper morphism, and let $E$ be a coherent sheaf on $X$. Let $H\subseteq \mathbb{P}^N$ be a general hyperplane, and let $D=f^{-1}(H)$. Then the natural map $(f_*E)|_H\to f_*(E|_D)$ is an isomorphism.
\end{lem}

\begin{proof}
This is well-known but we are unable to find a suitable reference. Since $H$ is general, we may assume that it does not contain any associated point of $R^1 f_*E$, and $D$ does not contain any associated point of $E$. Then we have an exact sequence
\[
0\to E(-D)\to E\to E|_D\to 0,
\]
which gives rise to a long exact sequence
\[
0\to f_*E(-H)\to f_*E\to f_*(E|_D) \to R^1f_*E(-H)\xrightarrow{\phi} R^1 f_*E.
\]
By our choice of $H$, the map $\phi$ is injective. It follows that the induced map $(f_*E)|_H\to f_*(E|_D)$ is an isomorphism.
\end{proof}

\subsection{Almost equality case} \label{ss:almost equality}

Our next task is to analyze the cases when the equality in Theorem \ref{thm:Le Potier-Simpson linear series} is almost achieved when $V=H^0(X,E)$ and $j=n$ (in which case we are comparing the dimension of $H^0(X,E)$ with the image of its restriction to a general hyperplane section). Variant of such results will become important when we study the polystability of the tangent sheaf of a K-semistable Fano variety. To motivate the statement, we first characterize an equality case in Theorem \ref{thm:Le Potier-Simpson linear series}.

\begin{prop} \label{prop:hyperplane restriction equality}
Notation as in Setup \ref{setup:LP-S}. Assume that $H^0(X,E)\neq 0$. Then 
\begin{equation} \label{eq:hyperplane restriction equality}
h^0(X,E(-1)) = \frac{\mu}{\mu+n}\cdot h^0(X,E)
\end{equation}
if and only if all the following conditions hold:
\begin{enumerate}
    \item $\mu\in \mathbb{N}$,
    \item the image of the evaluation map $H^0(X,E)\otimes \mathcal{O}_X\to E$ is isomorphic to $\mathcal{O}_X(\mu)^{\oplus r}$ for some $r$, and
    \item either $\mu=0$, or $N=n$ (i.e. $f$ is surjective onto $\mathbb{P}^n$) and $f^*\colon H^0(\mathbb{P}^n,\mathcal{O}_{\mathbb{P}^n}(\mu))\to H^0(X,\mathcal{O}_X(\mu))$ is an isomorphism.
\end{enumerate}
\end{prop}

Before we prove this proposition, we record some useful numerical observations that can be derived from Theorem \ref{thm:Le Potier-Simpson linear series} (similar idea was used in the proof of Green's hyperplane restriction theorem \cite{Gre-hyp-restrict-thm}). 

\begin{lem} \label{lem:numerical cor of LP-S}
Let $E$ be a torsion free coherent sheaf on a normal projective variety $X$ of dimension $n$. Let $f\colon X\to \mathbb{P}^N$ be a generically finite morphism, and let $\lambda\ge 0$. Assume that for any $k\in\mathbb{N}$ and any subspace $V\subseteq H^0(X,E(-k))$ we have
\begin{equation} \label{eq:dim V vs V_D}
    \dim V\le \left(1+\frac{\lambda-k}{n}\right)\cdot \dim V_D
\end{equation}
and
\begin{equation} \label{eq:dim V vs V_Z}
    \dim V\le \left(1+\frac{\lambda-k}{n}\right)\left(1+\frac{\lambda-k}{n-1}\right)\cdot \dim V_Z,
\end{equation}
where $D\subseteq X$ (resp. $Z\subseteq X$) is the preimage of a general hyperplane (resp. codimension $2$ linear subspace) in $\mathbb{P}^N$. Then the following hold:
\begin{enumerate}
    \item For any $k\in\mathbb{N}$ and any subspace $V\subseteq H^0(X,E(-k))$, let $V'\subseteq H^0(X,E)$ be the image of the multiplication map $V\otimes H^0(\mathbb{P}^N,\mathcal{O}_{\mathbb{P}^N}(k))\to H^0(X,E)$. Then
    \[
    \frac{\dim V'}{\binom{\lambda+n}{n}} \ge \frac{\dim V}{\binom{\lambda+n-k}{n}}.
    \]
    \item Let $a_k=h^0(X,E(-k))$ for $k\in\mathbb{N}$. Then
    \[
    a_{i+1}-a_{i+2} \le a_i-a_{i+1} - \frac{a_i}{\left(1+\frac{\lambda-i}{n}\right)\left(1+\frac{\lambda-i}{n-1}\right)}
    \]
    for all $0\le i\le \lfloor \lambda\rfloor$.
\end{enumerate}
\end{lem}

Recall from Setup \ref{setup:LP-S} that $V_Y$ denotes the image of $V$ under the restriction to a subscheme $Y$. We also denote by $V(-Y)$ the kernel of $V\to V|_Y$.

\begin{proof}
To prove (1), it suffices to consider the case when $k=1$, since the general case follows from the $k=1$ case for the sheaves $E,E(-1),\dots,E(-k+1)$ (with $\lambda$ replaced by $\lambda,\lambda-1,\dots,\lambda-k+1$) and induction on $k$. Suppose that $k=1$. Then by construction we have $V\subseteq V'(-D)$, hence
\[
\dim V\le \dim V'(-D) = \dim V' - \dim V'_D \le \frac{\lambda}{\lambda+n}\dim V' = \frac{\binom{\lambda+n-1}{n}}{\binom{\lambda+n}{n}}\dim V'\,,
\]
where the second inequality follows from \eqref{eq:dim V vs V_D}. This gives (1). 

To prove (2), it suffices to consider the case when $i=0$, since the general case follows once we replace $E$ by $E(-i)$. Let $D'$ be the preimage of another general hyperplane in $\mathbb{P}^N$ so that $Z=D\cap D'$. We may identify $H^0(X,E(-1))$ with $H^0(X,E(-D'))$. Then 
\[
H^0(X,E(-1))_D=H^0(X,E(-D'))_D\subseteq H^0(X,E|_D(-Z))
\]
is contained in the kernel of $H^0(X,E)_D\to H^0(X,E)_Z$. Thus
\[
\dim H^0(X,E(-1))_D \le \dim H^0(X,E)_D - \dim H^0(X,E)_Z.
\]
Note that
\[
a_0-a_1 = H^0(X,E) - H^0(X,E(-D)) = \dim H^0(X,E)_D
\]
and similarly $a_1-a_2 = \dim H^0(X,E(-1))_D$. From \eqref{eq:dim V vs V_Z} we also have
\[
\dim H^0(X,E)_Z \ge \frac{a_0}{\left(1+\frac{\lambda}{n}\right)\left(1+\frac{\lambda}{n-1}\right)}.
\]
Item (2) follows by combining these (in)equalities.
\end{proof}
    




\begin{proof}[Proof of Proposition \ref{prop:hyperplane restriction equality}]
We follow the notation of Setup \ref{setup:LP-S} and set $V=H^0(X,E)$. It is straightforward to see that conditions (1)-(3) imply \eqref{eq:hyperplane restriction equality}, thus it suffices to prove the converse. Note that we always have
\[
h^0(X,\mathcal{O}_X(\mu)) \ge h^0(\mathbb{P}^n,\mathcal{O}_{\mathbb{P}^n}(\mu)) = \binom{n+\mu}{n}
\]
by considering the composition of $f\colon X\to \mathbb{P}^N$ with a general linear projection $\mathbb{P}^N\dashrightarrow \mathbb{P}^n$, and condition (3) is equivalent to saying that equality holds in this inequality. 

We prove the proposition by induction on $\lfloor\mu\rfloor$. When $\lfloor\mu\rfloor = 0$, we have $\mu_{\max}(E(-1))<0$ and thus $H^0(X,E(-1))=0$, hence \eqref{eq:hyperplane restriction equality} gives $\mu=0$. The remaining condition (2) then follows from Lemma \ref{lem:h^0 when max slope <= 0}. 

Suppose next that $\lfloor\mu\rfloor > 0$. Let $a_k=h^0(X,E(-k))$ ($k=0,1,\dots$). By assumption, $a_0=\frac{\mu+n}{\mu}a_1$. By Theorem \ref{thm:Le Potier-Simpson linear series}, the assumptions of Lemma \ref{lem:numerical cor of LP-S} are satisfies when $\lambda=\mu$, thus from Lemma \ref{lem:numerical cor of LP-S}(2) we get
\[
a_2 \ge \frac{\mu-1}{\mu-1+n}a_1.
\]
By Theorem \ref{thm:Le Potier-Simpson linear series}, the reverse inequality also holds, hence equality holds. By induction hypothesis, we deduce that $\mu-1\in \mathbb{N}$, the image of the evaluation map 
\[
H^0(X,E(-1))\otimes \mathcal{O}_X\to E(-1)
\]
is isomorphic to $\mathcal{O}_X(\mu-1)^{\oplus r}$ for some $r$, and $h^0(X,\mathcal{O}_X(\mu-1))=\binom{\mu-1+n}{n}$. This implies that $\mu\in \mathbb{N}$ and the image of the evaluation map $H^0(X,E)\otimes \mathcal{O}_X\to E$ contains $\mathcal{O}_X(\mu)^{\oplus r}$. In particular, we have 
\[
h^0(X,E(-1)) = r\binom{\mu-1+n}{n}
\]
and 
\[
h^0(X,E)\ge r\cdot h^0(X,\mathcal{O}_X(\mu)) \ge r\cdot h^0(\mathbb{P}^n,\mathcal{O}_{\mathbb{P}^n}(\mu)) = r\cdot \binom{\mu+n}{n} = \frac{\mu+n}{\mu}\cdot h^0(X,E(-1)).
\]
Since equality holds by \eqref{eq:hyperplane restriction equality}, we deduce that $\mathcal{O}_X(\mu)^{\oplus r}$ is exactly the image of the evaluation map $H^0(X,E)\otimes \mathcal{O}_X\to E$, and $h^0(X,\mathcal{O}_X(\mu)) = h^0(\mathbb{P}^n,\mathcal{O}_{\mathbb{P}^n}(\mu))$. This proves the conditions (2) and (3).
\end{proof}

If we only have an almost equality in \eqref{eq:hyperplane restriction equality}, then conditions (1) and (3) of Proposition \ref{prop:hyperplane restriction equality} do not hold any more, but a weaker form of condition (2) survives.

\begin{prop} \label{prop:hyperplane restriction almost equality}
Notation as in Setup \ref{setup:LP-S} and let $V=H^0(X,E)$. Assume that $\mu\ge 0$ and 
\[
h^0(X,E) \ge (1-\varepsilon)\left(1+\frac{\mu}{n}\right)\dim V_1
\]
for some $0<\varepsilon<1$. Then for any integer 
\[
0\le k\le \max\{0, \mu+1-\varepsilon^{\frac{1}{2n}}(\mu+n)\},
\]
if $W_k\subseteq H^0(X,E)$ is the image of the multiplication map $$H^0(X,E(-k))\otimes H^0(\mathbb{P}^N,\mathcal{O}_{\mathbb{P}^N}(k))\to H^0(X,E)\,,$$ then 
\[
\dim W_k \ge (1-\varepsilon^{\frac{1}{2n}})\cdot h^0(X,E).
\]
\end{prop}

Loosely speaking, if $0<\varepsilon\ll 1$, this is a more quantified way to say that as far as only slopes and global sections are concerned, the sheaf $E$ is very close to a direct sum of $\mathcal{O}_{X}(\mu)$.

For later use, we shall prove a slightly stronger version of Proposition \ref{prop:hyperplane restriction almost equality}. 

\begin{prop} \label{prop:hyperplane restriction almost equality abstract version}
Under the same assumptions of Lemma \ref{lem:numerical cor of LP-S}, assume in addition that
\begin{equation} \label{eq:hyperplane restriction almost equality}
h^0(X,E) \ge (1-\varepsilon)\left(1+\frac{\lambda}{n}\right)\dim H^0(X,E)_D
\end{equation}
for some $0<\varepsilon<1$, where $D\subseteq X$ is the preimage of a general hyperplane in $\mathbb{P}^N$. Then for any integer
\[
0\le k\le \max\{0, \lambda+1-\varepsilon^{\frac{1}{2n}}(\lambda+n)\},
\]
if $W_k\subseteq H^0(X,E)$ is the image of the multiplication map $H^0(X,E(-k))\otimes H^0(\mathbb{P}^N,\mathcal{O}_{\mathbb{P}^N}(k))\to H^0(X,E)$, then 
\[
\dim W_k \ge (1-\varepsilon^{\frac{1}{2n}})\cdot h^0(X,E).
\]
\end{prop}

Clearly, Proposition \ref{prop:hyperplane restriction almost equality} follows from Proposition \ref{prop:hyperplane restriction almost equality abstract version} by taking $\lambda=\mu$ (the assumptions of Lemma \ref{lem:numerical cor of LP-S} are satisfied in this case by Theorem \ref{thm:Le Potier-Simpson linear series}).

\begin{proof}
Let $a_k=h^0(X,E(-k))$ ($k=0,1,\dots$). By Lemma \ref{lem:numerical cor of LP-S}(2) and the following Lemma \ref{lem:h^0 bound from recursive inequality}, we see that for any $0\le k\le \max\{0, \lambda+1-\varepsilon^{\frac{1}{2n}}(\lambda+n)\}$, we have (for $k=0$ the inequality is obvious)
\[
\frac{a_k}{\binom{\lambda+n-k}{n}} \ge \frac{a_0}{\binom{\lambda+n}{n}}\cdot \left(1-\varepsilon^{\frac{1}{2n}} \right).
\]
By Lemma \ref{lem:numerical cor of LP-S}(1), we also have
\[
\frac{\dim W_k}{\binom{\lambda+n}{n}} \ge \frac{a_k}{\binom{\lambda+n-k}{n}}.
\]
Combining these two inequalities gives the desired result.
\end{proof}

The above proof relies on a few elementary identities and inequalities that we study below.

\begin{lem} \label{lem:compare two recursive seq}
Let $a_i,b_i,c_i\in \mathbb{R}$ ($i=0,1,\dots$). Assume that $a_0=b_0$, $a_1\ge b_1$, and for all $i\in\mathbb{N}$ we have
\begin{enumerate}
    \item $c_i\ge 0$,
    \item $a_{i+1}-a_{i+2}\le a_i-a_{i+1} - c_i a_i$, and
    \item $b_{i+1}-b_{i+2} = b_i-b_{i+1} - c_i b_i$.
\end{enumerate}
Then $a_i\ge b_i$ for all $i\in\mathbb{N}$.
\end{lem}

\begin{proof}
We prove the lemma by induction on $i$. When $i=0,1$ the statement follows from the assumptions. Suppose that $i\ge 2$. Summing over the first $i-1$ inequalities from (2) we get $a_{i-1}-a_i \le a_0-a_1 - \sum_{j=0}^{i-2} c_j a_j$, equivalently,
\[
a_i \ge -a_0+a_1+a_{i-1}+\sum_{j=0}^{i-2} c_j a_j.
\]
Similarly, summing over (3) gives
\[
b_i = -b_0+b_1+b_{i-1}+\sum_{j=0}^{i-2} c_j b_j.
\]
By induction hypothesis, $a_j\ge b_j$ for all $0\le j<i$. Since $a_0=b_0$ and $c_j\ge 0$ for all $j$, combining the two (in)equalities above yields $a_i\ge b_i$.
\end{proof}

\begin{lem} \label{lem:closed formula recursive seq}
Let $n\in\bN$, $\lambda\ge 0$ and let $a_i\in \mathbb{R}$ be such that
\begin{equation} \label{eq:recursive relation}
a_{i+1}-a_{i+2} = a_i-a_{i+1} - \frac{a_i}{\left(1+\frac{\lambda-i}{n}\right)\left(1+\frac{\lambda-i}{n-1}\right)}    
\end{equation}
for all $i=0,1,\dots,\lfloor \lambda\rfloor$. Then there exist some $p,q\in\mathbb{R}$ such that
\[
a_i = p\binom{\lambda+n-i}{n}+\frac{q}{\binom{2n+\lambda-i-1}{n-1}}
\]
for all $i=0,1,\dots,\lfloor \lambda\rfloor$.
\end{lem}

\begin{proof}
It is straightforward to check that $a'_i=\binom{\lambda+n-i}{n}$ and $a''_i=\frac{1}{\binom{2n+\lambda-i-1}{n-1}}$ are two linearly independent solution of the recursive relation \eqref{eq:recursive relation}. Since all the $a_i$ are determined by $a_0$ and $a_1$ from \eqref{eq:recursive relation}, any other solution of \eqref{eq:recursive relation} is a linear combination of $a'_i$ and $a''_i$.
\end{proof}

\begin{rem}
To see where the two solutions of \eqref{eq:recursive relation} come from, suppose for simplicity that $\lambda\in\bN$ and let $b_i=a_{\lambda+n-i}$. Then \eqref{eq:recursive relation} becomes 
\[
b_i+b_{i-2}-2b_{i-1} = \frac{n(n-1)}{i(i-1)} b_i
\]
which is a discrete version of the differential equation $y'' = \frac{n(n-1)}{x^2} y$. The solutions of the latter are linear combinations of $y=x^n$ and $y=x^{1-n}$. Replacing them by discrete versions gives $b'_i=i(i-1)\dots (i-n+1)$ and $b''_i=\frac{1}{(i+1)(i+2)\dots (i+n-1)}$ which are proportional to the solutions $a'_i$ and $a''_i$ in the proof above.
\end{rem}

\begin{lem} \label{lem:h^0 bound from recursive inequality}
Let $n\in\bN_{>0}$, $\lambda\ge 0$, $0<\varepsilon<1$, and let $a_i\ge 0$ ($i=0,1,\dots$). Assume that
\begin{enumerate}
    \item $(1-\varepsilon)(1+\frac{\lambda}{n})(a_0-a_1)\le a_0 \le (1+\frac{\lambda}{n})(a_0-a_1)$, and
    \item $a_{i+1}-a_{i+2} \le a_i-a_{i+1} - \frac{a_i}{\left(1+\frac{\lambda-i}{n}\right)\left(1+\frac{\lambda-i}{n-1}\right)}$ for all $0\le i\le \lfloor \lambda\rfloor$.
\end{enumerate}
Then for any $0\le i\le \lfloor \lambda\rfloor$, we have
\begin{equation} \label{eq:h^0 bound from recursive inequality}
\frac{a_i}{\binom{\lambda+n-i}{n}} \ge \frac{a_0}{\binom{\lambda+n}{n}} \cdot \left( 1- \varepsilon \left(\frac{\lambda+n}{\lambda+1-i}\right)^{2n-1} \right).
\end{equation}
\end{lem}

\begin{proof}
We may assume that $\lambda\ge 1$ as \eqref{eq:h^0 bound from recursive inequality} clearly holds when $i=0$. Let $b_0=a_0$, $b_1=a_1$ and define $b_i$ by the recursive relation
\[
b_{i+1}-b_{i+2} = b_i-b_{i+1} - \frac{b_i}{\left(1+\frac{\lambda-i}{n}\right)\left(1+\frac{\lambda-i}{n-1}\right)}.
\]
Then by Lemma \ref{lem:compare two recursive seq}, we have $a_i\ge b_i$ for all $i$, thus it suffices to prove \eqref{eq:h^0 bound from recursive inequality} when $a_i=b_i$. In other words, we may assume that (2) is an equality for all $0\le i\le \lfloor \lambda\rfloor$. By Lemma \ref{lem:closed formula recursive seq}, there exist some $p,q\in\mathbb{R}$ such that
\begin{equation} \label{eq:closed formula of a_i}
a_i = p\binom{\lambda+n-i}{n}-\frac{q}{\binom{2n+\lambda-i-1}{n-1}}
\end{equation}
for all $i=0,1,\dots,\lfloor \lambda\rfloor$. By direct calculation we have
\[
\left(1+\frac{\lambda}{n}\right)(a_0 - a_1) = p\binom{\lambda+n}{n}+\frac{q(1-\frac{1}{n})}{\binom{2n+\lambda-1}{n-1}}.
\]
Then condition (1) implies that $q\ge 0$ and
\[
\varepsilon p\binom{\lambda+n}{n}\binom{2n+\lambda-1}{n-1} \ge q.
\]
Combined with \eqref{eq:closed formula of a_i} and note that $\frac{a_0}{\binom{\lambda+n}{n}} \le p$, we get
\begin{align*}
\frac{a_i}{\binom{\lambda+n-i}{n}} & \ge p \left(1 - \varepsilon\cdot  \frac{\binom{\lambda+n}{n}\binom{2n+\lambda-1}{n-1}}{\binom{\lambda+n-i}{n}\binom{2n+\lambda-i-1}{n-1}}\right)\\ 
& \ge p \left(1 - \varepsilon \left(\frac{\lambda+n}{\lambda+1-i}\right)^{n}\left(\frac{2n+\lambda-1}{n+\lambda+1-i} \right)^{n-1} \right) \\ 
& \ge p\cdot \left( 1- \varepsilon \left(\frac{\lambda+n}{\lambda+1-i}\right)^{2n-1} \right) \ge \frac{a_0}{\binom{\lambda+n}{n}} \cdot \left( 1- \varepsilon \left(\frac{\lambda+n}{\lambda+1-i}\right)^{2n-1} \right),
\end{align*}
which proves \eqref{eq:h^0 bound from recursive inequality}.
\end{proof}

\section{Globally generated HN filtrations} \label{s:gHN}

In this section we introduce a new filtration (that we call globally generated HN filtration) on the space of global sections of a torsion free sheaf. This filtration will play an important role when proving Theorem \ref{t-S}. Throughout this section and unless otherwise specified, let $X$ be a normal $\mathbb{Q}$-factorial projective variety, let $E$ be a torsion free sheaf on $X$ and let $\alpha$ be a movable curve class on $X$. We do not assume that the base field has characteristic zero.

\begin{lem-defn} \label{lem-def:slope filt}
For any $\lambda\in \bR$. Let $\cC_\lambda$ be the set of subspaces $V\subseteq H^0(X,E)$ such that either $V=\{0\}$, or the image 
\[
E_V:=\mathrm{Im} (\cO_X\otimes V \xrightarrow{\mathrm{ev}} E) 
\]
of the natural evaluation map satisfies $\mu_{\min}(E_V)\ge \lambda$. Then $\cC_\lambda$ is directed, i.e. any two elements are contained in a third. In particular, there exists a maximal element $V_\lambda$ in $\cC_\lambda$, and we define the \emph{globally generated HN filtration} with respect to $\alpha$ on $H^0(X,E)$ by:
\[
\cF_{\mathrm{gHN}}^\lambda H^0(X,E)=\cF_{\mathrm{gHN},\alpha}^\lambda H^0(X,E) := V_\lambda.
\]
We have $\cF_{\mathrm{gHN}}^\lambda H^0(X,E) = H^0(X,E)$ when $\lambda\le 0$. When $H^0(X,E)\neq 0$, the \emph{maximal globally generated slope} of $E$ is defined to be 
\[
\lambda_{\max}(E) = \lambda_{\max,\alpha}(E) := \sup\{\lambda\in \mathbb{R}\,|\,\mathcal{F}_{\mathrm{gHN}}^\lambda H^0(X,E) \neq 0\}.
\]
\end{lem-defn}

\begin{proof}
For any nonzero element $V_1,V_2\in \cC_\lambda$, consider the subspace $V = V_1+V_2\subseteq H^0(X,E)$ they span. Then by construction there is a surjection $E_{V_1} \oplus E_{V_2} \twoheadrightarrow E_V$ and hence 
\[
\mu_{\min} (E_V)\ge \mu_{\min} (E_{V_1} \oplus E_{V_2}) = \min\{ \mu_{\min} (E_{V_1}), \mu_{\min} (E_{V_2})\}\ge \lambda.
\]
It follows that $V\in \cC_\lambda$ and thus $\cC_\lambda$ is directed. For any $0\neq V\subseteq H^0(X,E)$ we have 
\[
\mu_{\min} (E_V)\ge \mu_{\min} (\cO_X\otimes V) = 0,
\]
thus the equality $\cF_{\mathrm{gHN}}^\lambda H^0(X,E) = H^0(X,E)$ is clear when $\lambda\le 0$.
\end{proof}

For any subspace $V\subseteq H^0(X,E)$, we denote the induced filtration on $V$ again by $\mathcal{F}_{\mathrm{gHN}}$. We also set $\cF_{\mathrm{gHN}}^\lambda E:= E_{V_\lambda}$, which can be characterized as the largest globally generated subsheaf of $E$ with $\mu_{\min}\ge \lambda$. Note that for $\lambda\ll 0$, we have
\[
\cF_{\mathrm{gHN}}^\lambda E={\rm Im} (\cO_X\otimes H^0(X,E) \xrightarrow{\mathrm{ev}} E), 
\]
which is only a subsheaf of $E$. Thus $\cF_{\mathrm{gHN}}^\bullet E$ is not an exhaustive filtration of $E$. 

The globally generated HN filtration can be compared with the usual HN filtration in the following way.

\begin{lem} \label{lem:slope filt in HN}
For any $\lambda\in \bR$, we have 
\[
\cF_{\mathrm{gHN}}^\lambda E\subseteq \cF_{\HN}^\lambda E \quad \mathrm{and}\quad \cF_{\mathrm{gHN}}^\lambda H^0(X,E)\subseteq  H^0(X,\cF_{\HN}^\lambda E).
\]
\end{lem}

\begin{proof}
Let $V_\lambda = \cF_{\mathrm{gHN}}^\lambda H^0(X,E)$ and $E_\lambda = \cF_{\mathrm{gHN}}^\lambda E$. Note that we always have $V_\lambda = H^0(X,E_\lambda)$. By definition, we have $\mu_{\min}(E_\lambda)\ge \lambda$, while $\mu_{\max}(E/\cF_{\HN}^\lambda E)<\lambda$, thus the composition
\[
E_\lambda \hookrightarrow E \twoheadrightarrow E/\cF_{\HN}^\lambda E
\]
must be zero, from which we infer that $E_\lambda\subseteq \cF_{\HN}^\lambda E$, hence $V_\lambda \subseteq H^0(X,\cF_{\HN}^\lambda E)$.
\end{proof}

The next result gives the birational invariance of the globally generated HN filtration.

\begin{lem} \label{lem:gHN bir pullback}
Let $\varphi\colon X'\to X$ be a projective birational morphism from a normal variety, and let $E$ be a reflexive sheaf on $X$. Then: 
\begin{enumerate}
    \item The natural maps $E\to \varphi_*\varphi^{[*]}E$ and $H^0(X,E)\to H^0(X',\varphi^{[*]}E)$ are isomorphisms.
    \item For any $m\in\bN$ and $\lambda\in \bR$ we have
    \[
    \cF_{\mathrm{gHN},\varphi^*\alpha}^\lambda H^0(X',\varphi^{[*]}E) = \cF_{\mathrm{gHN},\alpha}^\lambda H^0(X,E).
    \]
\end{enumerate}
\end{lem}


\begin{proof}
Let $E'=\varphi^{[*]}E$. Let $U\subseteq X$ be the big open set over which $\varphi$ is an isomorphism and $j\colon U\to X$ the inclusion. We have a chain of inclusions
\[
E\subseteq \varphi_*E' \subseteq j_*(E|_U).
\]
Since $E$ is reflexive, we have $j_*(E|_U)=E$, so all the maps above are isomorphisms. In particular, 
\[
H^0(X,E) = H^0(X,\varphi_*E')\cong H^0(X',E'),
\]
which proves (1).

For any subspace $V$ of $H^0(X,E)=H^0(X',E')$, the subsheaves $E_0\subseteq E$ and $E'_0\subseteq E'$ globally generated by $V$ restrict to the same sheaf on $U$. Thus by Lemma \ref{lem:detect semistability on open set} we get $\mu_{\min,\varphi^*\alpha}(E'_0) = \mu_{\min,\alpha}(E_0)$, and (2) follows by the definition of the globally generated HN filtration.
\end{proof}

The following is another useful property of the globally generated HN filtration. It allows us to compare the globally generated HN filtration when the curve class varies.

\begin{lem} \label{lem:gHN add psef class}
Let $M_1,M_2$ be big $\bR$-divisor on $X$ and let $\alpha_i = \langle M_i^{d-1}\rangle$ $(i=1,2)$. Assume that $M_1-M_2$ is pseudo-effective. Then 
\[
\cF_{\mathrm{gHN},\alpha_2}^\lambda H^0(X,E) \subseteq \cF_{\mathrm{gHN},\alpha_1}^\lambda H^0(X,E)
\] 
for all $m\in\bN$ and $\lambda\in \bR$.
\end{lem}

In contrast, it is much more difficult to control the HN filtration when the curve class varies.

\begin{proof}
From the definition of the globally generated HN filtration, it suffices to show that for any globally generated torsion free sheaf $E$ on $X$, we have  $\mu_{\min,\alpha_1}(E) \ge \mu_{\min,\alpha_2}(E)$. To see this, let $E\twoheadrightarrow E'$ be a torsion free quotient. Then $E'$ is also globally generated, hence $D:=c_1(E')$ is a movable divisor class. By Lemma \ref{lem:pos intersection ineq} and our assumption on $M_i$, we have
\[
\mu_{\alpha_1}(E') = \frac{D\cdot \langle M_1^{d-1}\rangle}{\mathrm{rank}(E')}\ge \frac{D\cdot \langle M_2^{d-1}\rangle}{\mathrm{rank}(E')} = \mu_{\alpha_2}(E'). 
\]
Since $E'$ is an arbitrary quotient, this gives $\mu_{\min,\alpha_1}(E) \ge \mu_{\min,\alpha_2}(E)$ as desired.
\end{proof}

A  caveat of the globally generated HN filtration is that the graded quotient
\[
\gr_{\mathrm{gHN}}^\lambda E:=\cF_{\mathrm{gHN}}^\lambda E/\cF_{\mathrm{gHN}}^{>\lambda}E
\]
is no longer semistable; by definition $\mu_{\min}(\gr_{\mathrm{gHN}}^\lambda E)\ge \mu_{\min}(\cF_{\mathrm{gHN}}^\lambda E)\ge \lambda$, but not much can be said about $\mu_{\max}(\gr_{\mathrm{gHN}}^\lambda E)$. Nonetheless, we show that 
\[
\gr_{\mathrm{gHN}}^\lambda H^0(X,E):=\cF_{\mathrm{gHN}}^\lambda H^0(X,E)/\cF_{\mathrm{gHN}}^{>\lambda}H^0(X,E)
\]
can be built out of sections of sheaves of maximal slope $\lambda$, in a sense made precise below. This suffices for most of our applications. In particular, we shall prove the following refinement of Theorem \ref{thm:Le Potier-Simpson linear series} (in the special case we need).

\begin{thm} \label{thm:LP-S via maximal gHN slope}
Let $E$ be a torsion free coherent sheaf on a normal projective variety $X\subseteq \mathbb{P}^N$ of dimension $n$ and degree $d$, and let $V$ be a subspace of $H^0(X,E)$. Let $Z\subseteq X$ be a general complete intersection (by hyperplanes) of codimension $m$ ($1\le m\le n$), and let $W$ be the image of $V$ in $H^0(Z,E|_Z)$. Then we have (slopes are computed with respect to the polarization $\mathcal{O}_X(1)$)
\[
\dim W \ge \sum_{\lambda\ge 0} \frac{\dim \gr_{\mathrm{gHN}}^\lambda V}{\prod_{j=n-m+1}^n\left(\frac{\lambda}{dj}+1\right)}.
\]
In particular,
\[
\dim V \le \dim W\cdot \prod_{j=n-m+1}^n \left(1+\frac{\lambda_{\max}(E)}{dj}\right).
\]
\end{thm}

As a preparation for the proof, we give an alternative description of the globally generated HN filtration by iterating the HN filtration construction and the global section functor. Start with $E_\lambda^{(0)}:=E$ for all $\lambda\ge 0$. For any $i\in \bN$, we inductively define
\begin{equation} \label{e:V^i_lambda}
V_\lambda^{(i)}:=H^0(X,\cF_{\HN}^\lambda E_\lambda^{(i)}),
\end{equation}
and
\begin{equation} \label{e:E^i_lambda}
E_\lambda^{(i+1)}:=(E_\lambda^{(i)})_{V_\lambda^{(i)}} = \mathrm{Im}(V_\lambda^{(i)}\otimes \cO_X \xrightarrow{\mathrm{ev}} E_\lambda^{(i)}).
\end{equation}
We always have $E=E_\lambda^{(0)}\supseteq E_\lambda^{(1)}\supseteq \cdots$, hence every $V_\lambda^{(i)}$ is a subspace of $H^0(X,E)$, and $V_\lambda^{(0)}\supseteq V_\lambda^{(1)}\supseteq \cdots$. 

\begin{lem} \label{lem:slope filt as iterative HN}
Notation as above. Then for any $i>\mathrm{rank}(E)$ and any $\lambda\in\bR$ we have $E_\lambda^{(i)} = \cF_{\mathrm{gHN}}^\lambda E$ and $V_\lambda^{(i)} = \cF_{\mathrm{gHN}}^\lambda H^0(X,E)$.
\end{lem}

\begin{proof}
Fix some $\lambda\in \bR$, and let $V_\lambda = \cF_{\mathrm{gHN}}^\lambda H^0(X,E)$ and $E_\lambda = \cF_{\mathrm{gHN}}^\lambda E$. We first show that 
\begin{equation} \label{e:V in all V^i}
V_\lambda\subseteq V_\lambda^{(i)}
\end{equation}
for all $i\in\bN$. When $i=0$, this follows from Lemma \ref{lem:slope filt in HN}. If \eqref{e:V in all V^i} holds for some $i$, then we have $E_\lambda\subseteq E_\lambda^{(i+1)}$ by definition \eqref{e:E^i_lambda}, hence $V_\lambda\subseteq H^0(X,E_\lambda^{(i+1)})$. In fact, $V_\lambda\subseteq \cF_{\mathrm{gHN}}^\lambda H^0(X,E_\lambda^{(i+1)})$ as $\mu_{\min}(E_\lambda)\ge \lambda$. Another application of Lemma \ref{lem:slope filt in HN} then gives $V_\lambda\subseteq V_\lambda^{(i+1)}$. By induction, this implies \eqref{e:V in all V^i} for all $i$. It follows that $E_\lambda \subseteq E_\lambda^{(i)}$ for all $i$ as well.

By \eqref{e:E^i_lambda}, the sheaf $E_\lambda^{(i)}$ is globally generated for any $i\ge 1$, in which case we also have $V_\lambda^{(i-1)}\cong H^0(X,E_\lambda^{(i)})$. If $\mu_{\min}(E_\lambda^{(i_0)})\ge \lambda$ for some $i_0\ge 1$, then from the definition of the globally generated HN filtration we see that $E_\lambda^{(i_0)}\subseteq E_\lambda$. Thus $E_\lambda^{(i)}\subseteq E_\lambda$ for all $i\ge i_0$. Combined with other inclusion $E_\lambda \subseteq E_\lambda^{(i)}$ we deduce that $E_\lambda = E_\lambda^{(i)}$ and therefore, $V_\lambda = V_\lambda^{(i)}$, for all $i\ge i_0$.

Hence, if the lemma is false, we must have $\mu_{\min}(E_\lambda^{(i)})< \lambda$ for all $1\le i\le \mathrm{rank}(E)+1$. Note that $E_\lambda^{(i+1)}\subseteq \cF_{\HN}^\lambda E_\lambda^{(i)}$ by construction. Thus
\[
\mathrm{rank}(E_\lambda^{(i+1)}) \le \mathrm{rank}(\cF_{\HN}^\lambda E_\lambda^{(i)}) < \mathrm{rank}(E_\lambda^{(i)})
\]
for all $1\le i\le \mathrm{rank}(E)+1$. This is a contraction as $0\le \mathrm{rank}(E_\lambda^{(i)})\le \mathrm{rank}(E)$ for all $i$. 
\end{proof}

The following lemma relates $\gr_{\mathrm{gHN}}^\lambda H^0(X,E)$ to global sections of sheaves of $\mu_{\max}\le \lambda$.

\begin{lem} \label{lem:refined gHN filtration}
There are $\bR\times \bN$-indexed refinements $\cF^{\bullet, \bullet}$ of the filtrations $\cF_{\mathrm{gHN}}$ on both $H^0(X,E)$ and $E$ such that the following are satisfied for all $\lambda\in \bR$ and $i\in\bN$:
\begin{enumerate}
    \item $\cF^{\lambda,0} = \cF_{\mathrm{gHN}}^\lambda$ and $\cF^{\lambda,i} = \cF_{\mathrm{gHN}}^{>\lambda}$ when $i\gg 0$. 
    \item $\cF^{\lambda,i+1}E\subseteq \cF_{\HN}^{>\lambda}\cF^{\lambda,i}E$.
    \item $\cF^{\lambda,i} H^0(X,E)\subseteq H^0(X, \cF^{\lambda,i} E)$.
    \item The induced map 
    \begin{equation} \label{e:graded of refined filtration}
    \cF^{\lambda,i} H^0(X,E)/\cF^{\lambda,i+1} H^0(X,E)\to H^0(X,\cF^{\lambda,i} E/\cF_{\HN}^{>\lambda} \cF^{\lambda,i} E)
    \end{equation}
    is injective.
\end{enumerate}
\end{lem}

\begin{proof}
We essentially iterate the same construction in \eqref{e:V^i_lambda} and \eqref{e:E^i_lambda} to get $\cF_{\mathrm{gHN}}^{>\lambda}$ but with $\cF_{\mathrm{gHN}}^\lambda E$ (rather than $E$) as the initial input. Start with $\cF^{\lambda,0} = \cF_{\mathrm{gHN}}^\lambda$ as required by (1), then inductively define
\[
\cF^{\lambda,i+1} H^0(X,E) := H^0(X,\cF_{\HN}^{>\lambda}\cF^{\lambda,i}E)
\]
and
\[
\cF^{\lambda,i+1} E := \mathrm{Im}(H^0(X,\cF_{\HN}^{>\lambda}\cF^{\lambda,i}E)\otimes \cO_X \xrightarrow{\mathrm{ev}} \cF_{\HN}^{>\lambda}\cF^{\lambda,i}E).
\]
Then (2)--(4) are satisfied by construction, and the second equality in (1) holds by the same argument as in Lemma \ref{lem:slope filt as iterative HN}.
\end{proof}

We can now prove Theorem \ref{thm:LP-S via maximal gHN slope}.

\begin{proof}[Proof of Theorem \ref{thm:LP-S via maximal gHN slope}]
Consider the $\bR\times \bN$-indexed filtrations $\cF^{\bullet,\bullet}$ refining $\mathcal{F}_{\mathrm{gHN}}$ on $H^0(X,E)$ and $E$ given by Lemma \ref{lem:refined gHN filtration}, together with the induced filtrations on the subspace $V\subseteq H^0(X,E)$. Let 
\[
V_{\lambda,i}:=\cF^{\lambda,i}V /\cF^{\lambda,i+1} V \quad \mathrm{and} \quad E_{\lambda,i}:=\cF^{\lambda,i}E /\cF_{\HN}^{>\lambda} \cF^{\lambda,i}E.
\]
By construction and Lemma \ref{lem:refined gHN filtration}(1), we have 
\begin{equation} \label{eq:dim gr V}
\dim V = \sum_\lambda \dim \gr_{\mathrm{gHN}}^\lambda V \quad \mathrm{and}\quad
\dim \gr_{\mathrm{gHN}}^\lambda V = \sum_i \dim V_{\lambda,i}
\end{equation}
By Lemma \ref{lem:refined gHN filtration}(2)(4), we may identify $V_{\lambda,i}\subseteq H^0(X,\cF^{\lambda,i}E/\cF^{\lambda,i+1}E)$ with its image in $ H^0(X,E_{\lambda,i})$. Let $W_{\lambda,i}$ be the image of $V_{\lambda,i}$ under the restriction map
\[
H^0(X,E_{\lambda,i})\to H^0(Z,E_{\lambda,i}|_Z).
\]
Then by the following Lemma \ref{lem:restricted filtered h^0} we have
\begin{equation} \label{eq:dim W}
\dim W\ge \sum_{\lambda,i} \dim W_{\lambda,i}.
\end{equation}
From the definition of $E_{\lambda,i}$, we know that $\mu_{\max}(E_{\lambda,i})\le \lambda$, thus by Theorem \ref{thm:Le Potier-Simpson linear series} we get
\[
\dim V_{\lambda,i}\le \dim W_{\lambda,i}\cdot \prod_{j=n-m+1}^n \left(1+\frac{\lambda}{dj}\right).
\]
Since $V_{\lambda,i}$ and $E_{\lambda,i}$ are zero when $\lambda>\lambda_{\max}(E)$ or $\lambda<0$, combined with \eqref{eq:dim gr V} and \eqref{eq:dim W} the theorem follows.
\end{proof}

The following result is used in the above proof.

\begin{lem} \label{lem:restricted filtered h^0}
Let $E$ be a coherent sheaf on a projective variety $X\subseteq \bP^N$, let $0=E_m\subseteq \dots \subseteq E_1\subseteq E_0=E$ be a filtration, and let $Z\subseteq X$ be a general complete intersection. Let $V\subseteq H^0(X,E)$ be a subspace, let $W$ be its image in $H^0(Z,E|_Z)$, and let $W_i$ be the image of $V\cap H^0(X,E_i)$ in $H^0(Z,(E_i/E_{i+1})|_Z)$. Then
\[
\dim W\ge \sum_{i=0}^{m-1} \dim W_i.
\]
\end{lem}

\begin{proof}
Since $Z$ is a general complete intersection, the short exact sequence $0\to E_{i+1}\to E_{i}\to E_i/E_{i+1}\to 0$ restricts to an exact sequence $0\to E_{i+1}|_Z\to E_{i}|_Z\to (E_i/E_{i+1})|_Z\to 0$ on $Z$, hence the induced map 
\begin{equation} \label{eq:restricted h^0 exact seq}
0\to H^0(Z,E_{i+1}|_Z)\to H^0(Z,E_{i}|_Z)\to H^0(Z,(E_i/E_{i+1})|_Z)
\end{equation}
is exact. In particular, if we let $V'_i=V\cap H^0(X,E_i)$ and let $W'_i$ be the image of $V'_i$ in $H^0(Z,E_{i}|_Z)$, then clearly $W'_i$ surjects onto $W_i$ and \eqref{eq:restricted h^0 exact seq} says that $W'_{i+1}$ lies in the kernel of $W'_i\to W_i$. Thus
\[
\dim W'_i\ge \dim W'_{i+1} + \dim W_i.
\]
Since $W'_0=W$ and $W'_{m-1} = W_{m-1}$, the lemma follows by descending induction on $i$.
\end{proof}

The following refinement of Lemma \ref{lem:FM slope} is not used in the rest of this paper but may be of independent interest. It can also be used to give another proof of the hyperplane restriction ($m=1$) case of Theorem \ref{thm:LP-S via maximal gHN slope} by following the lines in the proof of Theorem \ref{thm:Le Potier-Simpson linear series}. We leave the details to the interested readers.

\begin{lem} \label{lem:FM slope P^n via max gHN slope}
Let $E$ be a torsion free coherent sheaf on $\mathbb{P}^n$. Let
\[
Z=\{(x,H)\,|\,x\in H\}\subseteq \mathbb{P}^n\times \check{\mathbb{P}}^n
\]
be the incidence variety with projections $p\colon Z\to \mathbb{P}^n$ and $q\colon Z\to \check{\mathbb{P}}^n$ as in Lemma \ref{lem:FM slope}. Assume that $\check{E}:=q_*p^*E\neq 0$. Then
\begin{enumerate}
    \item $\mu_{\max}(\check{E})\le -1$ if $H^0(E)=0$.
    \item If $H^0(E)\neq 0$, then we have
    \[
    \mu_{\max}(\check{E})\le \frac{\lambda_{\max}(E)}{n}.
    \]
\end{enumerate}
\end{lem}

\begin{proof}
 Let $W=\mathbb{P}^n\times \check{\mathbb{P}}^n$ with two projections $\pi_1\colon W\to \mathbb{P}^n$, $\pi_2\colon W\to \check{\mathbb{P}}^n$, and let 
\[
\mathcal{O}_{W}(a,b) :=\pi_1^*\mathcal{O}_{\mathbb{P}^n}(a)\otimes \pi_2^*\mathcal{O}_{\check{\mathbb{P}}^n}(b)\,.
\] 
We have an exact sequence
\[
0\to \cO_W(-1,-1)\to \cO_W\to \cO_Z\to 0.
\]
Since $W$ and $Z$ are both projective bundles over $\mathbb{P}^n$ (in particular, they are flat over $\mathbb{P}^n$), the sequence stays exact after tensoring with the pullback of $E$:
\[
0\to \pi_1^*E\otimes  \cO_X(-1,-1)\cong \pi_1^*(E(-1))\otimes \pi_2^*\cO_{\check{\mathbb{P}}^n}(-1)\to \pi_1^*E\to p^*E\to 0.
\]
Pushing forward to $\check{\mathbb{P}}^n$, we get an exact sequence
\begin{equation} \label{eq:exact seq for E check with R^1}
H^0(E)\otimes \cO_{\check{\mathbb{P}}^n} \xrightarrow{\varphi} \check{E}=q_*p^*E \to H^1(E(-1))\otimes \cO_{\check{\mathbb{P}}^n}(-1).    
\end{equation}
In particular, $\mathrm{im}(\varphi)$ is globally generated while the maximal slope of $\mathrm{coker}(\varphi)$ is $\le -1$. It follows that $\cF_\HN^0 \check{E} = \mathrm{im}(\varphi)$ and $\mu_{\max}(\check{E})\le -1$ if $H^0(E)=0$. Thus (1) holds. 

To continue, let $E'\subseteq E$ be the image of evaluation map $H^0(E)\otimes \cO_{\bP^n}\to E$, then  we claim
\begin{equation} \label{eq:same HN>=0 part}
\cF_\HN^0\check{E}' = \cF_\HN^0\check{E},    
\end{equation}
where $\check{E}':=q_*p^*E'$. To see this, we have a commutative diagram
\[
\begin{tikzcd}
 H^0(E')\otimes \cO_{\check{\mathbb{P}}^n} \arrow[r, "\varphi'"] \arrow[d, "\cong"'] &  \check{E}' \arrow[d] \\
 H^0(E)\otimes \cO_{\check{\mathbb{P}}^n} \arrow[r, "\varphi"] & \check{E}
\end{tikzcd}
\]
and the map $\check{E}'\to \check{E}$ on the right is injective. Since  $\cF_\HN^0 \check{E}' = \mathrm{im}(\varphi')$ by the same argument above, \eqref{eq:same HN>=0 part} follows. Therefore, in order to prove (2), we may replace $E$ by its subsheaf generated by global sections and assume that $E$ is globally generated.

Let $\lambda=\lambda_{\max}(E)\ge 0$. By Lemma \ref{lem:FM slope}, we are done in (2) if $\mu_{\max}(E) \le \lambda$. Otherwise, there is an exact sequence 
\[
0\to E'=\cF_\HN^{>\lambda}E \to E \to E'' = E/\cF_\HN^{>\lambda} E\to 0,
\]
which induces an exact sequence
\begin{equation} \label{eq:FM transform left exact seq}
0\to \check{E}'\to \check{E}\to \check{E}''.    
\end{equation}
Note that $E'\neq 0$ (otherwise $\mu_{\max}(E)\le \lambda$) and $E''\neq 0$ (otherwise $\lambda_{\max}(E)\ge \mu_{\min}(E)>\lambda$, a contradiction). If $H^0(E')=0$ and $\check{E}'\neq 0$, then $\mu_{\max}(\check{E}')\le -1$ by (1). If $H^0(E')\neq 0$, then since $\lambda_{\max}(E')\le \lambda_{\max}(E)=\lambda$, we may assume by induction on the rank of $E$ that $\mu_{\max}(\check{E}')\le \frac{\lambda}{n}$. On the other hand, since $\mu_{\max}(E'')\le \lambda$ by construction, we also have $\mu_{\max}(\check{E}'')\le \frac{\lambda}{n}$ by Lemma \ref{lem:FM slope}. Therefore from \eqref{eq:FM transform left exact seq} we see that $\mu_{\max}(\check{E})\le \frac{\lambda}{n}$ as desired.
\end{proof}

Combining Theorem \ref{thm:LP-S via maximal gHN slope} and Proposition \ref{prop:hyperplane restriction almost equality abstract version}, we also obtain:

\begin{prop} \label{prop:hyperplane restriction almost equality gHN version}
Let $E$ be a torsion free coherent sheaf on a normal projective variety $X\subseteq \mathbb{P}^N$ of dimension $n$ and degree $d$. Let $D\subseteq X$ is a general hyperplane section and let $W$ be the image of the restriction map $H^0(X,E)\to H^0(D,E|_D)$. Assume that
\[
h^0(X,E) \ge (1-\varepsilon)\left(1+\frac{\lambda_{\max}(E)}{dn}\right)\dim W
\]
for some $0<\varepsilon<1$. Then for $\lambda:=\frac{\lambda_{\max}(E)}{d}$ and any integer
\[
0\le k\le \max\{0, \lambda+1-\varepsilon^{\frac{1}{2n}}(\lambda+n)\},
\]
if $W_k\subseteq H^0(X,E)$ is the image of the multiplication map $H^0(X,E(-k))\otimes H^0(\mathbb{P}^N,\mathcal{O}_{\mathbb{P}^N}(k))\to H^0(X,E)$, then 
\[
\dim W_k \ge (1-\varepsilon^{\frac{1}{2n}})\cdot h^0(X,E).
\] 
\end{prop}

This result will be used to study the polystability of the tangent sheaf of a K-semistable Fano variety.

\begin{proof}
It suffices to verify the assumptions of Lemma \ref{lem:numerical cor of LP-S} (hence of Proposition \ref{prop:hyperplane restriction almost equality abstract version}) for $\lambda=\frac{\lambda_{\max}(E)}{d}$. This follows from Theorem \ref{thm:LP-S via maximal gHN slope} and the fact that $\lambda_{\max}(E)\ge \lambda_{\max}(E(-k))+dk$ for all $k\ge 0$.
\end{proof}




\section{Weak positivity}\label{s-weakpositivity}

In this section, we establish a few results on the positivity properties of the pushforward of canonical divisors of foliations, which later will be used in the proof of Theorem \ref{t-slope}. We start by recalling the definition of pseudo-effective and weakly positive sheaves, see \cite[Definition 2.1]{HP-foliation} and \cite[Definition 2.11]{Viehweg-moduli}.
\subsection{Weakly positive sheaves}
\begin{defn}
Let $X$ be a normal quasi-projective variety, and let $H$ be an ample Cartier divisor on $X$. Let $E$ be a torsion free coherent sheaf on $X$. We say that $E$ is pseudo-effective if $E\neq 0$ and for all $c > 0$ there exist positive integers $l,m$ with $m > cl$ such that 
\[
H^0\left(X, S^{[m]}E \otimes \mathcal{O}_X(lH)\right) \neq 0.
\]
We say that $E$ is weakly positive if for all $c > 0$ there exist positive integers $l,m$ with $m > cl$ such that $S^{[m]}E \otimes \mathcal{O}_X(lH)$ is generically generated by global sections, i.e. the evaluation map
\[
H^0\left(X, S^{[m]}E \otimes \mathcal{O}_X(lH)\right) \otimes \mathcal{O}_X \to S^{[m]}E \otimes \mathcal{O}_X(lH)
\]
is surjective at the generic point of $X$.
\end{defn}

Note that the definition of pseudo-effectivity is a slight generalization of \cite[Definition 2.1]{HP-foliation} since we do not require $X$ to be projective or $E$ to be reflexive. As in \cite{HP-foliation} and \cite{Viehweg-moduli}, the definition is independent of the choice of $H$. By definition (and since $X$ is normal), a reflexive sheaf $E$ is pseudo-effective (resp. weakly positive) if and only if its restriction to any big open subset of $X$ is pseudo-effective (resp. weakly positive). In practice we will often take the big open subset to be the locus where the sheaf is locally free. Clearly, if $E\neq 0$ is weakly positive, then it is also pseudo-effective. 

By the same proof of \cite[Lemma 2.7]{Druel-decomposition}, a locally free sheaf $E$ is pseudo-effective if and only if the tautological line bundle $\mathcal{O}_{\mathbb{P}(E)}(1)$ on $\mathbb{P}(E)$ is pseudo-effective. See \cite[Lemma 2.3]{HP-foliation} for a similar criterion for general reflexive sheaves. More generally, we have

\begin{lem} \label{lem:pseff on proj bundle}
Let $E,E'$ be locally free sheaves on a normal quasi-projective variety $X$. Let $\pi\colon P:=\mathbb{P}(E)\to X$ be the projective bundle, and let $\mathcal{O}_P(1)$ be the tautological line bundle. Assume that $\pi^*E'\otimes \mathcal{O}_P(1)$ is pseudo-effective. Then $E\otimes E'$ is also pseudo-effective. 
\end{lem}

\begin{proof}
Let $H$ be an ample Cartier divisor on $X$ such that $E\otimes \mathcal{O}_X(H)$ is ample and $E^*\otimes \mathcal{O}_X(H)$ is globally generated. Then $L:=\pi^*\mathcal{O}_X(H)\otimes \mathcal{O}_P(1)$ is ample and we have an inclusion $E\hookrightarrow \mathcal{O}_X(H)^{\oplus r}$ for some integer $r>0$. Since $\pi^*E'\otimes \mathcal{O}_P(1)$ is pseudo-effective, for any $c>0$ there exist positive integers $l,m$ with $m>cl$ such that
\[
H^0(P,\pi^*(\mathrm{Sym}^m E')\otimes \mathcal{O}_P(m)\otimes L^{\otimes l}) \neq 0.
\]
Since 
\begin{align*}
    H^0(P,\pi^*(\mathrm{Sym}^m E')\otimes \mathcal{O}_P(m)\otimes L^{\otimes l}) & = H^0(P,\pi^*(\mathrm{Sym}^m E'\otimes \mathcal{O}_X(lH))\otimes \mathcal{O}_P(m+l)) \\ 
    & = H^0(X,\mathrm{Sym}^m E'\otimes \mathcal{O}_X(lH)\otimes \mathrm{Sym}^{m+l} E),
\end{align*}
and we have an inclusion 
\[
\mathrm{Sym}^{m+l} E\hookrightarrow \mathrm{Sym}^m E\otimes \mathrm{Sym}^l \left( \mathcal{O}_X(H)^{\oplus r} \right) = \mathrm{Sym}^m E\otimes \mathcal{O}_X(lH)^{\oplus \binom{l+r-1}{r-1}}
\]
induced by the inclusion $E\hookrightarrow \mathcal{O}_X(H)^{\oplus r}$, we conclude that
\[
H^0(X,\mathrm{Sym}^m (E'\otimes E)\otimes \mathcal{O}_X(2lH)) \neq 0.
\]
As $m>cl$ and $c$ is arbitrary, this shows that $E\otimes E'$ is pseudo-effective.
\end{proof}

We also have the following elementary property of pseudo-effective and weakly positive sheaves.

\begin{lem} \label{lem:slope of pseff and weak pos sheaf}
Let $E$ be a nonzero torsion free coherent sheaf on a smooth projective variety $X$, and let $\alpha$ be a movable curve class on $X$. Assume that $E$ is pseudo-effective (resp. weakly positive). Then $\mu_{\max,\alpha}(E)\ge 0$ (resp. $\mu_{\min,\alpha}(E)\ge 0$). 
\end{lem}

\begin{proof}
First assume that $E$ is pseudo-effective. Then by definition, for any $c>0$ there exist positive integers $l,m$ with $m>cl$ such that
\[
H^0\left(X, S^{[m]}E \otimes \mathcal{O}_X(lH)\right) \neq 0.
\]
In particular, $\mu_{\max,\alpha}(S^{[m]}E \otimes \mathcal{O}_X(lH))\ge 0$. On the other hand, we have
\[
\mu_{\max,\alpha}(S^{[m]}E \otimes \mathcal{O}_X(lH)) = m\cdot \mu_{\max,\alpha}(E) + l\cdot (H\cdot \alpha) \le m\cdot \mu_{\max,\alpha}(E) + \frac{m}{c}\cdot (H\cdot \alpha),
\]
dividing by $m$ and letting $c\to \infty$ gives $\mu_{\max,\alpha}(E)\ge 0$. The proof for weakly positive sheaves is similar, noting that $\mu_{\min,\alpha}(S^{[m]}E \otimes \mathcal{O}_X(lH))\ge 0$ if $S^{[m]}E \otimes \mathcal{O}_X(lH)$ is generically generated by global sections.
\end{proof}

Another slope estimate we need from weak positivity is the following.

\begin{lem} \label{lem:slope estimate from positivity on Proj}
Let $E,E'$ be nonzero torsion free coherent sheaves on a smooth projective variety $X$, and let $\alpha$ be a movable curve class on $X$. Let $U\subseteq X$ be a big open subset such that $E|_U$ and $E'|_U$ are locally free and consider the projective bundle $\pi\colon P:=\mathbb{P}(E|_U) \to U$. 
\begin{enumerate}
    \item If $\pi^*E' \otimes \mathcal{O}_P(1)$ is pseudo-effective, then $\mu_{\max}(E') + \mu_{\max}(E) \ge 0$.
    \item If $\pi^*E' \otimes \mathcal{O}_P(1)$ is weakly positive, then $\mu_{\min}(E') + \mu_{\max}(E) \ge 0$.
\end{enumerate}
\end{lem}

\begin{proof}
If $\pi^*E' \otimes \mathcal{O}_P(1)$ is pseudo-effective, then so is $E' \otimes E$ by Lemma \ref{lem:pseff on proj bundle}, hence 
\[
\mu_{\max}(E') + \mu_{\max}(E) = \mu_{\max}(E' \otimes E) \ge 0
\]
by Lemma \ref{lem:slope of pseff and weak pos sheaf} and \cite[Theorem 4.2]{GKP-movable-semistable}, and part (1) follows. If $\pi^*E' \otimes \mathcal{O}_P(1)$ is weakly positive, then so is $\pi^*F' \otimes \mathcal{O}_P(1)$ for nonzero torsion free quotient $E'\twoheadrightarrow F'$. By part (1), we get $\mu_{\max}(F') + \mu_{\max}(E) \ge 0$. Taking $F'$ to be the quotient sheaf with minimal slope, we have $\mu_{\min}(E')=\mu(F')=\mu_{\max}(F')$ and part (2) follows.
\end{proof}

\subsection{Positivity of canonical divisors of foliations}
We next study positivity properties of the canonical divisors of foliations. The main result we need is Lemma \ref{lem:foliated pushforward weakly positive} which says that under certain singularity assumptions, the pushforward of the canonical divisor of a foliation is very close to being weakly positive. This may be well-known to the experts but we are unable to find a suitable reference, so we include a complete proof. We start by recalling the pseudo-effectivity of foliated log canonical divisor.

\begin{lem} \label{lem:foliated pair pseff}
Let $f\colon X\to Y$ be a projective surjective morphism of normal quasi-projective varieties, and let $\Delta\ge 0$ be a $\mathbb{Q}$-divisor on $X$. Let $F$ be the foliation on $X$ induced by $f$, and let $W$ be the generic fiber of $f$. Assume that $(X,\Delta)$ is log canonical over the generic point of $Y$ and that $(K_X+\Delta)|_W$ is pseudo-effective. Then $K_F+\Delta$ is pseudo-effective.
\end{lem}

\begin{proof}
This essentially follows from \cite[Lemma 5.1]{ACSS-moduli-part}.
Here we give an alternative proof by reducing the statement to \cite[Proposition 4.1]{Druel-nef-anticanonical}. By considering a projective compactification $\overline{X}$, $\overline{Y}$ of $X$ and $Y$ such that the morphism $f$ extends to $\overline{X}\to \overline{Y}$, we may assume that $X$ and $Y$ are projective (otherwise replace $X,Y$ with $\overline{X},\overline{Y}$ and $\Delta$ with its closure in $\overline{X}$). It suffices to show that $K_F+\Delta+A$ is pseudo-effective for any ample $\bQ$-divisor $A$, thus by adding a small ample $\bQ$-divisor in general position to $\Delta$, we may assume that $\kappa(W,(K_X+\Delta)|_W)\ge 0$. Let $\pi\colon X'\to X$ be a resolution of singularities, let $g\colon X'\to Y$ be the induced morphism, let $W'$ be the general fiber of $g$ (which is the same as the strict transform of $W$), and let $F'$ be the foliation on $X'$ induced by $g$. Let $\Delta'=\pi_*^{-1}\Delta + E$ where $E$ is the sum of all $\pi$-exceptional divisors. Then we have
\[
(K_{X'}+\Delta')|_{W'} \ge \pi^*(K_X+\Delta)|_W
\]
since $(X,\Delta)$ is log canonical over the generic point of $Y$. In particular, $(K_{X'}+\Delta')|_{W'}$ is pseudo-effective. Since $X'$ is smooth, $K_{F'}$ is Cartier, hence by \cite[Proposition 4.1]{Druel-nef-anticanonical} we know that $K_{F'}+\Delta'$ is pseudo-effective, thus so is $K_F+\Delta=\pi_*(K_{F'}+\Delta')$.
\end{proof}

Later we also need some characterization of the case when $K_F+\Delta$ is numerically trivial. This is given by the next result.

\begin{lem} \label{lem:K_F+D=0 implies product up to cover}
Let $f\colon X\to Y$ be a surjective equidimensional morphism of normal projective varieties such that $-K_{X/Y}$ is $\bQ$-Cartier ample over $Y$, and let $F\subseteq T_X$ be the induced foliation. Let $\Delta\ge 0$ be a $\bQ$-divisor on $X$ such that $(X,\Delta)$ is klt over the generic point of $Y$ and $K_X+\Delta\sim_{f,\bQ} 0$. Then
$K_F+\Delta$ is numerically trivial if and only if there exists a quasi-\'etale Galois cover $h\colon X'\to X$ and a product decomposition $(X',\Delta')\cong Y'\times (Z',D')$ with $\Delta'=h^*\Delta$ such that
\begin{enumerate}
    \item the Galois group $G$ is contained $\Aut(Y')\times \Aut(Z',D')$, and
    \item we have $Y\cong Y'/G$, with the morphism $f$ given by $X\cong X'/G\to Y'/G$.
\end{enumerate}
\end{lem}

\begin{proof}
It is clear that if $(X,\Delta)\cong (Y'\times (Z',D'))/G$ and $K_X+\Delta\sim_{f,\bQ} 0$, then $K_{Z'}+D'\sim_\bQ 0$ and $K_F+\Delta\sim_\bQ 0$. For the other direction, assume that $K_F+\Delta\equiv 0$. By the canonical bundle formula \cite[Theorem 8.5.1]{Kol-canonical-bundle-formula}, we have
\[
K_{X}+\Delta\sim_{\mathbb{Q}} f^*(K_Y+B+J) \, ,
\]
where $B$ is the boundary part and $J$ is the moduli part. Generally we have that $J$ is pseudo-effective \cite[Proposition 8.4.9]{Kol-canonical-bundle-formula} and
\[
K_{X/Y}-K_F\le f^*B.
\]
To see the latter inequality, recall that (see e.g. \cite[Paragraph 2.9]{Druel-nef-anticanonical})
\[
K_{X/Y} - K_F = \sum_Q (m_Q-1)Q ,
\]
where the summation runs over all prime divisors $Q$ on $X$ and $m_Q = \mult_Q(f^*P)$ where $P=f(Q)$. On the other hand, for any such $P$ and $Q$, since $1-\mult_P B$ is the log canonical threshold $\lct_{f^{-1}(\xi_P)}(X,\Delta; f^*P)$ over the generic point $\xi_P$ of $P$, we have 
\[
1-\mult_P B\le \frac{1}{m_Q},
\]
hence $\mult_Q f^*B \ge (1-\frac{1}{m_Q})\cdot \mult_Q f^*P = m_Q-1$ as desired. We have
\[
K_F+\Delta = (K_F+f^*B -K_{X/Y}) + (K_{X/Y}+\Delta - f^*B) = (K_F+f^*B -K_{X/Y}) + f^*J
\]
and both terms on the right hand side are pseudo-effective.
Therefore, if $K_F+\Delta\equiv 0$, then 
\[
 J\equiv 0\quad\mbox{and}\quad K_{X/Y}-K_F = f^*B \, ,
\]

From $J\equiv 0$, we conclude by \cite[Theorem 3.3]{Ambro-moduli} that there is a generic finite morphism $U\to Y$ such that 
\[
U\times_Y (X,\Delta)\cong U\times (X_y,\Delta_y)
\]
for a general $y\in Y$. We denote $(X_y,\Delta_y)$ by $(Z',D')$. The equality $K_{X/Y}-K_F = f^*B$ implies that for any prime divisor $P$ on $Y$, $f^*P$ has the same multiplicity along each component, and $(X,\Delta+{\rm red}(f^{-1}(P)))$ is log canonical over the generic point of $P$. By \cite{AK-semistable-reduction}, there exists a finite Galois morphism $Y'\to Y$  from a normal variety $Y'$, such that if $X':=(X\times_Y Y')^{\rm n}$ is the normalized base change, then $f'\colon X'\to Y'$ has reduced fibers over a big open set $V$ of $Y'$. Possible replacing $Y'$ by a further finite cover, we may assume that $U\subseteq V$. Let $h\colon X' \to X$ be the induced (finite Galois) cover. From the previous discussion, if we let $\Delta'=h^*\Delta$, then after possibly shrinking $V$ to another big open set, we may assume
$(X',\Delta')\times_{Y'} V\to V$ has log canonical fibers, and moreover
\[
(X',\Delta')\times_{Y'} U \cong (Z',D')\times U \, .
\]
By \cite[Theorem 5.2]{LWX-moduli} and the same proof there, we then have
\begin{equation} \label{eq:family isom over big open}
(X',\Delta')\times_{Y'} V \cong (Z',D')\times V.
\end{equation}
Since $f$ is equidimensional, so is $f'$, and $-K_{X'/Y'} = -h^*K_{X/Y}$ is ample over $Y'$. It follows that
\[
f'_*\mathcal{O}(-mK_{X'/Y'}) \cong H^0(Z',-mK_{Z'})\otimes \cO_{Y'}
\]
as $f'_*\mathcal{O}(-mK_{X'/Y'})$ is reflexive by Lemma \ref{lem:equidim pushforward reflexive} and the isomorphism holds over $V$ by \eqref{eq:family isom over big open}. Since
\[
X' \cong \Proj_{Y'} \bigoplus_{m\in\bN} f'_*\mathcal{O}(-mK_{X'/Y'}),
\]
this gives $X'\cong Y'\times Z'$. By construction, the action of the Galois group $G=\Aut(X'/X)$ is $f'$-equivariant, hence it preserves $K_{X'/Y'}$. Since $K_{X'/Y'} = g'^*K_{Z'}$ where $g'\colon X'\to Z'$ is the second projection, and $-K_{Z'}$ is ample by assumption, we see that the Galois action is also $g'$-equivariant. Therefore, 
\[
G\subseteq \Aut(Y')\times \Aut(Z',D')\subseteq \Aut(Y')\times \Aut(Z')
\]and (2) also holds by construction.

To finish the proof, it remains to show that such a product decomposition can be achieved by a quasi-\'etale cover of $X$. By construction, $G$ acts faithfully on $Y'$. Let $G_0$ be the kernel of $G\to {\rm Aut}(Z')$, let $Y_1=Y'/G_0$ and $G_1=G/G_0$. Since $G_0$ acts trivially on $Z'$, there is an isomorphism $X_1:=X'/G_0\cong Y_1\times Z'$ and the induced morphism $X_1\to X$ is Galois with Galois group $G_1\subseteq \Aut(Y_1)\times \Aut(Z')$. By our choice of $G_0$, the action of $G_1$ on the product factors $Y_1$ and $Z'$ are both faithful, hence for any non-trivial element $\varphi\in G_1$, the fixed locus is of codimension at least $2$. This implies that $Y_1\times Z'\to X$ is a quasi-\'etale morphism.
\end{proof}

Next we recall the weak positivity of the pushforward of log canonical divisors and derive some further consequences.

\begin{lem} \label{lem:relative mK weakly positive}
Let $f\colon X\to Y$ be a projective surjective morphism of normal quasi-projective varieties, and let $\Delta\ge 0$ be a $\mathbb{Q}$-divisor on $X$. Assume that $Y$ is smooth and $(X,\Delta)$ is log canonical over the generic point of $Y$. Then for any positive integer $m$ such that the horizontal part of $m\Delta$ has integer coefficients, 
\[
f_*\mathcal{O}_X(m(K_{X/Y}+\Delta)) 
\]
is weakly positive. 
\end{lem}

\begin{proof}
This is well-known to the experts but we are unable to find a reference in the generality we need, so we include a proof here for the reader's convenience.
Replacing  $X$ and $Y$ by projective compactifications as in the proof of Lemma \ref{lem:foliated pair pseff} (and keeping $Y$ smooth), we may assume that $X$ and $Y$ are projective. Let $\Delta^h$ be the horizontal part of $\Delta$, then $(X,\Delta^h)$ satisfies the same assumptions of the lemma. The inclusion
\[
f_*\mathcal{O}_X(m(K_{X/Y}+\Delta^h)) \hookrightarrow f_*\mathcal{O}_X(m(K_{X/Y}+\Delta))
\]
is an isomorphism at the generic point of $Y$, hence if $f_*\mathcal{O}_X(m(K_{X/Y}+\Delta^h))$ is weakly positive, then so is $f_*\mathcal{O}_X(m(K_{X/Y}+\Delta))$. Replacing $\Delta$ by $\Delta^h$, we may assume that every irreducible component of $\Delta$ dominates $Y$. In particular, since $(X,\Delta)$ is log canonical over the generic point of $Y$, every component of $\Delta$ has coefficient at most $1$. 

Let $\pi\colon X'\to X$ be a log resolution of $(X,\Delta)$, let $\Delta'=\pi_*^{-1}\Delta + E$ where $E$ is the sum of all $\pi$-exceptional divisors, and let $g\colon X'\to Y$ be the induced morphism. Then $(X',\Delta')$ is log canonical. By \cite[Theorem 1.1]{Fujino-weak-positivity}, we know that $g_*\mathcal{O}_{X'}(m(K_{X'/Y}+\Delta'))$ is weakly positive. Since $(X,\Delta)$ is log canonical over the generic point of $Y$, we have 
\[
K_{X'}+\Delta' = \pi^*(K_X+\Delta) + E'
\]
where every horizontal component of $E'$ is $\pi$-exceptional and has non-negative coefficient. In particular, the natural maps
\[
\pi_*\mathcal{O}_{X'}(m(K_{X'/Y}+\Delta')) \to \mathcal{O}_X(m(K_{X/Y}+\Delta))
\]
and
\[
g_*\mathcal{O}_{X'}(m(K_{X'/Y}+\Delta')) = f_*\pi_*\mathcal{O}_{X'}(m(K_{X'/Y}+\Delta')) \to f_*\mathcal{O}_X(m(K_{X/Y}+\Delta))
\]
are isomorphisms over the generic point of $Y$, hence as $g_*\mathcal{O}_{X'}(m(K_{X'/Y}+\Delta'))$ is weakly positive, so is $f_*\mathcal{O}_X(m(K_{X/Y}+\Delta))$.
\end{proof}

\begin{lem} \label{lem:foliated pushforward weakly positive}
Let $f\colon X\to Y$ be a projective morphism of normal quasi-projective varieties, and let $\Delta\ge 0$ be a $\mathbb{Q}$-divisor on $X$. Let $F\subseteq T_X$ be the foliation on $X$ induced by $f$. Assume that $(X,\Delta)$ is log canonical over the generic point of $Y$. Then there exists an effective Weil divisor $H$ on $Y$, such that:
\begin{enumerate}
    \item $f$ has generically non-reduced fibers over every generic point of $H$, and
    \item for any positive integer $m$ such that $m\Delta$ has integer coefficients, the sheaf 
    \[
        f_*\cO_X(m(K_F+\Delta))\otimes \cO_Y(H)
    \]
    is weakly positive. 
\end{enumerate}
\end{lem}

\begin{proof}
Since weak positivity can be checked on a big open subset and $f$ is flat over the codimension one points of $Y$, we may shrink $Y$ and assume that $Y$ is smooth and $f$ is flat (in particular, it is equidimensional). 
By \cite[Proposition 5.1]{AK-semistable-reduction} (applied to the big open set of $X$ where $f$ is toroidal), there exists a finite morphism $Y'\to Y$ from a smooth quasi-projective variety $Y'$ such that if $X_0$ is the main component of $X\times_Y Y'$, and $X'$ is the normalization of $X_0$, then the fibers of the induced morphism $f'\colon X'\to Y'$ over the codimension one points of $Y'$ are generically reduced. In particular, if $G$ is the foliation on $X'$ induced by $f'$, then $K_{G}=K_{X'/Y'}$. We label the maps as in the following diagram:
\[
\begin{tikzcd}
X'
    \arrow[r, "h"]
    \arrow[dr, "f'"']
    \arrow[rr, bend left=30, "\pi"]
& X_0
    \arrow[r, "\tau"]
    \arrow[d, "g"]
& X \arrow[d, "f"] \\
& Y' \arrow[r, "\sigma"]
& Y\rlap{$\ .$}
\end{tikzcd}
\]
Note that $X'$ is normal over every codimension one point of $Y$ where $f$ has generically reduced fiber. Thus there exists some effective Cartier divisor $H$ on $Y$, satisfying the condition (1) in the statement of the lemma, such that $(\sigma\circ g)^*\mathcal{O}_Y(-H)$ is contained in the conductor ideal of $X_0$. In particular, we have $h_*\mathcal{O}_{X'}(-f'^*\sigma^*H)\subseteq \mathcal{O}_{X_0}$; in other words, there is a natural inclusion
\begin{equation} \label{eq:vertical conductor}
    h_*\mathcal{O}_{X'} \hookrightarrow \mathcal{O}_{X_0}(g^*\sigma^*H) = \mathcal{O}_{X_0}(\tau^*f^*H).
\end{equation}
We shall prove that the statement of the lemma holds for this choice of $H$.

Since $f$ is equidimensional, we have $K_{G} = \pi^*K_F$ by \cite[Lemma 2.1]{Ou-nef-foliation}. Let $\Delta'=\pi^*\Delta$ (note that since $\pi$ is finite, pullback of Weil divisors is well-defined). Then $(X',\Delta')$ is log canonical over the generic point of $Y'$. By Lemma \ref{lem:relative mK weakly positive}, we know that 
\[
f'_*\cO_{X'}(m(K_{G}+\Delta')) = f'_*\cO_{X'}(m(K_{X'/Y'}+\Delta'))
\]
is weakly positive for any positive integer $m$ such that $m\Delta$ has integer coefficients (in particular, $m\Delta'$ has integer coefficients as well). But as $K_{G} = \pi^*K_F$ and $\Delta'=\pi^*\Delta$, this sheaf is isomorphic to
\[
f'_*\pi^{[*]}\cO_{X}(m(K_{F}+\Delta)).
\]
Let $U$ be the smooth locus of $X$, and let $U'$ be its preimage in $X'$. By abuse of notation we use the same letters to denote the corresponding maps from $U,U'$. Note that $\sigma$ is flat since it is a finite morphism of smooth varieties. Then we have
\begin{alignat*}{3}
f'_*\pi^{[*]}\cO_{X}(m(K_{F}+\Delta)) & = f'_*\pi^*\cO_{U}(m(K_{F}+\Delta)) & \quad\quad\quad & \mbox{(as $\pi$ is finite)} \\
& = g_*h_* h^*\tau^*\cO_{U}(m(K_{F}+\Delta)) & \quad\quad\quad & \mbox{($f'=g\circ h$, $\pi=\tau \circ h$)} \\
& = g_* \left(h_*\mathcal{O}_{U'} \otimes \tau^*\cO_{U}(m(K_{F}+\Delta))\right) & \quad\quad\quad & \mbox{(projection formula)} \\
& \subseteq g_* \tau^*\left(f^*\mathcal{O}_Y(H) \otimes \cO_{U}(m(K_{F}+\Delta))\right) & \quad\quad\quad & \mbox{(by \eqref{eq:vertical conductor})} \\
& = \sigma^*\left(f_*\cO_{X}(m(K_{F}+\Delta)) \otimes \mathcal{O}_{Y}(H)\right) & \quad\quad\quad & \mbox{(by flatness of $\sigma$)}. 
\end{alignat*}
Since $f'_*\pi^{[*]}\cO_{X}(m(K_{F}+\Delta))$ is weakly positive and the above inclusion is an isomorphism over the generic point of $Y'$, we see that $\sigma^*\left(f_*\cO_{X}(m(K_{F}+\Delta)) \otimes \mathcal{O}_{Y}(H)\right)$ is weakly positive as well. By \cite[Lemma 2.15(2)]{Viehweg-moduli}, we conclude that $f_*\cO_{X}(m(K_{F}+\Delta)) \otimes \mathcal{O}_{Y}(H)$ is weakly positive. This finishes the proof.
\end{proof}




As a warm-up to some of the argument that will appear in the proof of Theorem \ref{t:K-ss imply slope ss}, we also prove the following result which is of independent interest.

\begin{lem} \label{lem:push rel -K anti-pseff}
Let $f\colon X\to Y$ be a morphism of normal projective varieties with connected fibers. Assume that the general fibers of $f$ are Fano varieties with log canonical singularities. Let $F\subseteq T_X$ be the induced foliation. Then $(f_*\mathcal{O}_X(-mK_F))^*$ is pseudo-effective for sufficiently large and divisible integer $m$. 
\end{lem}

\begin{proof}
Fix a sufficiently large and divisible integer $m$. Then the restriction of $-mK_F$ to the generic fiber of $f$ is base-point free. Let $U\subseteq Y$ be the big open set over which $Y$ is smooth and $E:=f_*\mathcal{O}_X(-mK_F)$ is locally free. Then by adjunction, there is a natural map 
\begin{equation} \label{eq:-K_F adjunction map}
f^*E\to \mathcal{O}_X(-mK_F)
\end{equation}
which is surjective over the generic point of $Y$. Let $V=f^{-1}(U)$ and $G=E^*$. Let $U'=\mathbb{P}_U(G)$ and $V'=\mathbb{P}_V(f^*G)$. Note that $V'=V\times_U U'$. They fit into a commutative diagram 
\[
\begin{tikzcd}
\llap{$\mathbb{P}_V(f^*G) =: {}$}V'
    \arrow[r, "g"] \arrow[d, "\varphi"']
    & U'\rlap{${} := \mathbb{P}_U(G)$}
      \arrow[d, "\psi"] \\
\llap{$X \supseteq {}$}V
    \arrow[r, "f"]
    & U\rlap{${} \subseteq Y\,.$}
\end{tikzcd}
\]

Let $F'$ be the foliation on $V'$ induced by the map $g$. Since $\psi$ is smooth (it is a projective bundle), we have $F'=\varphi^*F$ and hence $K_{F'}=\varphi^*K_F$ (pullback of reflexive sheaves and Weil divisors along a smooth morphism is well-defined). From \eqref{eq:-K_F adjunction map} We have an induced map 
\[
\mathcal{O}_V \to f^*G\otimes \mathcal{O}_V(-mK_F),
\]
which corresponds to an element of 
\[
H^0(V, f^*G\otimes \mathcal{O}_V(-mK_F)) = H^0(V', \mathcal{O}_{V'}(1)\otimes \varphi^*\mathcal{O}_{V}(-mK_{F})) = H^0(V', g^*\mathcal{O}_{U'}(1)\otimes \mathcal{O}_{V'}(-mK_{F'})),
\]
and defines an effective divisor $D$ on $V'$ such that 
\begin{equation} \label{eq:K_F+D = pullback}
mK_{F'}+D\sim g^*\mathcal{O}_{U'}(1).
\end{equation}

Note that over the generic point of $Y$, the divisor $D$ is exactly the universal divisor of the linear system $|-mK_F|$. Since the generic fiber of $f$ is a Fano variety with log canonical singularities and $|-mK_F|$ is base-point free on the generic fiber of $f$, we know that the pair $(V',\frac{1}{m}D)$ is log canonical over the generic point of $U'$. As $mK_{F'}+D\sim_{U'} 0$, we deduce from Lemma \ref{lem:foliated pair pseff} that $mK_{F'}+D$ is pseudo-effective, hence so is $\mathcal{O}_{U'}(1)$ by \eqref{eq:K_F+D = pullback}. By Lemma \ref{lem:pseff on proj bundle}, this implies that $G$ is pseudo-effective as desired.
\end{proof}

\subsection{Slope comparison under pushforward}
We end this section with a general comparison result between the slope of a torsion free sheaf and its pushforward. This will be used in the proof of Theorem \ref{thm-HN filtration}. The statement is a generalization of \cite[Proposition 3.1]{Cao-nef-anticanonical-albanese} (see also \cite[Lemma 3.3]{CH-nef-anticanonical-decomp} and \cite[Lemma 3.6]{CCM-nef-anticanonical-klt}) in view of \cite{Ou-tangent-generic-nef}.

\begin{thm} \label{thm:compare pushforward slope}
Let $f\colon X\to Y$ be an equidimensional morphism of normal projective $\mathbb{Q}$-factorial varieties with connected fibers. Let $E$ be a torsion free coherent sheaf of rank $r>0$ on $X$, let $\beta$ be a movable curve class on $X$, and let $\alpha=f_*\beta$. Let $E'\subseteq f_*E$ be a subsheaf of rank $m>0$. Assume that the foliation $F\subseteq T_X$ induced by $f$ satisfies $\mu_{\min,\beta}(F)\ge 0$. Then we have
\[
\mu_{\alpha}(E') \le \mu_{\max,\beta}(E) - \left(1- \frac{\min\{r,m\}}{m}\right)\mu_{\min,\beta}(F).
\]
In particular, if $f_*E\neq 0$ then 
\[
\mu_{\max,\alpha}(f_*E) \le \mu_{\max,\beta}(E).
\] 
\end{thm}

The proof of this theorem is based on Viehweg's product trick (but in a different way from \cite{Cao-nef-anticanonical-albanese,CH-nef-anticanonical-decomp,CCM-nef-anticanonical-klt}). Before we give the proof, we need an auxiliary result. For any variety $X$, we denote by $X^m=X\times \dots\times X$ the $m$-time self product of $X$, with projections $p_i\colon X^m\to X$ ($i=1,\dots,m$). If $E$ is a torsion free coherent sheaf on $X$, we denote by $E^{\boxtimes m}$ the sheaf $p_1^*E\otimes \dots \otimes p_m^*E$ on $X^m$. For any subspace $V\subseteq H^0(X,E)$ of dimension $m$, let $s_V$ be a nonzero element of the $1$-dimensional subspace
\[
\wedge^m V \subseteq H^0(X,E)^{\otimes m} = H^0(X^m,E^{\boxtimes m}).
\]

\begin{lem} \label{lem:det multiplicity}
In the above notation, we have $\mult_\Delta (s_V)\ge m-r$ where $\Delta\subseteq X^m$ is the diagonal and $r=\mathrm{rank}(E)$.
\end{lem}

\begin{proof}
It is enough to check the statement on any dense open subset of $X$, hence after shrinking  we may assume that $X=\mathrm{Spec}(R)$ is affine and $E$ is free with basis $e_1,\dots,e_r$. For any element $f\in R$, let $f^{(j)}\in H^0(X^m,\mathcal{O}_{X^m})$ be the pullback of $f$ along the $j$-th projection $p_j\colon X^m\to X$. Let $u_1,\dots,u_m$ be a basis of $V$. Write $u_i=\sum_{k=1}^r f_{ik}e_k$. Then up to a nonzero scalar we have
\[
s_V=\sum_{\sigma\in S_m}\mathrm{sgn}(\sigma) u_{\sigma(1)}^{(1)}\otimes\cdots\otimes u_{\sigma(m)}^{(m)}.
\]
where $u_i^{(j)}=\sum_{i=1}^k f_{ik}^{(j)}e_k$. For any $k_1,\dots,k_m\in \{1,\dots,r\}$, the coefficient of $e_{k_1}\otimes \dots\otimes e_{k_m}$ in $s_V$ is then given by $\det(A)$ where
\[
A=\left(f_{i,k_j}^{(j)} \right)_{1\le i,j\le m},
\]
thus the statement reduces to showing that $\det(A)\in I^{m-r}$ where $I$ is the ideal defining the diagonal $\Delta$.

Note that $f^{(j)} - f^{(l)} \in I$ for every $f\in R$ and every $1\le j,l\le m$, thus if $k_j=k_l$ then the difference of the $j$-th and $l$-th columns of the matrix $A$ have all entries contained in $I$. Since there are at most $r$ possible values of $k_j$, after elementary column operations we may reduce $A$ to a matrix where at most $r$ columns are not in $I$. It follows that its determinant is in $I^{m-r}$.
\end{proof}

\begin{proof}[Proof of Theorem \ref{thm:compare pushforward slope}]
If $m=1$, then $E'$ is a line bundle and by the projection formula we have $\mu_{\alpha}(E')=\mu_{\beta}(f^*E')$. By adjunction, we have a nonzero map $f^*E'\to E$, thus we also get $\mu_{\beta}(f^*E')\le \mu_{\max,\beta}(E)$, hence the lemma holds in this case. For the rest of the proof, we assume that $m\ge 2$. We first prove the lemma when $f$ has reduced fibers over the codimension one points of $Y$. In this case $F=T_{X/Y}$. Since $f$ is equidimensional, we also know that there is a big open subset $U$ of $X$ where the map $f$ is smooth and $E$ is locally free. 

We shall use Viehweg's product trick. Let $\widetilde{X}$ be the the main component of $X\times_Y \cdots \times_Y X$ ($m$ times), with $r$ projections $p_i\colon \widetilde{X}\to X$ ($i=1,\dots,m$) and an induced morphism $g\colon \widetilde{X}\to Y$. Let $\widetilde{E}=\left(\otimes_{i=1}^m p_i^*E\right)^{**}$. Note that $\widetilde{U}:=U\times_Y \cdots \times_Y U$ is a smooth big open subset of $\widetilde{X}$, thus we may compute $g_*\widetilde{E}$ by restricting to $\widetilde{U}$. As $U\to Y$ is smooth (hence flat), K\"unneth formula (or flat base change and projection formula) gives $g_*(\widetilde{E}|_{\widetilde{U}}) \cong \left(f_*(E|_U)\right)^{\otimes m}$, hence 
\[
g_* \widetilde{E} \cong \left(f_*E \right)^{[\otimes] m}
\]
where $[\otimes]$ is the reflexive tensor product. 

Consider the rank $1$ subsheaf $(\wedge^m E')^{**} \subseteq (f_*E)^{[\otimes] m} = g_* \widetilde{E}$. By adjunction, this gives rise to a nonzero map
\begin{equation} \label{eq:det(E') to E}
g^{*}(\wedge^m E') \to \widetilde{E},    
\end{equation}
hence a nonzero section 
\[
s\in H^0(\widetilde{X},\widetilde{E}[\otimes] g^*(\wedge^m E')^*).
\]

Let $\Delta\subseteq \widetilde{X}$ be the diagonal $\{(x,\dots,x)\,|\,x\in X\}\subseteq X\times_Y \cdots \times_Y X$, let $I$ be the ideal sheaf of $\Delta$, and let $l:=\mult_\Delta(s)\ge 0$. Then on the big open set $\widetilde{U}$, the image of \eqref{eq:det(E') to E} is contained in $I^l\widetilde{E}$ but not in $I^{l+1}\widetilde{E}$. Thus after identifying identify $\Delta$ with $X$, we get a nonzero map
\[
f^*(\wedge^m E') = g^*(\wedge^m E')|_\Delta \to \widetilde{E}|_{\Delta} [\otimes] (I^l/I^{l+1}) \cong E^{\otimes m} [\otimes] (I^l/I^{l+1}).
\]
Note that
\[
(I^l/I^{l+1})|_U \cong \mathrm{Sym}^l(I/I^2)|_U \cong \mathrm{Sym}^l \left(\Omega_{U/Y}^{\oplus (m-1)}\right)
\]
as $f|_U\colon U\to Y$ is smooth. Hence as $U$ is a big open subset of $X$, what we get is a nonzero map
\[
f^{[*]}(\wedge^m E')\to E^{\otimes m} [\otimes] \mathrm{Sym}^{l} \left(\Omega_{X/Y}^{\oplus (m-1)}\right).
\]
It follows that
\[
m\cdot \mu_{\alpha}(E') = \mu_{\beta}(f^{[*]}(\wedge^m E')) \le m\cdot \mu_{\max,\beta}(E) + l\cdot \mu_{\max,\beta}(\Omega^{**}_{X/Y}). 
\]
By assumption, $\mu_{\max,\beta}(\Omega^{**}_{X/Y})=-\mu_{\min,\beta}(T_{X/Y})\le 0$. By Lemma \ref{lem:det multiplicity} (applied to the generic fiber of $f$), we also have $l\ge m-r$. Hence
\[
\mu_{\alpha}(E')\le \mu_{\max,\beta}(E) - \left(1- \frac{\min\{r,m\}}{m}\right)\mu_{\min,\beta}(F).
\]
This proves the result when $f$ has reduced fibers over the codimension one points of $Y$.

In general, by weak semistable reduction \cite{AK-semistable-reduction}, there exists a generically finite morphism $Y'\to Y$ from a smooth projective variety $Y'$ and a projective birational morphism $X'\to X\times_Y Y'$ such that $X'$ has quotient singularities and the induced morphism $X'\to Y'$ is equidimensional with reduced fibers over the codimension one points of $Y'$. Let $X_0$ be the main component of $X\times_Y Y'$. We denote the relevant morphisms as in the following commutative diagram 
\[
\begin{tikzcd}
X'
    \arrow[r, "h"]
    \arrow[dr, "f'"']
    \arrow[rr, bend left=30, "\pi"]
& X_0
    \arrow[r, "\tau"]
    \arrow[d, "g"]
& X \arrow[d, "f"] \\
& Y' \arrow[r, "\sigma"]
& Y\rlap{$\ .$}
\end{tikzcd}
\]

Let $\beta'=\pi^*\beta$ and $\alpha'=\sigma^*\alpha$. Then by Lemma \ref{lem:curve class diagram} we have $\alpha'=f'_*\beta'$. We first claim that $\mu_{\min,\beta'}(T_{X'/Y'})\ge 0$. To see this, let $V\subseteq Y'$ be the locus where $\sigma$ is quasi-finite and let $U\subseteq (f')^{-1}(V)$ be the locus where $\pi$ is quasi-finite. Then the induced birational map from $U$ to the normalization of $X\times_Y V$ is an open immersion. Note that $U$ surjects onto $V$ as $f$ and $f'$ are equidimensional. By construction we have a natural inclusion $T_{U/V}\hookrightarrow \pi^{[*]}F |_U$. Since $f$ is equidimensional, we also have $K_{U/V} = \pi^*K_F|_U$ by \cite[Lemma 2.1]{Ou-nef-foliation}. Thus $T_{U/V}\hookrightarrow \pi^{[*]}F|_U$ is an isomorphism. As $T_{X'/Y'}|_U = T_{U/V}$, we conclude from Corollary \ref{cor:max/min slope gen finite pullback} that 
\begin{equation} \label{eq:foliation slope after base change}
\mu_{\min,\beta'}(T_{X'/Y'}) = \mu_{\min,\beta'}(\pi^{[*]}F) = \deg(\pi)\cdot \mu_{\min,\beta}(F)\ge 0.    
\end{equation}
This proves the claim.  

Note that $\sigma^{[*]}E'$ is a subsheaf of $f'_*\pi^{[*]}E$. Since $f'$ has reduced fibers over the codimension one points of $Y'$, by the previous established case we know that 
\begin{equation} 
\mu_{\alpha'}(\sigma^{[*]}E')\le \mu_{\max,\beta'}(\pi^{[*]}E) - \left(1- \frac{\min\{r,m\}}{m}\right)\mu_{\min,\beta'}(T_{X'/Y'}).
\end{equation}
By the projection formula we have $\mu_{\alpha'}(\sigma^{[*]}E') = \deg(\sigma)\cdot \mu_\alpha(E')$. By Corollary \ref{cor:max/min slope gen finite pullback}, we also have $\mu_{\max,\beta'}(\pi^{[*]}E) = \deg(\pi)\cdot \mu_{\max,\beta}(E)$. Combined with \eqref{eq:foliation slope after base change}, the theorem follows as $\deg(\sigma)=\deg(\pi)$.
\end{proof}

\section{Invariants of HN filtrations on section rings}\label{s-proof}

Fix a klt Fano variety $X$.  As the first step towards the proof of Theorem \ref{t:K-ss imply slope ss}, we observe that, let $F\subseteq T_X$ be  the maximal destabilizing subsheaf when $T_X$ is unstable, or any subsheaf in the Jordan-H\"older filtration when $T_X$ is strictly semistable, then $F$ is a foliation, since the composite morphism (where $[\cdot,\cdot]$ is the Lie bracket)
\[
F[\otimes] F  \xrightarrow{ [\cdot,\cdot]}T_X\to T_X/F
\]
is a $\cO_X$-linear morphism of coherent sheaves, which has to be 0 since 
\[
\mu_{\min}(F[\otimes] F)=2\mu(F)>\mu(F)\ge \mu_{\max}(T_X/F)\, .
\]
By \cite[Corollary 31]{KST-foliation} (see also \cite{BM-foliation}), $F$ is algebraically integrable  on $X$. In other words, there exists a rational map $f\colon X\dashrightarrow Y$ to a smooth projective variety with connected general fibers such that 
\[
F=\ker (\mathrm{d}f\colon T_X\to f^*T_Y)
\]
on a (non-empty) open subset $U$ of $X$. The goal of this section is to define some filtrations that are naturally attached to such a rational map and study their log canonical slopes and $S$-invariants. These serve as the main ingredient in our proof of Theorem \ref{t:K-ss imply slope ss}.

\subsection{HN filtrations on section rings}\label{HN-filtration}

The constructions are closely related to the Harder-Narasimhan filtration of torsion free sheaves and the globally generated variant introduced in Section \ref{s:gHN}. It will be convenient to work in a slightly more general context than what's described at the beginning of this section. Throughout this subsection, we work in the following setup.

\begin{setup} \label{setup:HN}
Let $X$ be a normal projective variety of dimension $n$ (in particular, it is not necessary to assume that $X$ is a Fano variety), let $Y$ be a smooth projective variety of dimension $d\ge 1$, and let $f\colon X\dashrightarrow Y$ be a dominant rational map with connected general fibers. We assume that there exists some log resolution $\pi\colon X'\to X$ that resolves the indeterminacy of $f$ such that the induced morphism $g=\pi\circ f\colon X'\to Y$ is equidimensional (often this can be achieved by weak semistable reduction \cite{AK-semistable-reduction} after possibly blowing up $Y$). Let $L$ be a big line bundle on $X$, and let $\alpha\in N_1(Y)_\bR$ be a movable curve class on $Y$. Let $L'=\pi^*L$. 
\begin{equation} \label{eq:reso diagram}
\begin{tikzcd}
X' \arrow[r, "\pi"] \arrow[rd, "g"'] & X \arrow[d, "f", dashed] \\
 & Y
\end{tikzcd}
\end{equation}
For each $m\in\bN$, the sheaf 
\begin{equation} \label{e:E_m}
E_m = g_*\cO_{X'}(L')    
\end{equation}
is reflexive by Lemma \ref{lem:equidim pushforward reflexive}. The HN filtration $\cF_{\HN} $ and the globally generated HN filtration $\cF_{\mathrm{gHN}}$ of $E_m$ with respect to the curve class $\alpha$ induces two filtrations on the section ring of $L$. More concretely, first set 
\[
R:=R(X,L):=\bigoplus_{m\in\bN} R_m := \bigoplus_{m\in \bN} H^0(X,mL).
\]
Note that $H^0(Y,E_m) = H^0(X',mL') = H^0(X,mL)$. Set
\begin{equation} \label{e:HN on R(X,L)}
\cF_{\HN}^\lambda R_m = \cF_{\HN,\alpha}^\lambda R_m:=H^0(Y,\cF_{\HN,\alpha}^\lambda E_m)\subseteq H^0(Y,E_m) = R_m,
\end{equation}
and similarly
\begin{equation} \label{e:slope filt on R(X,L)}
\cF^\lambda_{\mathrm{gHN}} R_m = \cF_{\mathrm{gHN},\alpha}^\lambda R_m:=\cF_{\mathrm{gHN},\alpha}^\lambda H^0(Y,E_m)\subseteq H^0(Y,E_m) = R_m.
\end{equation}
\end{setup}

By Lemma \ref{lem:gHN bir pullback}, the globally generated HN filtration only depends on the birational equivalence class of $f$. In other words, it does not depend on the choice of $X'$, and if $h\colon Y'\to Y$ is a projective birational morphism and we replace by $Y$ (resp. $\alpha$) by $Y'$ (resp. $h^*\alpha$), then the filtration $\mathcal{F}_{\mathrm{gHN}}$ on $H^0(X,mL)$ remains the same. As such, for any big and nef $\mathbb{R}$-Cartier b-divisor $M$ over $Y$, we get a well-defined globally generated HN filtration $\mathcal{F}_{\mathrm{gHN},M}$ of $R$ defined with respect to the curve class $M^{d-1}$ on some birational model of $Y$.

\begin{lem}
Both $\cF_{\HN}$ and $\cF_{\mathrm{gHN}}$ are linearly bounded multiplicative filtrations of $R$. 
\end{lem}


\begin{proof}
The natural map $\cO_X(m_1 L)\otimes \cO_X(m_2 L)\to \cO_X((m_1+m_2)L)$ induces multiplication maps $E_{m_1}\otimes E_{m_2}\to E_{m_1+m_2}$, and multiplicativity of the HN filtration follows directly from Lemma \ref{l:HN multiplicative}. For the globally generated HN filtration, note that any $V_i:=\cF_{\mathrm{gHN}}^{\lambda_i} R_{m_i}\subseteq H^0(Y,E_{m_i})$ ($i=1,2$) globally generates a subsheaf $E'_i\subseteq E_{m_i}$ with $\mu_{\min}(E'_i)\ge \lambda_i$. Then the image $E'$ of  $E'_1\otimes E'_2$ in $E_{m_1+m_2}$ is globally generated by $V_1\cdot V_2 \subseteq R_{m_1+m_2}$. By \cite[Theorem 4.2]{GKP-movable-semistable}, we have
\[
\mu_{\min}(E')\ge \mu_{\min}(E'_1)+ \mu_{\min}(E'_2)\ge \lambda_1+\lambda_2.
\]
Thus $V_1\cdot V_2 \subseteq \cF_{\mathrm{gHN}}^{\lambda_1+\lambda_2} R_{m_1+m_2}$ by the definition of the globally generated HN filtration. 

We have seen that $\cF^0_{\mathrm{gHN}}R_m=\cF^0_{\rm HN}R_m=R_m$.
Next we show that the HN filtration is linearly bounded from above, hence so is the globally generated HN filtration by Lemma \ref{lem:slope filt in HN}. 

Replacing $X,L$ by $X',L'$ and further passing to a resolution of singularities if necessary, we may assume that $f\colon X\dashrightarrow Y$ is a morphism and $X$ is smooth. Fix a very ample line bundle $A$ on $X$. Let $m\in\bN$, let $\mu_m = \mu_{\max,\alpha}(E_m)$ and let $\cG_m = \cF_{\HN}^{\mu_m} E_m \subseteq E_m = f_*\cO_X(mL)$ be the maximal destabilizing subsheaf which is $\alpha$-semistable. Then we have a nonzero induced map 
\[
\varphi_m\colon f^{[*]}\cG_m\to \cO_X(mL)
\]
coming from the composition 
\[
f^*\cG_m\to f^*f_*\cO_X(mL)\to \cO_X(mL),
\]
where $f^{[*]}\cG:=(f^*\cG)^{**}$ is the reflexive pullback. Let $Z=A_1\cap \dots \cap A_{n-d}\subseteq X$ be a general complete intersection of members of $|A|$. Then $Z$ is smooth, $f_Z:=f|_Z\colon Z\to Y$ is generically finite, and the restriction of $\varphi_m$ to $Z$ gives a nonzero map 
\[
\varphi_{Z,m}\colon f_Z^{[*]}\cG_m\to \cO_Z(mL).
\]
Let $\alpha_Z = f_Z^*\alpha \in N_1(Z)_{\bR}$ which is a movable class (see the paragraph after Lemma \ref{lem:big mov pullback} for the definition of pulling back curve classes). Then $f_Z^{[*]}\cG_m$ is $\alpha_Z$-semistable by Lemma \ref{lem:generically finite pullback semistable}. Since $\varphi_{Z,m}\neq 0$, we see from \cite[Corollary 2.18]{GKP-movable-semistable} that 
\[
\mu_m\deg(f_Z) = \mu_{\alpha_Z}(f_Z^{[*]}\cG_m) \le \mu_{\alpha_Z}(\cO_Z(mL)) = m(\alpha\cdot f_*(L|_Z))\, ,
\]
where the first and the last equality is by the definition of $\alpha_Z$. Note that $\deg(f_Z) = (A^{n-d}\cdot f^{-1}(y))$ (where $y\in Y$ is a general closed point) and $(\alpha\cdot f_*(L|_Z)) = (\alpha\cdot f_*(A^{n-d}\cdot L))$ are both constants that only depend on $f\colon X\to Y$ and the line bundle $A$. It follows that there exists some constant $e_+>0$ such that $\mu_m\le me_+$ for all $m\in\bN$. In particular, $\cF_{\HN,\alpha}^\lambda R_m = 0$ for all $\lambda>me_+$ and hence $\cF_{\HN}$ is linearly bounded from above.
\end{proof} 

\begin{lem} \label{lem:gHN max slope}
Let $H$ be a big and nef $\mathbb{R}$-Cartier $\mathbb{R}$-divisor on $Y$. Then we have 
\[
\lambda_{\max}(\cF_{\mathrm{gHN}}) \ge \tau(L;H)\cdot (H\cdot \alpha),
\]
where
\[
\tau(L;H) = \sup\{t\ge 0\,|\, \pi^*L-t g^*H \text{ is pseudo-effective}\}.
\]
\end{lem}

\begin{proof}
By considering ample approximations of $H$ we may reduce to the case when $H$ is an ample $\mathbb{Q}$-Cartier $\mathbb{Q}$-divisor on $Y$. For any rational number $0\le c< \tau(L;H)$, the $\mathbb{Q}$-divisor $L'-c g^*H$ is big by definition. Then for sufficiently divisible $m\in\bN$, we have $H^0(X',mL'-mcg^*H)\neq 0$. By the projection formula, this gives $H^0(Y,E_m(-mcH))\neq 0$. The image of the evaluation map 
\[
H^0(Y,E_m(-mcH))\otimes \mathcal{O}_Y(mcH)\to E_m
\]
is then a nonzero globally generated subsheaf $E'_m\subseteq E_m$ with $\mu_{\min}(E'_m)\ge mc(\alpha\cdot H)$. Thus $\lambda_{\max}(E_m)\ge mc(\alpha\cdot H)$ by the definition of the globally generated HN filtration. Since this holds for any $c< \tau(L;H)$, the result then follows from \eqref{eq:limit measure max}.
\end{proof}

To prove Theorem \ref{t:K-ss imply slope ss}, the next step is to study the log canonical slope and $S$-invariant of the HN filtrations of section rings.

\subsection{$S$-invariant}

In this subsection, we establish a lower bound of the $S$-invariant of the HN filtration. Throughout this subsection, we continue to use the setup and notation from \ref{setup:HN}. 

\begin{thm} \label{thm:S estimate}
Assume that $\alpha = \langle M^{d-1} \rangle$ for some big movable $\bR$-divisor $M$ on $Y$. Then
\begin{equation} \label{eq:S lower bound}
S(\cF_{\HN})\ge S(\cF_{\mathrm{gHN}}) \ge \frac{d}{n} \frac{\vol_X(L) \cdot \vol_Y(M)}{\langle (\pi^*L)^{n-1}\rangle\cdot g^*M}. 
\end{equation}
\end{thm}

Note that by Theorem \ref{thm:(n-1)-th root of curve class}, every big movable curve class on $Y$ is of the form $\langle M^{d-1} \rangle$ for some big movable $\bR$-divisor $M$, thus Theorem \ref{thm:S estimate} provides a lower bound of the $S$-invariant of the HN filtration with respect to any big movable curve class. For the application to Theorem \ref{t:K-ss imply slope ss}, the most relevant special case is the following.

\begin{cor} \label{cor:S estimate for image of cpi curve class}
Assume that $L$ is big and nef and $\alpha = g_* \pi^*L^{n-1}$. Then $S(\cF_{\HN})\ge \frac{d}{n}(L^n)$.
\end{cor}

\begin{proof}
Since $L$ is big and nef, the complete intersection class $L^{n-1}$ is a big movable curve class. By Lemma \ref{lem:big mov pushforward}, $\alpha$ is also a big movable curve class. Hence by Theorem \ref{thm:(n-1)-th root of curve class}, there exists some big $\bR$-divisor $M$ on $Y$ such that $\alpha = \langle M^{d-1} \rangle$. By \cite[Theorem A and Theorem 3.1]{BFJ-vol-differentiable} (see also the displayed equations on \cite[page 283]{BFJ-vol-differentiable}), we have 
\[
\vol(M) = \langle M^{d} \rangle = M\cdot \langle M^{d-1}\rangle.
\]
On the other hand, the projection formula and the definition of positive intersection product gives
\[
(M\cdot g_* \pi^*L^{n-1}) = (g^*M \cdot \pi^*L^{n-1}) = g^*M \cdot \langle (\pi^*L)^{n-1}\rangle.
\]
Since $\langle M^{d-1} \rangle = \alpha = g_* \pi^*L^{n-1}$, combining the two equations above we get $S(\cF_{\HN})\ge \frac{d}{n}(L^n)$ by Theorem \ref{thm:S estimate}.
\end{proof}

For the proof of Theorem \ref{thm:S estimate}, the main step is to establish the following estimate.

\begin{lem} \label{lem:restricted vol lower bound}
Notation as in Setup \ref{setup:HN}. Let $H$ be an ample $\mathbb{Q}$-Cartier divisor on $Y$. Then we have
\begin{equation} \label{eq:restricted vol lower bound}
\frac{\langle (\pi^*L)^{n-1} \rangle\cdot g^*H}{\vol_X(L)\cdot (H^d)} \ge \frac{d}{n}\int_{x\in \mathbb{R}} \frac{\mathrm{d}\nu}{x}\, ,
\end{equation}
where $\nu$ is the limit measure of the globally generated HN filtration $\mathcal{F}_{\mathrm{gHN},H}$ of $R$. 
\end{lem}

\begin{proof}
Both sides of \eqref{eq:restricted vol lower bound} are homogeneous in $H$ of the same degree, thus after rescaling we may assume that $H$ is very ample. We may also identify $H$ with a general member of its corresponding linear system $|H|$. Let $D=g^{-1}(H)$. Let $E_m = g_*\cO_{X'}(mL')$ be as in \eqref{eq:reso diagram} and \eqref{e:E_m}, and let 
\[
W_m:=\mathrm{Im}(H^0(Y,E_m)\to H^0(H,E_m|_H)) \cong  \mathrm{Im}(H^0(X,mL)\to H^0(D,mL'|_D)). 
\]
Then by Theorem \ref{thm:LP-S via maximal gHN slope}, we have
\begin{equation} \label{eq:dim W_m}
\dim W_m \ge \sum_{x}\left(\frac{mx}{d\cdot (H^d)}+1\right)^{-1}\dim \gr_{\mathrm{gHN}}^{mx} R_m,
\end{equation}
or equivalently,
\[
\frac{\dim W_m}{m^{n-1}/(n-1)!} \ge \frac{\dim R_m}{m^n/(n-1)!}\cdot \sum_{x}\left(\frac{x}{d\cdot (H^d)}+\frac{1}{m}\right)^{-1} \frac{\dim \gr_{\mathrm{gHN}}^{mx} R_m}{\dim R_m}.
\]
Letting $m\to \infty$, we get
\[
\lim_{m\to\infty} \frac{\dim R_m}{m^n/(n-1)!} = \frac{\vol_X(L)}{n} \quad \mathrm{and} \quad \lim_{m\to\infty} \frac{\dim W_m}{m^{n-1}/(n-1)!} = \vol_{X|D}(L),
\]
where $\vol_{X|D}(L)$ denotes the restricted volume \cite{ELMNP-restricted-vol}. By \cite[Theorem B]{BFJ-vol-differentiable}, we also have 
\[
\vol_{X|D}(L) = \langle (\pi^*L)^{n-1} \rangle\cdot D = \langle (\pi^*L)^{n-1} \rangle\cdot g^*H.
\]
Finally, 
\[
\lim_{m\to\infty} \sum_{x}\left(\frac{x}{d\cdot (H^d)}+\frac{1}{m}\right)^{-1} \frac{\dim \gr_{\mathrm{gHN}}^{mx} R_m}{\dim R_m} = d\cdot (H^d) \int_{\mathbb{R}} \frac{\mathrm{d}\nu}{x} 
\]
by the definition of the limit measure $\nu$. Combining these equalities with \eqref{eq:dim W_m} gives \eqref{eq:restricted vol lower bound}.
\end{proof}

Later to get polystability, we also need to analyze the case when \eqref{eq:restricted vol lower bound} is almost an equality when $\nu$ is a Dirac measure concentrated on $\lambda_{\max}$.

\begin{lem} \label{lem:restricted vol lower bound almost equality}
Notation as in Setup \ref{setup:HN}. Let $H$ be an ample $\mathbb{Q}$-Cartier divisor on $Y$. Let $0<\varepsilon<1$ and $\lambda:=\frac{\lambda_{\max}(\mathcal{F}_{\mathrm{gHN},H})}{(H^d)}$. Assume that
\begin{equation} \label{eq:restricted vol lower bound almost equality}
(1-\varepsilon)\cdot \frac{\langle (\pi^*L)^{n-1} \rangle\cdot g^*H}{\vol_X(L)\cdot (H^d)} < \frac{d}{n\cdot \lambda_{\max}(\mathcal{F}_{\mathrm{gHN},H})} \, ,
\end{equation}
then for any $\delta\in (\varepsilon^{\frac{1}{2d}},1)$ such that $\lambda(1-\delta)\in \mathbb{Q}$, if we denote by $Q_m\subseteq R_m$ the linear series given by the image of the multiplication map
\[
H^0(X',mL'-m\lambda(1-\delta) g^*H)\otimes H^0(Y,m\lambda(1-\delta) H)\to H^0(X',mL') = R_m
\]
for sufficiently divisible $m\in \mathbb{N}$, then we have
\[
\vol(Q_\bullet) := \lim_{m\to\infty} \frac{\dim Q_m}{m^n/n!} \ge (1-\varepsilon^{\frac{1}{2d}})\cdot \vol_X(L) \, .
\]
\end{lem}

\begin{proof}
We continue to use the notation from the proof of Lemma \ref{lem:restricted vol lower bound}. Let $\lambda_m = \frac{\lambda_{\max}(E_m)}{(H^d)}$. Then $\lim_{m\to\infty}\frac{\lambda_m}{m}=\lambda$ by \eqref{eq:limit measure max}. By assumption, we have
\begin{equation} \label{eq:quantized almost equality}
(1-\varepsilon)\left(1+ \frac{\lambda_m}{d}\right)\dim W_m \le \dim R_m
\end{equation}
for $m\gg 0$, since \eqref{eq:restricted vol lower bound almost equality} is the $m\to \infty$ limit of this inequality by the proof of Lemma \ref{lem:restricted vol lower bound}. Observe that $m(1-\delta)\lambda < \lambda_m+1 - \varepsilon^{\frac{1}{2d}}(\lambda_m+d)$ when $m\gg 0$. By construction and the projection formula, under the identification $R_m=H^0(Y,E_m)$, the subspace $Q_m$ is also the image of 
\[
H^0(Y,E_m(-m\lambda(1-\delta)H))\otimes H^0(Y,m\lambda(1-\delta) H)\to H^0(Y,E_m),
\]
thus by \eqref{eq:quantized almost equality} and Proposition \ref{prop:hyperplane restriction almost equality gHN version}, we deduce that
\[
\dim Q_m \ge (1-\varepsilon^{\frac{1}{2d}}) \dim R_m
\]
for all sufficiently large and divisible integer $m$. Dividing both sides by $m^n/n!$ and letting $m\to \infty$ gives the desired result.
\end{proof}

\begin{proof}[Proof of Theorem \ref{thm:S estimate}]
The first inequality $S(\cF_{\HN})\ge S(\cF_{\mathrm{gHN}})$ follows directly from Lemma \ref{lem:slope filt in HN}, so we will only focus on the second inequality. 

By Fujita approximation, for any $\varepsilon>0$ we can find a birational morphism $\varphi\colon Y'\to Y$ with $Y'$ smooth and an ample $\bQ$-divisor $H$ on $Y'$ such that $\varphi^*M-H$ is pseudo-effective and 
\[
\vol_Y(M)-\varepsilon \le \vol_{Y'}(H) = (H^d)\le \vol_Y(M).
\]
By Lemma \ref{lem:gHN add psef class}, we have $\cF_{\mathrm{gHN},H}^\lambda R_m \subseteq \cF_{\mathrm{gHN},\varphi^*\alpha}^\lambda R_m$ for all $m\in\bN$ and $\lambda\in \bR$. In particular,
\begin{equation} \label{eq:S Fujita approx}
    S(\cF_{\mathrm{gHN},\alpha})\ge S(\cF_{\mathrm{gHN},H}).
\end{equation}
Possibly replacing $Y$ by $Y'$ and $X'$ by a further resolution, we may assume that $H$ is a $\mathbb{Q}$-divisor on $Y$ (this does not change the right hand side of \eqref{eq:S lower bound}, it also doesn't change $S(\mathcal{F}_{\mathrm{gHN}})$ by Lemma \ref{lem:gHN bir pullback}). Then since $\langle (\pi^*L)^{n-1} \rangle$ is a movable curve class by the definition of positive intersection product, we have 
\begin{equation} \label{eq:pos intersection Fujita approx}
\langle (\pi^*L)^{n-1}\rangle\cdot g^*M  \ge \langle (\pi^*L)^{n-1}\rangle\cdot g^*H.
\end{equation}
Let $\nu$ be the limit measure of the filtration $\mathcal{F}_{\mathrm{gHN},H}$ of $R$. Then by the definition of $S$-invariant, we have
\[
S(\cF_{\mathrm{gHN},H}) = \int_{\mathbb{R}} x\mathrm{d}\nu.
\]
On the other hand, by Lemma \ref{lem:restricted vol lower bound} we have
\[
\frac{\langle (\pi^*L)^{n-1}\rangle\cdot g^*H}{\vol_X(L)\cdot (H^d)} \ge \frac{d}{n}\int_{\mathbb{R}} \frac{\mathrm{d}\nu}{x}.
\]
Combined with \eqref{eq:S Fujita approx} and \eqref{eq:pos intersection Fujita approx}, we get
\begin{align*}
\frac{S(\cF_{\mathrm{gHN},\alpha}) \cdot (\langle (\pi^*L)^{n-1}\rangle\cdot g^*M)}{\vol_X(L)} & \ge \frac{d}{n}(H^d)\cdot \left(\int_{\mathbb{R}} x\mathrm{d}\nu\right) \left(\int_{\mathbb{R}} \frac{\mathrm{d}\nu}{x}\right) \\ 
& \ge \frac{d}{n}(H^d) \ge \frac{d}{n}\left(\vol_Y(M)-\varepsilon\right).
\end{align*}
Letting $\varepsilon\to 0$ we then get \eqref{eq:S lower bound}.
\end{proof}

Our next task is to analyze the equality case of Theorem \ref{thm:S estimate} when $L$ is big and nef. Before we get into the proof, we need an auxiliary lemma to turn the conditions in Lemma \ref{lem:restricted vol lower bound almost equality} into some more usable form.

\begin{lem} \label{lem:vol approx to nefness}
Let $g\colon X\to Y$ be an equidimensional surjective morphism of smooth projective varieties, let $L$ be a big and nef $\mathbb{R}$-Cartier $\mathbb{R}$-divisor on $X$, and let $M$ be a big and movable $\mathbb{R}$-Cartier $\mathbb{R}$-divisor on $Y$. Let $\mathbf{H}_i$ ($i=1,2,\dots$) be a Fujita approximation of $M$, and let $Q_{i,m}\subseteq H^0(X,mL)$ be the image of the multiplication map
\begin{equation} \label{eq:mult map}
H^0(X,mL-mg^*\mathbf{H}_i)\otimes H^0(Y,m\mathbf{H}_i)\to H^0(X,mL)
\end{equation}
for sufficiently divisible $m\in \mathbb{N}$. Assume that $\lim_{i\to \infty}\vol(Q_{i,\bullet}) = \vol(L)$. Then both $M$ and $L-g^*M$ are nef.
\end{lem}

Here we view $\mathbf{H}_i$ as a b-divisor and all $H^0$ refer to global sections of b-divisors.

\begin{proof}

Suppose that $M$ is not nef. Then by Lemma \ref{lem:exc coef in Fujita approx}, there exist some exceptional prime divisor $\Gamma$ over $Y$ and some rational number $\varepsilon>0$, such that for any Fujita approximation $\mathbf{H}_i$ ($i=1,2,\dots$) of $M$, if $P_i$ is the trace of $\mathbf{H}_i$ on $Y$, then $\mult_\Gamma (P_i - \mathbf{H}_i) > \varepsilon$ for all $i\gg 0$. By Lemma \ref{lem:compare negative part}, we get
\[
N_\sigma(L-g^*\mathbf{H}_i) \ge g^*(P_i - \mathbf{H}_i).
\]
Thus there exists some prime divisor $Q$ over $X$ (i.e. some component of $g^*\Gamma$) such that 
\[
\mult_Q N_\sigma(L-g^*\mathbf{H}_i) > \varepsilon
\]
for all $i\gg 0$. Replacing $X$ by a birational model, we may assume that $Q$ is a divisor on $X$. By \cite[III.1.14 Proposition]{Nak-Zar-decomp}, this implies that $\mult_Q D > m\varepsilon$ for any $D\in |m(L-g^*\mathbf{H}_i)|$. Hence $Q_{i,m}$ is contained in the subspace $H^0(X,m(L-\varepsilon Q))$ of $H^0(X,mL)$ by construction \eqref{eq:mult map}. It follows that 
\[
\vol(L-\varepsilon Q) \ge \lim_{i\to \infty}\vol(Q_{i,\bullet}) = \vol(L).
\]
But this contradicts Lemma \ref{lem:vol drop if subtract pseff} since $L$ is big and nef. This proves that $M$ is nef. 

Suppose that $L-g^*M$ is not nef. Then by Lemma \ref{lem:negative part non-nef div} we have $N_\sigma(L-g^*M)\neq 0$ after possibly replacing $X$ and $Y$ by birational models. Let $P_i$ be the trace of $\mathbf{H}_i$ on $Y$. Since $g$ is equidimensional, the trace of $g^*\mathbf{H}_i$ on $X$ is $g^*P_i$. Since $\lim_{i\to \infty} P_i = M$ by Lemma \ref{lem:limit of Fujita approx in big cone}, we deduce from \cite[III.1.7 Lemma (1)]{Nak-Zar-decomp} that there exist some prime divisor $Q$ on $X$ and some $\varepsilon>0$ such that $\mult_Q N_\sigma(L-g^*P_i)>\varepsilon$ for all $i\gg 0$. Note that 
\[
H^0(X,mL-mg^*\mathbf{H}_i) = H^0(X,mL-mg^*P_i),
\]
thus as in the previous part of the proof, we see that $Q_{i,m}$ is contained in the subspace $H^0(X,m(L-\varepsilon Q))$ of $H^0(X,mL)$ and we get a same contradiction to Lemma \ref{lem:vol drop if subtract pseff}. This finishes the proof.
\end{proof}

\begin{thm} \label{thm:S estimate equality}
Setup as in \ref{setup:HN} and assume that $L$ is big and nef. Let $\alpha = \langle M^{d-1} \rangle$ for some big and movable $\bR$-divisor $M$ on $Y$. Suppose that
\begin{equation} \label{eq:S equality}
S(\mathcal{F}_{\mathrm{gHN}}) = \frac{d}{n} \frac{\vol_X(L) \cdot \vol_Y(M)}{\langle (\pi^*L)^{n-1}\rangle\cdot g^*M}.
\end{equation}
Let $\tau=\sup\{t\ge 0\,|\, \pi^*L-t g^*M \text{ is pseudo-effective}\}$. Then the following holds.
\begin{enumerate}
    \item $M$ and $\pi^*L-\tau g^*M$ are nef,
    \item $g^*M$ is numerically trivial over $X$,
    \item the limit measure of $\mathcal{F}_{\mathrm{gHN}}$ is a Dirac measure supported at $\tau\cdot (M^d)$, and 
    \item $(\pi^*L-\tau g^*M)^{n-d}\cdot (g^*M)^d\neq 0$ and $(\pi^*L-\tau g^*M)^{n-d+1}=0$.
\end{enumerate}
\end{thm}

\begin{proof}
We start with some preparations. Let $\mathbf{H}_i$ ($i=1,2,\ldots$) be a Fujita approximation of $M$ such that $\mathbf{H}_{i+1}-\mathbf{H}_i$ is pseudo-effective for all $i$. Then
\begin{equation} \label{eq:vol H_i converge to vol M}
\lim_{i\to\infty} \vol_Y(H_i) = \vol_Y(M).
\end{equation}
Let $\nu_i$ be the limit measure of the filtration $\cF_{\mathrm{gHN},\mathbf{H}_i}$ of $R$ and let $\mu_i:=\lambda_{\max}(\cF_{\mathrm{gHN},\mathbf{H}_i})$ and $\lambda_i:=\frac{\mu_i}{\vol_Y(H_i)}$. By Lemma \ref{lem:gHN add psef class}, we know that
\[
0\le \lambda_{\max}(\cF_{\mathrm{gHN},\mathbf{H}_i})\le \lambda_{\max}(\cF_{\mathrm{gHN},\mathbf{H}_{i+1}})\le \lambda_{\max}(\cF_{\mathrm{gHN},\alpha})
\]
for all $i$, thus by Lemma \ref{lem:limit of limit measure}, the measures $\nu_i$ converge weakly to a probability measure $\nu$ on $\bR$ as $i\to \infty$, and
\begin{equation} \label{eq:S inequality to be equality} 
S(\mathcal{F}_{\mathrm{gHN},\alpha})\ge \int_{x\in \mathbb{R}} x\mathrm{d}\nu,    
\end{equation}
with equality if and only if $\nu$ equals the limit measure of $\mathcal{F}_{\mathrm{gHN},\alpha}$. Taking $H=H_i$ in \eqref{eq:restricted vol lower bound} and letting $i\to \infty$ gives
\begin{equation} \label{eq:pos intersection to be equality}
\frac{(\pi^*L)^{n-1} \cdot g^*M}{\vol_X(L)\cdot \vol_Y(M)} \ge \frac{d}{n}\int_{x\in \mathbb{R}} \frac{\mathrm{d}\nu}{x}    
\end{equation}
by \eqref{eq:pos intersection Fujita approx} and \eqref{eq:vol H_i converge to vol M}. Since \eqref{eq:S equality} is an equality, from the proof of Theorem \ref{thm:S estimate} we see that both \eqref{eq:S inequality to be equality} and \eqref{eq:pos intersection to be equality} are equalities, thus $\nu$ equals the limit measure of $\mathcal{F}_{\mathrm{gHN}}$, and we also have 
\[
\int_{x\in \mathbb{R}} x\mathrm{d}\nu \cdot \int_{x\in \mathbb{R}} \frac{\mathrm{d}\nu}{x} = 1.
\]
The latter forces $\nu=\delta_\mu$ to be a Dirac measure supported at some $\mu\in \bR$. Thus $S(\mathcal{F}_{\mathrm{gHN}})=\mu$ and
\begin{equation} \label{eq:pos intersection precise value}
\frac{(\pi^*L)^{n-1} \cdot g^*M}{\vol_X(L)\cdot \vol_Y(M)} = \frac{d}{n\mu}.
\end{equation}
Let
\[
\lambda := \frac{\mu}{\vol_Y(M)}.
\]
We first prove that $M$ and $\pi^*L-\lambda g^*M$ are nef.

By Lemma \ref{lem:limit of limit measure} and \eqref{eq:vol H_i converge to vol M}, we have $\lim_{i\to \infty} \mu_i = \mu>0$ and  $\lim_{i\to \infty} \lambda_i = \lambda>0$. As $\nu_i$ weakly converges to $\nu$, by \eqref{eq:pos intersection Fujita approx}, \eqref{eq:vol H_i converge to vol M} and \eqref{eq:pos intersection precise value} we see that for any $i\gg 0$ there exists some $0<\varepsilon_i<1$, $\lim_{i\to\infty} \varepsilon_i = 0$, such that
\begin{equation}
(1-\varepsilon_i)\cdot \frac{\langle (\pi^*L)^{n-1} \rangle\cdot g^*H_i}{\vol_X(L)\cdot (H_i^d)} < \frac{d}{\mu_i n}.
\end{equation}
By Lemma \ref{lem:restricted vol lower bound almost equality}, we deduce that for any $\delta_i\in (\varepsilon_i^{\frac{1}{2d}},1)$ such that $\lambda_i(1-\delta_i)\in \mathbb{Q}$, if we denote by $Q_{i,m}\subseteq R_m$ the linear series given by the image of
\[
H^0(X,mL-m\lambda_i(1-\delta_i) g^*\mathbf{H}_i)\otimes H^0(Y,m\lambda_i(1-\delta_i) \mathbf{H}_i)\to H^0(X,mL)
\]
for sufficiently divisible $m\in \mathbb{N}$, then we have
\[
\vol(Q_{i,\bullet}) \ge (1-\varepsilon_i^{\frac{1}{2d}})\cdot \vol_X(L).
\]    
In particular, 
\begin{equation} \label{eq:vol(Q) converge to vol(L)}
\lim_{i\to \infty} \vol(Q_{i,\bullet}) = \vol_X(L).
\end{equation}
We can choose small enough $\delta_i$ such that $\lambda_i (1-\delta_i)\mathbf{H}_i$ ($i=1,2,\dots$) is a Fujita approximation of $\lambda M$. Then \eqref{eq:vol(Q) converge to vol(L)} and Lemma \ref{lem:vol approx to nefness} implies that both $M$ and $\pi^*L-\lambda g^*M$ are nef.

\medskip

Next we show that $\lambda = \tau$, which gives (1) and (3) simultaneously. To see this, observe that since $M$ is nef and $\nu$ equals the limit measure of $\mathcal{F}_{\mathrm{gHN},\alpha}$, we have 
\[
\lambda = \frac{\mu}{\vol(M)} = \frac{\lambda_{\max}(\mathcal{F}_{\mathrm{gHN},\alpha})}{(M^d)}\,.
\]
By Lemma \ref{lem:gHN max slope}, we also have 
\[
\lambda_{\max}(\mathcal{F}_{\mathrm{gHN},\alpha})\ge \tau\cdot (M\cdot \alpha) = \tau\cdot (M^d),
\]
thus $\lambda\ge \tau$. On the other hand, since $\pi^*L-\lambda g^*M$ is nef (hence pseudo-effective), we also get $\tau\ge \lambda$ by our choice of $\tau$. This proves $\lambda = \tau$ and hence (1) and (3). By (1), both $g^*M$ and $-g^*M$ are nef over $X$, hence they are numerically trivial over $X$, and (2) follows.

We next prove (4). Replacing $M$ by $\tau M$, we shall assume that $\tau =1$. Then $\lambda=1$ and hence $\mu=(M^d)$. Let $P=\pi^*L-g^*M$. By \eqref{eq:pos intersection precise value}, we get 
\[
(L^n) = \frac{n}{d}(\pi^*L^{n-1}\cdot g^*M).
\]
But as $M^{d+1}=0$ we also have
\[
(L^n) = (P+g^*M)^n = \sum_{i=0}^d \binom{n}{i} P^{n-i} \cdot (g^*M)^i
\]
and
\begin{align*}
\frac{n}{d}(\pi^*L^{n-1}\cdot g^*M) = (P+g^*M)^{n-1}\cdot g^*M & = \frac{n}{d} \sum_{i=1}^{d} \binom{n-1}{i-1} P^{n-i} \cdot (g^*M)^i \\ 
& = \sum_{i=0}^{d} \frac{i}{d}\binom{n}{i} P^{n-i} \cdot (g^*M)^i.
\end{align*}
Since $P$ and $M$ are nef by (1), we know that $P^{n-i} \cdot (g^*M)^i\ge 0$ for all $i$, thus combining the three equalities above gives $P^{n-i}\cdot (g^*M)^i=0$ for all $0\le i<d$. It follows that 
\[
P^{n-d+1}\cdot (\pi^*L)^{d-1} = P^{n-d+1}\cdot (P+g^*M)^{d-1} = 0.
\]
Since $P$ is nef and $L$ is big, this gives $P^{n-d+1}=0$. Finally, we have
\[
L^n = (P+g^*M)^d = \sum_{i=0}^n \binom{n}{i} P^{n-i}\cdot (g^*M)^i.
\]
As $M^{d+1}=0$ and $P^{n-d+1}=0$, every term above with $i\neq d$ vanishes. Hence $\binom{n}{d} P^{n-d}\cdot (g^*M)^d = (L^n) \neq 0$ and  (4) follows. The proof is now complete.
\end{proof}

\begin{cor} \label{cor:S equality Fano type}
Setup as in \ref{setup:HN} and assume that $L$ is big and nef. Assume that $X$ is a variety of Fano type. Let $\alpha = \langle M^{d-1} \rangle$ for some big and movable $\bR$-divisor $M$ on $Y$. Suppose that
\begin{equation} \label{eq:S equality Fano type}
S(\mathcal{F}_{\mathrm{gHN}}) = \frac{d}{n} \frac{\vol_X(L) \cdot \vol_Y(M)}{\langle (\pi^*L)^{n-1}\rangle\cdot g^*M}.
\end{equation} 
Let $\tau:=\sup\{t\ge 0\,|\, \pi^*L-t g^*M \text{ is pseudo-effective}\}$. Then there exist a commutative diagram 
\[
\begin{tikzcd}
 & X \arrow[dl, "f"', dashed] \arrow[d,"p"] \arrow[r, "q"] & Z\\
 Y \arrow[r, "\pi_0"] & Y_0 & 
\end{tikzcd}
\]
and some ample $\mathbb{Q}$-Cartier $\mathbb{Q}$-divisors $L_1$ (resp. $L_2$) on $Y_0$ (resp. $Z$) such that
\begin{enumerate}
    \item $\pi_0$ is a birational morphism,
    \item $\tau M = \pi_0^*L_1$, $L=p^*L_1+q^*L_2$, 
    \item $\dim Z = n-d$, and
    \item the induced morphism $\varphi\colon X\to Y\times Z$ is generically finite and surjective.
\end{enumerate}

\end{cor}

\begin{proof}

Since rescaling $M$ preserves \eqref{eq:S equality Fano type}, we shall replace $M$ by $\tau M$ and assume that $\tau =1$. By Theorem \ref{thm:S estimate equality}(2), we know that $g^*M$ is numerically trivial over $X$. Since $X$ is of Fano type and in particular has rational singularities, this implies that $g^*M \sim_\bR \pi^*M_0$ for some $\mathbb{R}$-Cartier $\mathbb{R}$-divisor $M_0$ on $X$. By Theorem \ref{eq:S equality}, both $M_0$ and $L-M_0$ are nef. Since $X$ is of Fano type, by \cite[Corollary 1.3.1]{BCHM} there exist morphisms $p\colon X\to Y_0$, $q\colon X\to Z$ and ample $\mathbb{R}$-Cartier $\mathbb{R}$-divisors $L_1$ (resp. $L_2$) on $Y_0$ (resp. $Z$) such that
\[
M_0\sim_\mathbb{R} p^*L_1,\qquad \mathrm{and}\qquad L-M_0\sim_\mathbb{R} q^*L_2.
\]
In particular, $Y_0$ is the ample model of $g^*M \sim_\bR \pi^*M_0$, and the induced morphism $X'\to Y_0$ factors through $Y$. Let $\pi_0\colon Y\to Y_0$ be the induced morphism. Note that  $\pi_0$ is birational since $M$ is big; in particular, $\dim Y_0=d$. By Theorem \ref{thm:S estimate equality}(4), we see that $L_2^{n-d}\neq 0$ and $L_2^{n-d+1}=0$. Since $L_2$ is ample on $Z$, we deduce that $\dim Z=n-d$. The big line bundle $L$ is now a pullback from $Y_0\times Z$, thus the morphism $\varphi\colon X\to Y_0\times Z$ is generically finite; it is surjective as $\dim Y_0+\dim Z = d + (n-d) = n = \dim X$. 

By construction, $L\sim_\mathbb{R} p^*L_1+q^*L_2$. As $H^1(X,\mathcal{O}_X)=0$, we have $H^1(Y,\mathcal{O}_Y)=H^1(Z,\mathcal{O}_Z)=0$ and $\mathrm{Pic}^0(Y)=\mathrm{Pic}^0(Z)=0$. Since $L$ is Cartier, and $p^*\Pic(Y)\cap q^*\Pic(Z) = 0$, we deduce that $L_1$ and $L_2$ are both $\mathbb{R}$-linearly equivalent to some $\mathbb{Q}$-divisors.
\end{proof}

\begin{cor} \label{cor:S equality klt Fano}
Setup as in \ref{setup:HN}. Assume that $X$ is a klt Fano variety, $L=-rK_X$ for some integer $r$, and $\alpha = g_*\pi^*(-K_X)^{n-1}$. Then $S(\cF_\HN)\ge \frac{dr}{n}(-K_X)^n$. If equality holds, then up to replacing $Y$ by a birational model, there exists a finite surjective morphism $X\to Y\times Z$ such that $f$ is the induced projection $X\to Y$, and some ample $\mathbb{Q}$-Cartier $\mathbb{Q}$-divisors $L_1$ (resp. $L_2$) on $Y$ (resp. $Z$) such that 
\[
-K_X=f^*L_1+h^*L_2 
\]
where $h\colon X\to Z$ is the second projection. Moreover, in this case we have $\mu(\cF_\HN)=S(\mu_\HN)$.
\end{cor}

\begin{proof}
Let $\alpha_1 = g_*\pi^*L^{n-1} = r^{n-1}\alpha$. Then by Corollary \ref{cor:S estimate for image of cpi curve class} we have $S(\cF_{\HN,\alpha_1})\ge \frac{d}{n}(L^n) = \frac{dr^n}{n}(-K_X)^n$. Since the $S$-invariant is homogeneous of degree $1$ in the curve class, we get
\[
S(\cF_{\HN,\alpha}) = \frac{1}{r^{n-1}} S(\cF_{\HN,\alpha_1})\ge \frac{dr}{n}(-K_X)^n.
\]
If equality holds, write $\alpha = \langle M^{d-1}\rangle$ for some big movable $\bR$-divisor $M$ on $Y$ by Theorem \ref{thm:(n-1)-th root of curve class}. From the proof of Corollary \ref{cor:S estimate for image of cpi curve class}, we see that both equalities hold in \eqref{eq:S lower bound}. The first equality implies that $\cF_\HN$ has the same limit measure as $\cF_{\mathrm{gHN}}$. Thus the second part follows from Corollary \ref{cor:S equality Fano type} and Theorem \ref{thm:S estimate equality}(3).
\end{proof}

\subsection{Log canonical slope}

In this subsection we give an upper bound of the log canonical slope of the HN filtration on section rings. We continue to use the setup and notation from \ref{setup:HN}.

\begin{thm} \label{thm:lc slope}
Assume that $X$ is a $\bQ$-factorial klt weak Fano variety, $L=-rK_X$ for some positive integer $r$, and that $\alpha=g_*\pi^*\beta$ for some movable curve class $\beta$ on $X$. Let $F\subseteq T_X$ be the foliation induced by $f$. Assume that $\mu_{\min,\beta}(F)\ge 0$. Then
\[
\mu(\cF_{\mathrm{HN},\alpha})\le r(K_F-K_X)\cdot \beta.
\]
\end{thm}

Before we prove this theorem,  we need a technical generalization of Lemma \ref{lem:push rel -K anti-pseff}.

\begin{lem} \label{lem:bound lc slope by slope of pushforward}
Notation as in Setup \ref{setup:HN}. Assume that $X$ is a $\bQ$-factorial weak Fano variety. Then there exists some effective Cartier divisor $H$ on $Y$ such that for any positive integer $m$ with $L=-mK_X$ being Cartier, and any $\lambda\in \mathbb{R}$ with some $0\neq s\in \mathcal{F}_{\HN,\alpha}^{\lambda} H^0(X,L)$ satisfying the pair $(X,\frac{1}{m}\{s=0\})$ is log canonical, there exists $\pi$-exceptional divisor $\Gamma$ on $X'$ such that
\[
\mu_{\min,\alpha}(M)\ge \lambda - (H\cdot \alpha)
\]
where $M=g_*\cO_{X'}(m(K_{F'}-K_{X'})+\Gamma)$ and $F'\subseteq T_{X'}$ is the foliation induced by $g$.
\end{lem}

\begin{proof}
We follow the same idea as in the proof of Lemma \ref{lem:push rel -K anti-pseff}. Write $\pi^*K_X=K_{X'}+\Delta'$, then $(X',\Delta'+\frac{1}{m}\pi^*\{s=0\})$ is sub-log canonical by assumption. Let $\mathcal{F}=\mathcal{F}_{\mathrm{HN},\alpha}$, $L'=\pi^*L$, $E=g_*\mathcal{O}_{X'}(L')$ and $L'_\eta=L'|_{g^{-1}(\eta)}$, where $\eta$ is the generic point of $Y$. The stalk of $\mathcal{F}^{\lambda} E$ at $\eta$ can be identified with a sub linear system $\Lambda$ of $|L'_\eta|$, and after replacing $X'$ by a birational modification if necessary, we may assume that a general member of $\Lambda$ has simple normal crossing support. Write 
\begin{equation} \label{eq:exceptional+non-exceptional}
|\Lambda| = \Lambda_0 + |\Lambda_1|    
\end{equation}
where $\Lambda_0$ is the $\pi$-exceptional fixed part of $\Lambda$. By taking their closure on $X'$, we shall also view members of $\Lambda_0$ and $\Lambda_1$ as divisors on $X'$ in what follows. Let $\Delta$ be the sum of the $\pi$-exceptional divisors and let $W=g^{-1}(\eta)$ be the generic fiber of $g$.
\begin{claim*}
If $D'$ is a general member of $|\Lambda_1|$, then the pair $(X',\Delta+\frac{1}{m}D')$ is log canonical over the generic point of $Y$, and $\kappa(W,(K_{X'}+\Delta+\frac{1}{m}D')|_W)\ge 0$.
\end{claim*}

To see this, we note that the pair $(X',\Delta+\frac{1}{m}D')$ has SNC support over the generic point of $Y$, thus for the first assertion, it suffices to show that the coefficient of any horizontal divisor $Q$ is at most $1$. This is clear if $Q$ is $\pi$-exceptional, since $\Delta$ has coefficient $1$ and $D'$ does not contain any $\pi$-exceptional divisors in its support. If $Q$ is not $\pi$-exceptional, then since $(X',\Delta'+\frac{1}{m}\pi^*\{s=0\})$ is sub log canonical and $\pi^*\{s=0\}|_W \in |\Lambda|$, we see that $\mult_Q(D') \le \mult_Q(s) \le m$, thus $Q$ also has coefficient at most $1$ in $\Delta+\frac{1}{m}D'$ as desired. Next, write 
\[
\pi^*\{s=0\} = D'_0+D'_1
\]
on $X'$, where $D'_0$ is the $\pi$-exceptional part. Then $\Lambda_0\le D'_0|_W$ and $(D'-D'_1)|_W\sim D'_0|_W-\Lambda_0\ge 0$. Thus for the second assertion of the claim, it suffices to show that $\kappa(W,(K_{X'}+\Delta+\frac{1}{m}D'_1)|_W)\ge 0$. Now since $(X',\Delta'+\frac{1}{m}\pi^*\{s=0\})$ is sub log canonical and $K_{X'}+\Delta'+\frac{1}{m}\pi^*\{s=0\}\sim_\bQ 0$, we have
\[
K_{X'}+\Delta + \frac{1}{m}D'_1 \ge K_{X'}+\Delta'+\frac{1}{m}\pi^*\{s=0\} \sim_\bQ 0.
\]
In particular, $\kappa(W,(K_{X'}+\Delta+\frac{1}{m}D'_1)|_W)\ge 0$. This proves the claim.

\medskip

Let $G=(\mathcal{F}^{\lambda} E)^*$. Let $U\subseteq Y$ be the big open set where $G$ is locally free and let $V=g^{-1}(U)\subseteq X'$. By adjunction we have a nonzero map 
\[
g^*(\mathcal{F}^{\lambda} E)\to \mathcal{O}_{X'}(L'),
\]
which induces a nonzero map 
\begin{equation} \label{eq:universal linear system}
\mathcal{O}_V\to g^*G|_V \otimes \mathcal{O}_V(L').
\end{equation}
Let $U'=\mathbb{P}_U(G)$, $V'=\mathbb{P}_V(g^*G)$ and $\Xi=c_1(\mathcal{O}_{U'}(1))$. Then we have a commutative diagram 
\begin{equation} \label{eq:universal linear system diagram}
\begin{tikzcd}
V' \arrow[r, "h"] \arrow[d, "\varphi"']
    & U'\arrow[d, "\psi"] \\
\llap{$X' \supseteq {}$}V
    \arrow[r, "g"]
    & U\rlap{${} \subseteq Y$}
\end{tikzcd}
\end{equation}
and $V'=V\times_U U'$. The map \eqref{eq:universal linear system} corresponds to an element of 
\[
H^0(V, g^*G\otimes \mathcal{O}_V(L')) = H^0(V', h^*\mathcal{O}_{U'}(1)\otimes \varphi^*\mathcal{O}_{V'}(L')),
\]
and defines an effective divisor $D$ on $V'$ such that 
\begin{equation} \label{eq:universal linear system divisor}
\varphi^*\pi^*(mK_X)+D\sim - \varphi^*L'+D\sim h^*\Xi.
\end{equation}
By construction, over the generic point of $Y$, we have that $D$ is the universal divisor of the linear system $\Lambda$. Thus we have $D=\varphi^*\Lambda_0+D_1$ where $\Lambda_0$ is as in \eqref{eq:exceptional+non-exceptional} and $D_1$ is the universal divisor of the linear system $\Lambda_1$. By the previous claim, we know that $(V',\varphi^*\Delta+\frac{1}{m}D_1)$ is log canonical over the generic point of $U'$, and 
\begin{equation} \label{eq:kappa>=0}
\kappa\left(W',\left(K_{V'}+\varphi^*\Delta+\frac{1}{m}D_1\right)\left|_{W'}\right.\right)\ge 0,
\end{equation}
where $W'$ is the generic fiber of $h$.   

We prove that the lemma holds for the $\pi$-exceptional divisor 
\begin{equation} \label{eq:exceptional term}
\Gamma:=m(K_{X'}+\Delta-\pi^*K_X) - \Lambda_0.
\end{equation}
Let $\widetilde{F}\subseteq T_{V'}$ be the foliation induced by $h$. Since $\psi$ is smooth and \eqref{eq:universal linear system diagram} is a fiber product, we have $K_{\widetilde{F}} = \varphi^* K_{F'}$. Combined with \eqref{eq:universal linear system divisor}, we get
\begin{align*}
m\left(K_{\widetilde{F}}+\varphi^*\Delta\right)+D_1 & \sim \varphi^*\left(m(K_{F'}+\Delta)-\Lambda_0\right)+D \\
&\sim \varphi^*\left(m(K_{F'}+\Delta-\pi^*K_X)-\Lambda_0\right)+h^*\Xi \\ 
&\sim \varphi^*\left(m(K_{F'}-K_{X'})+\Gamma\right)+h^*\Xi.
\end{align*}
Let $M = g_*\mathcal{O}_{X'}(m(K_{F'}-K_{X'})+\Gamma)$. Then as $\psi$ is flat, we get
\begin{align*}
h_*\mathcal{O}_{V'}\left(m(K_{\widetilde{F}}+\varphi^*\Delta)+D_1\right) & \cong h_*\mathcal{O}_{V'}\left( \varphi^*\left(m(K_{F'}-K_{X'})+\Gamma\right)+h^*\Xi \right) \\
& \cong \psi^*M \otimes \mathcal{O}_{U'}(1)
\end{align*}
by the projection formula and flat base change. 

By Lemma \ref{lem:foliated pushforward weakly positive}, there exists some effective Cartier divisor $H'$ on $U'$, independent of $\lambda$ and $m$, such that $h$ has generically non-reduced fibers over every generic point of $H'$, and 
\[
h_*\mathcal{O}_{V'}(m(K_{\widetilde{F}}+\varphi^*\Delta)+D_1)\otimes \mathcal{O}_{U'}(H')
\]
is weakly positive for all $m$. Since $h$ is the base change of $g$ by the smooth morphism $\psi$, the first condition on $H'$ implies that $H'\le \psi^*H$ for some effective Cartier divisor $H$ on $Y$ that is also independent of $\lambda$ and $m$. The second condition on $H'$ then implies that
\[
\psi^*(M\otimes \mathcal{O}_Y(H)) \otimes \mathcal{O}_{U'}(1)
\] 
is weakly positive. Recall that $U'=\mathbb{P}_U(G)$. By Lemma \ref{lem:slope estimate from positivity on Proj}, this gives 
\begin{equation}
\mu_{\min}(M\otimes \mathcal{O}_Y(H)) + \mu_{\max}(G) \ge 0.
\end{equation}
By construction we have $\mu_{\max}(G) = -\mu_{\min}(\mathcal{F}_{\mathrm{HN},\alpha}^{\lambda} E) = -\lambda$. Therefore,
\begin{equation}
\mu_{\min,\alpha}(M) \ge \lambda - (H\cdot \alpha).
\end{equation}
as desired.
\end{proof}

\begin{proof}[Proof of Theorem \ref{thm:lc slope}]
Let $H$ be the effective Cartier divisor on $Y$ given by Lemma \ref{lem:bound lc slope by slope of pushforward}. Let $\mathcal{F}=\mathcal{F}_{\mathrm{HN},\alpha}$ and let $t<\mu(\mathcal{F})$. By Lemma \ref{lem:lc slope and klt complement}, we know that for any $m\gg 0$ and any general element $s\in \mathcal{F}^{mt} H^0(X,mL)$, the pair $(X,\frac{1}{mr}\{s=0\})$ is klt. By Lemma \ref{lem:bound lc slope by slope of pushforward}, for any such integer $m$ there exists a $\pi$-exceptional divisor $\Delta_m$ on $X'$ such that
\[
\mu_{\min,\alpha}(M_m)\ge mt - (H\cdot \alpha)
\]
where $M_m:=$$g_*\cO_{X'}(mr(K_{F'}-K_{X'})+\Delta_m)$ and $F'\subseteq T_{X'}$ is the foliation induced by $g$. By Lemmas \ref{lem:detect semistability on open set} and our assumption on $F$, we have $\mu_{\min,\pi^*\beta}(F') = \mu_{\min,\beta}(F) \ge 0$, hence by Theorem \ref{thm:compare pushforward slope} and the projection formula we get
\[
\mu_{\max,\alpha}(M_m) \le (mr(K_{F'}-K_{X'})+\Delta_m) \cdot \pi^*\beta = mr (K_F-K_X)\cdot \beta.
\]
Combined with the previous inequality, we obtain
\[
mr (K_F-K_X)\cdot \beta \ge mt - (H\cdot \alpha).
\]
Dividing both sides by $m$ and letting $m\to \infty$, we get $t\le r(K_F-K_X)\cdot \beta$. Since this holds for any $t<\mu(\mathcal{F})$, the theorem follows.
\end{proof}

\subsection{Proof of main theorems}

We now have all the ingredients to carry out the proof of Theorem \ref{t:K-ss imply slope ss} and \ref{thm-HN filtration}.

\begin{proof}[Proof of Theorem \ref{thm-HN filtration}]
Part (1) follows from Theorem \ref{thm:lc slope} by passing to a small $\bQ$-factorial modification of $X$ and taking $\beta = (-K_X)^{n-1}$. Part (2) and (3) follow from Corollary \ref{cor:S equality klt Fano}. Assume that (1) and (2) are both equalities, then by Corollary \ref{cor:S equality klt Fano} we get
\begin{equation} \label{eq:both equalities achieved}
(K_F-K_X)\cdot (-K_X)^{n-1} = \frac{\mu(\cF_\HN)}{r}=\frac{S(\cF_\HN)}{r} = \frac{d}{n}(-K_X)^n.   
\end{equation}
By part (3), we may assume that $f$ is a morphism. Let $h\colon X\to Z$, $\varphi\colon X\to Y\times Z$ be the morphisms and let $L_1,L_2$ be the ample $\bQ$-divisors given by part (3). Since $L_2$ is ample, we may choose some $0\le \Delta\sim_\bQ h^* L_2$ such that $(X,\Delta)$ is klt. Note that $-(K_X+\Delta)\sim_\bQ f^*L_1$ by construction, hence $K_F+\Delta$ is pseudo-effective by Lemma \ref{lem:foliated pair pseff}. We claim that $K_F+\Delta\equiv 0$. To see this, it suffices to show that $(K_F+\Delta)\cdot (-K_X)^{n-1}=0$. By direct computation, we have
\begin{align*}
-(K_X+\Delta)\cdot (-K_X)^{n-1} & = f^*L_1\cdot (f^*L_1+h^*L_2)^{n-1} \\ & = \deg \varphi\cdot \binom{n-1}{d-1} L_1^d L_2^{n-d} = \frac{d}{n} (f^*L_1+h^*L_2)^{n} = \frac{d}{n}(-K_X)^n    \,.
\end{align*}
Combined with \eqref{eq:both equalities achieved}, this gives
\[
-(K_X+\Delta)\cdot (-K_X)^{n-1} = (K_F-K_X)\cdot (-K_X)^{n-1},
\]
hence $(K_F+\Delta)\cdot (-K_X)^{n-1}=0$ and $K_F+\Delta\equiv 0$. By Lemma \ref{lem:K_F+D=0 implies product up to cover}, we deduce that there is a quasi-\'etale Galois cover $\psi\colon X'\cong Y'\times Z'\to X$ and with a diagonal action of the Galois group $G$ on $Y'\times Z'$ such that $f$ is induced by $X'/G\to Y'/G$. In particular, $\psi^*T_X\cong T_{X'}$ and we have a direct sum decomposition $T_{X'} = p_{Y'}^*T_{Y'}\oplus p_{Z'}^* T_{Z'}$ that is preserves by the $G$-action, hence it descends to a direct sum decomposition $T_X\cong V_1\oplus V_2$. By construction, $F=V_2$ and $\psi^{[*]}F = p_{Z'}^* T_{Z'}$; in particular, $F$ is a direct summand of $T_X$. 
\end{proof}

\begin{proof}[Proof of Theorem \ref{t:K-ss imply slope ss}]
Let $F\subseteq T_X$ be the maximal destabilizing subsheaf when $T_X$ is unstable, or any subsheaf in the Jordan-H\"older filtration of $T_X$ when $T_X$ is semistable. By the discussion at the beginning of Section \ref{s-proof},  $F\subseteq T_X$ is an algebraically integrable foliation. Note that $\mu_{\min}(F)\ge \mu(T_X)>0$. Let $d = \mathrm{rank}(T_X/F)$. Then to prove the theorem, it is enough to show that
\begin{equation} \label{eq:slope inequality}
(K_F-K_X)\cdot (-K_X)^{n-1} \ge \frac{d}{n}(-K_X)^n,   
\end{equation}
and that $F$ is a direct summand of $T_X$ when equality holds. Let $r$ be a positive integer such that $-rK_X$ is Cartier. Since $X$ is K-semistable, we have $\mu(\cF)\le S(\cF)$ for any filtration $\cF$ on $R(X,-rK_X)$. Thus \eqref{eq:slope inequality} follows from Theorem \ref{HN-filtration}(1)(2) by taking $\cF=\cF_\HN$, and $F$ is a direct summand when equality holds by Theorem \ref{HN-filtration}(4).
\end{proof}

\bibliography{ref} 
\bibliographystyle{ieeetr}

\end{document}